\documentclass[12pt]{amsart}

\usepackage{amsfonts, amstext, amsmath, amsthm, amscd, amssymb, enumitem, url}
\usepackage{tikz-cd}
\usepackage{svg}
\usepackage{pdfpages}
\usepackage{float}
\usepackage{pdflscape}
\usepackage[normalem]{ulem}

\usepackage[parfill]{parskip}
\usepackage{microtype}

\usepackage[colorlinks,citecolor=cyan,linkcolor=magenta]{hyperref}
\usepackage{multirow}
\usepackage{subfig}

\usepackage[nameinlink]{cleveref}

\newtheorem{theorem}{Theorem}[section]
\newtheorem{proposition}[theorem]{Proposition}

\newtheorem{lemma}[theorem]{Lemma}
\newtheorem{conjecture}[theorem]{Conjecture}

\newtheorem{example}[theorem]{Example}

\theoremstyle{definition}
\newtheorem{definition}[theorem]{Definition}

\theoremstyle{remark}
\newtheorem{remark}[theorem]{Remark}

\newcommand{\R}{\mathbb{R}}

\newcommand{\Z}{\mathbb{Z}}

\newcommand{\HH}{\mathcal{H}}

\newcommand{\Hf}{\mathcal{H}^{\mathrm{fra}}_g}
\newcommand{\Sf}{S^{\mathrm{fra}}}

\title[Rauzy induction on multi-IET]{Rauzy induction on multi-intervals and pseudo-Anosov maps}
\author{Corentin Boissy and Erwan Lanneau}

\date{2023-2026, December 14, 2026}

\address{
Institut Fourier, Universit\'e Grenoble-Alpes, BP 74, 38402 Saint-Martin-d'H\`eres, France
}
\email{erwan.lanneau@univ-grenoble-alpes.fr}

\address{ Institut de Math\'ematiques de Toulouse,
Universit\'e de Toulouse F-31062 Toulouse, France}
\email{corentin.boissy@math.univ-toulouse.fr}

\begin{document}

\begin{abstract}
We develop a theory of Rauzy induction on a union of intervals and we show that it can be used to produce all affine pseudo-Anosov maps on translation surfaces in any connected component of strata of the moduli space of Abelian differentials. We also show that pseudo-Anosov maps having a small normalized stretch factors play a special role in this construction.
\end{abstract}

\maketitle


\section{Introduction}

{\bf Motivation.} 
Interval exchange transformations (IETs) play a fundamental role in the study of the Teichmüller geodesic flow on moduli spaces. Originally introduced by Rauzy~\cite{rauzy1979}, the classical Rauzy induction (and its extension, the Rauzy--Veech induction~\cite{veech1982,BL09}) acts as a powerful (non-uniformly expanding)  renormalization algorithm. By considering the first return map of an IET on a well-chosen subinterval, this induction discretizes the Teichmüller geodesic flow on the moduli space of translation surfaces (see the pioneering work of Veech and Masur \cite{masur1982, veech1982}).

A cornerstone application of this renormalization algorithm is the \emph{Veech construction} of pseudo-Anosov maps. If a sequence of Rauzy induction steps is periodic (namely if it corresponds to a closed loop $\gamma$ in the associated Rauzy diagram) Veech constructed a self-similar IET, and a  translation surface $S$ equipped with an affine diffeomorphism $\phi : S \to S$. The map $\phi$ is a pseudo-Anosov map, whose stretch factor $\theta > 1$ is given by the Perron-Frobenius eigenvalue of the transition matrix $M_\gamma$ associated with~$\gamma$. 

This construction, which provides a practical method for constructing pseudo-Anosov maps, nevertheless imposes a rigid topological constraint on the resulting map. Indeed $\phi$ must fix a point on $S$  (the leftmost point of the interval on which the induction is performed) and preserves the outgoing separatrix (of the unstable foliation) adjacent to it. In other terms, $\phi$ has a fixed point of negative index.

To capture all pseudo-Anosov maps, including those that permute singularities and their outgoing separatrices, other algorithms are needed. There exist several general constructions, e.g. splitting sequences of train tracks~\cite{Penner,Hironaka-Tsang,Tsang}, diagonal changes~\cite{delecroix-all}, Veering triangulations~\cite{Delecroix-al}, and other specific methods (e.g.~\cite{BL22} for pseudo-Anosov maps having symmetries). But they all have some limits: either some pseudo-Anosov maps are not captured by these constructions (for instance, those that does not have a fix separatrix), or the underlying combinatorics become too complicated.

{\bf Multi-Rauzy--Veech induction.}  In this paper, we propose a generalization of the classical Rauzy--Veech induction (see~\Cref{sec:multi}). This framework allows us, on the one hand, to fill the gap discussed above, and capture the entire class of pseudo-Anosov maps, and, on the other hand, to preserve the principles of the construction, notably, the notion of Rauzy classes. 

We will say that a pseudo-Anosov $\phi$ is {\em positive} if the invariant foliations are {\em orientables} and $\phi$ preserves the orientations of each foliation. 

\begin{remark}
We restrict our attention to this class to avoid technicalities that would unnecessarily complicate the paper. However, even if our framework generalizes to quadratic differentials and pseudo-Anosov maps in general,
the existence of this algorithm for translation surfaces has already sufficient applications.
\end{remark}
We will prove (see~\Cref{Th:construction:pA} and~\Cref{thm:we:construct:everything} for precise statements)
\begin{theorem}
\label{thm:main}
Any positive pseudo-Anosov map  is obtained by the multi-Rauzy--Veech construction.
\end{theorem}

{\bf Golden ratio conjecture.} \Cref{thm:main} is motivated by questions in surface dynamics raised by 
Hironaka~\cite{Hironaka} and McMullen~\cite{McMullen}. See~\cite[\S 10, question (4)]{McMullenASENS}.

The minimum dilatation problem for pseudo-Anosov maps asks what is smallest stretch factor $\delta _{g,0}$ on a closed orientable surface of genus $g$. This is a difficult problem that has been solved only for a few cases. The asymptotic growth rate question, known as the Golden ratio conjecture~\cite{Hironaka} asked how $\delta _{g,0}$ behaves as $g$ tends to infinity.

\begin{conjecture}
\label{conj:golden}
The minimum stretch factor $\delta _{g,0}$ on the closed orientable surfaces of genus $g$ grows as
$$
\lim_{g\to \infty} \delta^g _{g,0} = \mu^2,
$$
where $\mu = \frac{1+\sqrt{5}}{2}$ is the golden ratio.
\end{conjecture}
We often refer to $\theta(\phi)^{2g-2}$ as the normalized stretch factor of $\phi$. For a positive answer to Conjecture~\ref{conj:golden}, one needs a lower bound on $\delta^g _{g,0}$. This is the purpose of our second main result. It states that if the stretch factor, with some normalization, is small then the associated path in the Rauzy diagram is simple. This contrasts with all the other algorithms (see~\Cref{th:simple:paths} for a precise statement). 
\begin{theorem}
Let $\phi$ be a positive pseudo-Anosov map. Consider a periodic $\phi$-orbit of horizontal separatrices $s_0,\ldots,s_{l-1}$ where $l\geq 1$. If $\theta(\phi)^{l-1} < \mu^2$, then 
there exist horizontal intervals $I_i \subset s_i$ such that $\phi$ is obtained by a Rauzy-type induction by cutting only the first interval $I_0$ and then permuting cyclically  the intervals $I_i$. Moreover, $\theta(\phi)$ is the Perron-Frobenius eigenvalue of a renormalisation primitive matrix $M$ associated to the induction.
\end{theorem}
This above induction is called ``level $0$ simple path''. We emphasize the importance of the  assumption $\theta(\phi)^{l-1} < \mu^2$, since the result does not hold in general. Our induction can be rather intricate, as it requires cutting the intervals without a priori knowledge of the cutting sequence. Nevertheless, in general, we obtain a complete answer to the problem posed in the introduction regarding the realization of any positive pseudo-Anosov maps (\Cref{thm:main}).

\begin{remark}
Tsang~\cite{Tsang} recently solved the conjecture in a simpler case (see also~\cite{Hironaka-Tsang}): when one restricts to fully-punctured pseudo-Anosov maps. These are maps where all the singularities of the foliations are at the punctures of the surface. Given any pseudo-Anosov map, one can puncture at all the singularities to get a fully punctured map with the same stretch factor. In this context, the set of all {\em normalized stretch factors} $\theta(\phi)^{|\chi(S)|}$ of fully-punctured pseudo-Anosov maps is the union of six isolated points and a dense subset of $[\mu,\infty)$.
\end{remark}

As a corollary of our construction (see~\Cref{Th:construction:pA} and~\Cref{prop:decom:matrice:M}) by applying~\cite{McMullen:clique}, we obtain (compare with~\cite[Theorem 1.1]{Hironaka-Tsang}):
\begin{theorem}
If $\phi$ is a fully-punctured positive pseudo-Anosov map on a surface $S$ then 
$$
\theta(\phi)^{|\chi(S)|+l} \geq \mu^4 \simeq 6.85408,
$$
where $l$ is the length of a periodic $\phi$-orbit on the set of horizontal separatrices.
\end{theorem}

{\bf Short geodesics on moduli space in small genus.} Another result we obtain is the precise value of the systole for some connected components of strata. Note that the systole for hyperelliptic connected components $\mathcal{H}^{hyp}(2g-2)$ and $\mathcal{H}^{hyp}(g-1,g-1)$ were found by the authors in~\cite{BL22} for any $g\geq 1$.

\begin{theorem}
\label{thm:genus3}
The minimal stretch factors $\delta(\mathcal{H}(k_1,\dots,k_n))$ among pseudo-Anosov mapping classes in the strata $\mathcal{H}(k_1,\dots,k_n)$ of genus $3$ are as given by~\Cref{table:minima}.
\end{theorem}
\begin{table}[htb]
\begin{tabular}{lccc}
\hline
$\mathcal{H}$ & minimal polynomial of $\delta(\mathcal{H})$ & $\delta(\mathcal{H}) \approx$ &type \\  
\hline
$\mathcal{H}(4)^{odd}$ & $x^6 - x^5 - x^3 - x + 1$ & 1.506 & + \\
$\mathcal{H}(1,3)$ & $x^6 - x^5 - x^3 - x + 1$  & 1.506 & - \\
$\mathcal{H}(2,2)^{odd}$ &$x^6 - 2x^5 + 2x^4 - 3x^3 + 2x^2 - 2x + 1$ &1.636 & + \\
$\mathcal{H}(2,1,1)$ & $x^6 - x^5 + x^4 - 3x^3 + x^2 - x + 1 $  & 1.466 & + \\
$\mathcal{H}(1,1,1,1)$ &$x^6 - x^4 - x^3 - x^2 + 1$ & 1.401 & - \\
\hline
\end{tabular}
\caption{The minimal stretch factors $\delta(\mathcal{H})$.}
\label{table:minima}
\end{table}
While writing this paper,~\Cref{thm:genus3} was recently proved in~\cite{Lizi-Guo} via completely different methods, including AI.
In genus 4, we obtain similar results, but not for all strata.
\begin{theorem}
\label{thm:genus4}
The minimal stretch factors $\delta(\mathcal{H}(k_1,\dots,k_n))$ among pseudo-Anosov mapping classes in the strata $\mathcal{H}(k_1,\dots,k_n)$ of genus $4$ are as given by~\Cref{table:minima}.
\end{theorem}
\begin{table}[htb]
\begin{tabular}{lccc}
\hline
$\mathcal{H}$ & minimal polynomial of $\delta(\mathcal{H})$ & $\delta(\mathcal{H}) \approx$ &type \\  
\hline
$\mathcal{H}(1,5)$ & $x^8 - x^5 - x^4 - x^3 + 1 $ & 1.281 & - \\
$\mathcal{H}(2,4)^{odd}$ & $x^6 - x^4 - 2x^3 - x^2 + 1$  & 1.582 & + \\
$\mathcal{H}(2,4)^{even}$ & $x^8 - 2x^5 - 2x^3 + 1 $ & 1.413 & + \\
$\mathcal{H}(3,3)^{nonhyp}$ & $x^6 - x^5 - x^3 - x + 1 $ & 1.506 & - \\
$\mathcal{H}(1,1,4)$ &$x^8 - x^7 + x^6 - x^5 - x^4 - x^3 + x^2 - x + 1 $  & 1.344 & - \\
$\mathcal{H}(1,2,3)$ &$x^8 - x^7 + x^6 - 2x^5 + x^4 - 2x^3 + x^2 - x + 1 $  & 1.360 & - \\

\hline
\end{tabular}
\caption{The minimal stretch factors $\delta(\mathcal{H})$.}
\label{table:minima:g4}
\end{table}

{\bf Perspectives.} The Rauzy--Veech groups we will construct are subgroups of the symplectic group generated by the matrices of the induction (in a preferred basis). One possible application of our work consists in recovering the results established in~\cite{Delecroix-al} on the simplicity of the Kontsevich--Zorich cocycle by using the Rauzy--Veech techniques from~\cite{Rodolfo}.

{\bf Related work.}
While the minimal stretch factor problem is mostly unsolved on closed (orientable) surfaces, much more is known in more restrictive settings. In addition to the works cited already above, for the~$n$-punctured sphere, the minimal stretch factors among pseudo-Anosov maps has been recently determined for almost all values of~$n$ by Tsang and Zeng~\cite{TsangZeng}. See also~\cite{Lizi-Guo} for recent progress in genera $3$ and $4$, and in the punctured disc.

{\bf Organisation.} 
The key to our construction is the extension of the Rauzy induction on several intervals. This is done in~\Cref{sec:multi-IET} and~\Cref{sec:suspension}. We compute the suspension data and construct a translation surface. In~\Cref{sec:Rauzy} and~\Cref{sec:Classes} we analyse the Rauzy classes and prove that they are in one to one correspondence with the connected components of framed strata.
In~\Cref{sec:pA} we provide the general construction of pseudo-Anosov maps and give a proof of~\Cref{th:simple:paths}. The additional properties, needed for this construction, are details in~\Cref{sec:invariant:form}. Finally, in~\Cref{sec:practical} we deal with practical computationsm and in~\Cref{ap:proof:thm} we will prove~\Cref{thm:genus3} and~\Cref{thm:genus4}

{\bf AI disclosure.} The authors declare that no generative artificial intelligence tools were used at any stage of the mathematical research or in the writing of this manuscript. The authors
do not consent for all or part of this work to be used for training of artificial intelligence
models.

{\bf Acknowledgments.} 
This project, initiated in $2022$, has undergone slowly. To keep the current manuscript concise, further developments and extensions have been deferred to a forthcoming publication. 
The authors thank Vincent Delecroix, Charles Fougeron, Livio Liechti and Chi Cheuk Tsang for helpful conversations during the elaboration of this project. The first author was supported by the ANR project TIGerS. The second author was supported by the ANR project SUGAR (ANR-25-CE40-0416).

\section{Preliminaries and basic notions}

For a general introduction to translation surfaces and interval exchange transformations, we refer the reader to the survey~\cite{Yoccoz:Pisa}.

\subsection{Translation surface and interval exchange transformation}
\label{sec:def:background}

Translation surfaces are geometric objects defined by gluing parallel edges of polygons via translations. The resulting surface $S$ has a flat metric with isolated conical singularities. An equivalent way to define translation surface, is to consider a pair $(X, \omega)$ where $X$ is a compact Riemann surface and  $\omega$ a non-zero holomorphic one-form. The zeroes of $\omega$ correspond exactly to the conical singularities of the flat metric. Since the change of coordinates are translations, the straight-line flow on $S$ in a fixed direction is well defined. 
The Poincaré section of the directional flow to a transverse interval $I$ naturally induces an interval exchange transformation (IET for short). An IET $T$ is completely determined by two types of parameters:
\begin{enumerate}
    \item Combinatorial data: A pair of permutations $\pi$ or bijections encoding how the subintervals are permuted under $T$,
    \item Length data: A vector $\lambda$ of positive real numbers encoding the lengths the subintervals.
\end{enumerate}
We will write $T=(\pi,\lambda)$.

Conversely, given an IET $T=(\pi,\lambda)$ on an interval $I$. If $\pi$ is \emph{irreducible} (see \cite{Yoccoz:Pisa} for instance), we can construct a translation surface $X(\pi,\lambda)$ (called a suspension of $T$) so that $I$ is embedded into $X$ and the Poincaré section of the vertical translation flow is $T$.

The moduli space of translation surfaces of genus $g$ is denoted by  $\HH_g$. It is naturally stratified by the type of the singularities. We will denote by $\HH(k_1,\dots,k_n)$ the stratum of $\HH_g$ where $\sum_{i=1}^n k_i = 2g-2$ consisting of $(X,\omega)$ having zeros of orders $(k_1,\dots,k_n)$.

\subsection{Pseudo-Anosov map}
A map~$f \colon S \to S$ of a closed orientable surface~$S$ is \emph{pseudo-Anosov} if it is conjugated to an {\em affine} map~$\phi$ of a half-translation surface~$(X,q)$ such that 
\begin{enumerate}
\item $\phi$ is differentiable outside the set of singular points (zeroes of $q$),
\item the linear part~$D\phi \in \mathrm{PSL}_2(\mathbb{R})$ of~$\phi$ is hyperbolic. 
\end{enumerate}
The spectral radius of the linear part~$D\phi$ is the \emph{stretch factor}~$\theta =\theta(f)$ of~$f$~\cite{Thurston}.

The lines parallel to the eigendirections of the linear part~$D\phi$ define a pair of transverse singular measured 
foliations~$\mathcal{F}^u$ and~$\mathcal{F}^s$ of the surface. The pseudo-Anosov map preserves 
these foliations and stretches by~$\theta>1$ along~$\mathcal{F}^u$ and contracts by the same amount along~$\mathcal{F}^s$.

In this paper, we will consider the case where~$(X,q)$ is actually a translation surface, or equivalently~$q$ is the square of an Abelian differential $\omega$. The foliations~$\mathcal{F}^u$ and~$\mathcal{F}^s$ can then be globally oriented.

By~\cite{Thurston}, the linear part of $\phi$ is constant outside the finite set of singularities. Up to conjugation, we will assume that the stable (respectively, unstable) foliation is horizontal (respectively, vertical). In this basis the matrix $D\phi$ is given
by $D\phi = \left( \begin{smallmatrix} \varepsilon_u \theta & 0 \\ 0 & \varepsilon_s \theta^{-1} \end{smallmatrix}  \right)$, 
where $\varepsilon_u,\varepsilon_s \in \{\pm 1\}$. Clearly,~$\phi$ preserves the orientation of the surface if and only if~$\varepsilon_u \varepsilon_s = +1$. 
\begin{definition}
\label{def:two:conditions}
We will say that $\phi$ is {\em positive} if it satisfies the following two conditions:
\begin{enumerate}
\item the invariant foliations are {\em orientables},
\item  $\phi$ preserves the orientations of each foliation. 
\end{enumerate}
\end{definition}
Equivalently, $\varepsilon_u = \varepsilon_s = +1$.

The first assumption is a consequence that we work with translation surfaces.

The second assumption could be removed by considering a variation~\cite{BL22}.
We will not consider this aspect in this paper. See~\Cref{sec:square} for a related discussion.

\section{Multi-interval exchange transformations}
\label{sec:multi-IET}

\subsection{Translation surface and multi-IET}
\label{sec:translation:multi}

Let $S$ be a compact translation surface. We fix an ordered collection of horizontal disjoint open intervals $I_0,\ldots,I_{l-1}$ on $S$. Consider the first return map $T$ to $\mathcal I = \mathop{\cup}\limits_{j \in 0}\limits^{l-1}  I_j$ of the vertical translation flow.

As the flow is area-preserving, the Poincaré recurrence theorem guarantees that the map $T$ is well defined on a full Lebesgue measure $D_{\mathcal I}$ on $\mathcal I$. The domain $D_{\mathcal I}$ 
is open, and the restriction of $T$ to each connected component of $D_{\mathcal I}$ is a translation. Since $S$ is compact, there are only finitely many such components. The complement $\Sigma:=\mathcal I \backslash D_{\mathcal I}$ consists of points whose positive orbit for the vertical flow is singular.

The first return map $T$ is the central object of the present paper; we shall refer to it as a {\em multi-IET defined over $l$ blocks}, according to the definition below.

\subsection{Multi-IET and multi-permutation}
\label{sec:multi}
We naturally extend the classical definition of IET to maps defined on several intervals.

\begin{definition}[Multi-interval exchange transformation with $l$ blocks]
For $l\geq 1$, let $I_0,\ldots, I_{l-1}\subset \R$ be open distinct intervals (we refer to them as \emph{the blocks}). We choose a finite subset $\Sigma$ of $\mathcal I = \mathop{\cup}\limits_{j \in 0}\limits^{l-1}
 I_j$. A multi-interval exchange transformation on $\mathcal I$ is a one-to-one map $T$ from $\mathcal I \backslash \Sigma$ to a cofinite subset of $\mathcal I$, that is a translation on each subinterval of its definition domain. An element of $\Sigma$ is called a \emph{singularity} for $T$.
\end{definition}
As for classical IET, we can identify a multi-IET with a pair $(\pi,\lambda)$, where $\pi$ is a \emph{combinatorial datum} that expresses how the subintervals are exchanged, and $\lambda$ is a \emph{continuous datum} that expresses the length of the subintervals.

Let $d=|\Sigma|+l$ be the total number of subintervals in the definition of $T$, and let $\mathcal{A}$ be an alphabet on $d$ letters. We attribute a name to each subinterval. 
We fix a block $I_j$ and set $m_j := | I_j \cap \Sigma| \geq 1$ the number of intervals in the definition domain of $T$ (restricted to $I_j$). Let $n_j\geq 1$ be the number of intervals on the image (restricted to the block $I_j$). This defines two injectives map $\pi_{t,j}:\{1,\ldots,m_j\} \to \mathcal{A}$ and, respectively,  $\pi_{b,j}:\{1,\ldots,n_j\} \to \mathcal{A}$ corresponding to the names of intervals (from left to right) on the definition domain (we will say ``top"), respectively, on the image (we will say``the bottom'').

\begin{figure}[htbp]
    \includegraphics[width=0.5\linewidth]{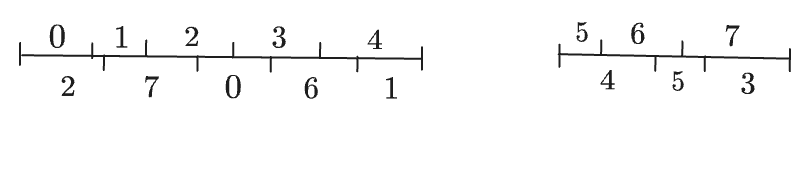}
\caption{An example of a multi-IET. The underlying multi-permutation is
$\pi=\begin{pmatrix}
0&1&2&3&4\\ 2&7&0&6&1
\end{pmatrix} \begin{pmatrix}
5&6&7 \\ 4&5&3
\end{pmatrix}$. Compare with~\Cref{ex:perm}.}
\label{fig:multi-IET}
\end{figure}

The sets $(\pi_{t,j}(\{1,\ldots,m_j\}))_{j=0,\dots,l-1}$ form a partition of $\mathcal{A}$ since all intervals on the top appear exactly once. And similarly for the sets $(\pi_{b,j}(\{1,\ldots,n_j\}))_{j=0,\dots,l-1}$.
The combinatorial datum $\pi$ is therefore the collection of the maps $(\pi_{t,j},\pi_{b,j})_{j=0,\dots,l-1}$.
We often represent $\pi$ as a family of tables, where each table corresponds to the set of letters belonging to a specific block (see~\Cref{fig:multi-IET}).
$$\begin{pmatrix}
\pi_{t,0}(1)&\ldots&\pi_{t,0}(m_0)\\
\pi_{b,0}(1)&\ldots&\pi_{b,0}(n_0)
\end{pmatrix}  \qquad \ldots \qquad \begin{pmatrix}
\pi_{t,l-1}(1)&\ldots&\pi_{t,l-1}(m_{l-1})\\
\pi_{b,l-1}(1)&\ldots&\pi_{b,l-1}(n_{l-1})
\end{pmatrix}
$$
\begin{definition}[Multi-permutation on $l$ blocks]
\label{def:multi-permutation}
A multi-permutation on $l$ blocks is a pair $\pi = (\pi_t, \pi_b)$, where $\pi_t$ and $\pi_b$ are ordered sequences of maps as above:
$$
\pi_t = (\pi_{t,0}, \dots, \pi_{t,l-1}) \quad \text{and} \quad \pi_b = (\pi_{b,0}, \dots, \pi_{b,l-1}).
$$
\end{definition}

The definition of the continuous datum is simpler: this is a vector $\lambda \in \R_{>0}^\mathcal{A}$ encoding the lengths of the subintervals. Since, for each block, the sum of the lengths of top intervals and of  the bottom intervals must coincide, $\lambda$ belongs to a subspace $F_\pi^+\subset F_\pi \subset \R^\mathcal{A}$, where
\begin{equation}\label{eq:sev:F}
\tag{$F_\pi$}
F_\pi:= \left\{ \lambda \in \R^\mathcal{A}\ | \
\forall j\in \{0,\ldots,l-1\}, \ \sum_{i=1}^{m_j} \lambda_{\pi_{t,j}(i)}=\sum_{i=1}^{n_j} \lambda_{\pi_{b,j}(i)}
\right\}
\end{equation}
and 
\begin{equation}\label{eq:lambda:regular}
F_\pi^+:=F_\pi \cap \R_{>0}^\mathcal{A}.
\end{equation}

We have seen that a given multi-IET $T$ determines a pair $(\pi, \lambda)$, where $\pi$ is a multi-permutation and $\lambda\in F_\pi$. Conversely, given a multi-permutation $\pi$, it is not always possible to construct a corresponding multi-IET, as certain combinatorial constraints must be satisfied. For instance $\pi = \left(\begin{smallmatrix}
1&2&3\\
6&5&
\end{smallmatrix} \right)
\left(\begin{smallmatrix}
4&\\
2&4
\end{smallmatrix} \right)
\left(\begin{smallmatrix}
5&6\\
3&1
\end{smallmatrix} \right)$ does not give a map $T=(\pi, \lambda)$ since we would have $\lambda_2=0$.

To this end, we propose the following definition.

\begin{definition}[Regular multi-permutation]
$\pi$ is {\em regular} if
\begin{enumerate}
\item $F_\pi^+\neq \emptyset$, \emph{i.e.} 
 there exists $\lambda$ with positive entries  satisfying~\Cref{eq:sev:F}, 
 \item for every non trivial subset $I \subset \{0,\ldots,l-1\}$, the corresponding union of blocks $\mathop{\cup}\limits_{j \in I} I_i$ is {\em not} invariant by $T=(\pi,\lambda)$ \emph{i.e.} 
 $$
\mathop{\cup}\limits_{i \in I} \pi_{b,i}\left(\{1,\ldots,n_i\}\right) \neq \mathop{\cup}\limits_{i \in I} \pi_{t,i}\left(\{1,\ldots,m_i\}\right),
$$
 \item $\pi$ does not contain a pair of blocks of the form 
 $\left(\begin{smallmatrix}
\alpha\ **\\
***
\end{smallmatrix}\right) \left(\begin{smallmatrix}
***\\
\alpha\ **
\end{smallmatrix}\right)$,
\item the number of letters is greater than the number of blocks.
\end{enumerate}
\end{definition} 
Multi permutations corresponding to part (2) of the definition correspond to multi-IET that reduce to a fewer number of block. 
Multi-permutations corresponding to part (3) of the definition are to be removed because they never appear as first return map of a minimal flow on admissible intervals on a translation surface. Also, even if the multi-interval exchange transformation might be minimal, the letter $\alpha$ is never loser when iterating the Rauzy induction (see \Cref{prop:multi:Keane} and~\Cref{sec:Rauzy} for the definitions).

The next proposition gives a combinatorial characterisation for having $F_\pi^+\neq \emptyset$.
\begin{proposition}
\label{prop:regular}
The combinatorial data $\pi$ satisfies $F_\pi^+\neq \emptyset$ if and only if for any non trivial subset $I\subset \{0,\ldots,l-1\}$, we have
$$
\mathop{\cup}\limits_{i \in I} \pi_{b,i}\left(\{1,\ldots,n_i\}\right) \textrm{ is not a strict subset of } \mathop{\cup}\limits_{i \in I} \pi_{t,i}\left(\{1,\ldots,m_i\}\right).
$$
\end{proposition}

\begin{proof}[Proof of~\Cref{prop:regular}]
Observe that the condition is symmetric with respect to the top and bottom lines by replacing $I$ by $\{0,\ldots,l-1\} \backslash I$.

The condition is clearly necessary. Indeed, let $I$ be a non trivial  subset satisfying the strict inclusion.
Let $\lambda \in F_\pi$. Hence, for all $i=0,\ldots,l-1$, $\sum_{j=1}^{m_j} \lambda_{\pi_{t,i}(j)}=\sum_{j=1}^{n_i} \lambda_{\pi_{b,i}(j)}$. In particular, if we sum these equalities for all $i\in I$, we get that $\lambda_{\pi_{t,j}(k)} = 0$ whenever $\pi_{t,i}(k) \not \in \mathop{\cup}\limits_{i \in I} \pi_{b,i}\left(\{1,\ldots,n_i\}\right)$. In other words, $F_\pi^+ = \emptyset$.

Let us show that the condition is sufficient. We will construct $\lambda\in F_\pi^+$. Choose any letter $\alpha$ on the top. It is enough to find $\lambda^{(\alpha)}$ with non negative entries such that $\lambda^{(\alpha)}_{\alpha}=1$ and satisfying~\Cref{eq:lambda:regular}. Indeed, by doing this for all top letters $\alpha$, the sum $\sum_\alpha \lambda^{(\alpha)}$  will be in $F_\pi^+$.

Up to permuting the blocks, we may assume that $\alpha=\alpha_0$ belongs to the top line of the first block $I_0$. If it is also in the bottom line, we are done. So we can assume that it is in the bottom line of the block $I_1$. We choose an element $\alpha_1$ of the top line of the block $I_1$. If $\alpha_1$ belongs to the bottom line of the block $I_0$, we are done. Otherwise it belongs to the block $I_{i_2}$, where $i_2\geq 1$, and we continue by picking $\alpha_2\notin\{\alpha_0,\alpha_1\}$, if such element exists, so that we construct a sequence $\alpha_0,\alpha_1,\alpha_3,\ldots$ of pairwise distinct letters. Either there is an index $k$ such that $\alpha_k$ belongs to the the bottom line of the block $I_0$, or the sequence stops at $\alpha_k$ because all letters on the corresponding top line have already been taken. 

In the first case, we define $\lambda_{\alpha_i}=1$ for all $i$ and $\lambda_{\beta}=0$ if $\beta\notin\{\alpha_0,\ldots,\alpha_k\}$. The vector $\lambda$ satisfies~\Cref{eq:lambda:regular} by construction. 

Assume that there exists no sequence $\alpha_0,\ldots,\alpha_k$ as above with $\alpha_k$ in the bottom line of the block $I_0$. Then, we define the subset $I\subset \{0,\ldots,l-1\}$ of all blocks that appear in the bottom for all possible sequences as above. By hypothesis, $I$ does not contain the index $0$ of the block $I_0$, where $\alpha_0$ appears. Moreover, all letters in the top line of any block $I_i$, where $i\in I$, appear in a sequence. Hence for any top letter in a block $i\in I$, the corresponding bottom letter belongs to a block $i'\in I$. This implies that
$$
\mathop{\cup}\limits_{i \in I} \pi_{t,i}\left(\{1,\ldots,m_i\}\right) \textrm{ is a strict subset of } \mathop{\cup}\limits_{i \in I} \pi_{b,i}\left(\{1,\ldots,n_i\}\right).
$$
This ends the proof of the proposition.
\end{proof}

\begin{definition}\label{translation:vector} 
For a multi-interval exchange map $T=(\pi,\lambda)$, we define the generalized translation vector $\delta\in \mathbb R^{\mathcal A}$ by
\begin{equation}
\label{eq:delta}
\delta_\alpha =   \sum_{\pi_{b,i}^{-1}(\beta) < \pi_{b,i}^{-1}(\alpha)} \lambda_\beta - \sum_{\pi_{t,j}^{-1}(\beta) < \pi_{t,j}^{-1}(\alpha)} \lambda_\beta,
\end{equation}
where 
$\alpha$ appears on the top of the block $I_j$ and on the bottom of the block $I_i$.
\end{definition}
In the classical case ($l=1$) the vector $\delta$ has the following interpretation. If $I=[0,s)$ then for any $\alpha\in \mathcal A$ and any $x\in I_{\alpha}$ we have $T(x) = x + \delta_\alpha$. In general, if $l>1$, we have a similar interpretation by projecting all the intervals $I_j$ so that their left endpoint is at $0$.

\section{Suspensions of multi-interval exchange transformations}
\label{sec:suspension}
We have seen in~\Cref{sec:translation:multi} that the definition of a multi-interval exchange transformation is natural by considering return maps of translation flows on collection of disjoint open intervals.

In analogy with the classical setting of standard interval exchange transformations, we are interested in the converse problem: namely, starting from such an initial transformation, we want to construct a translation surface $S$ containing horizontal intervals $I_0, \dots, I_{l-1}$ whose first return map under the vertical flow recovers the transformation.

\subsection{Suspensions data}
The supplementary data such as return times are needed to uniquely recover  the translation surface $S$ from $T$.

We extend the classical notion of a suspension. For the standard construction, we refer the reader to the excellent lecture notes of Yoccoz~\cite{Yoccoz:Pisa}.

\begin{definition}
\label{def:suspension}
Let $T=(\pi,\lambda)$ be a multi-IET on $l$ blocks. A \emph{suspension datum} for $T$ is a vector $\tau \in \mathbb{R}^{\mathcal{A}}$ satisfying, for all $j\in \{0,\dots ,l-1\}$, the following inequalities
\begin{equation}
\label{eq:suspension}
\tag{$E(\pi)$}
\left\{
\begin{array}{ll}
\sum_{i=1}^{s} \tau_{\pi_{t,j}(i)}>0, & \forall\ s\in \{1,\dots ,m_j-1\}   \\
\sum_{i=1}^{s} \tau_{\pi_{b,j}(i)}<0, & \forall\ s\in \{1,\dots ,n_j-1\} \\
\sum_{i=1}^{m_j} \tau_{\pi_{t,j}(i)}=\sum_{i=1}^{n_j} \tau_{\pi_{b,j}(i)}.
\end{array}
\right.
\end{equation}
\end{definition}

In the classical case, \emph{irreducibility} gives a combinatorial necessary and sufficient condition for having a suspension datum. A similar condition for multi-IET seems quite complicated and not useful for our purpose. The following definition will be enough, see Section~\ref{sec:Classes}.

\begin{definition}
\label{def:irreducible}
Let $\pi$ be a combinatorial datum. We say that $\pi$ is irreducible if
\begin{enumerate}
\item $\pi$ is regular, and
\item there exists a suspension datum $\zeta$ for $\pi$.
\end{enumerate}
\end{definition}

\begin{remark}
\label{rk:open:cone}
The set of suspension data over an irreducible multi-permutation, is an open cone in $\mathbb{R}^{\mathcal{A}}$.
\end{remark}
\subsection{A first construction}
\label{sec:polygonal}
\begin{figure}[htbp]
    \includegraphics[width=0.5\linewidth]{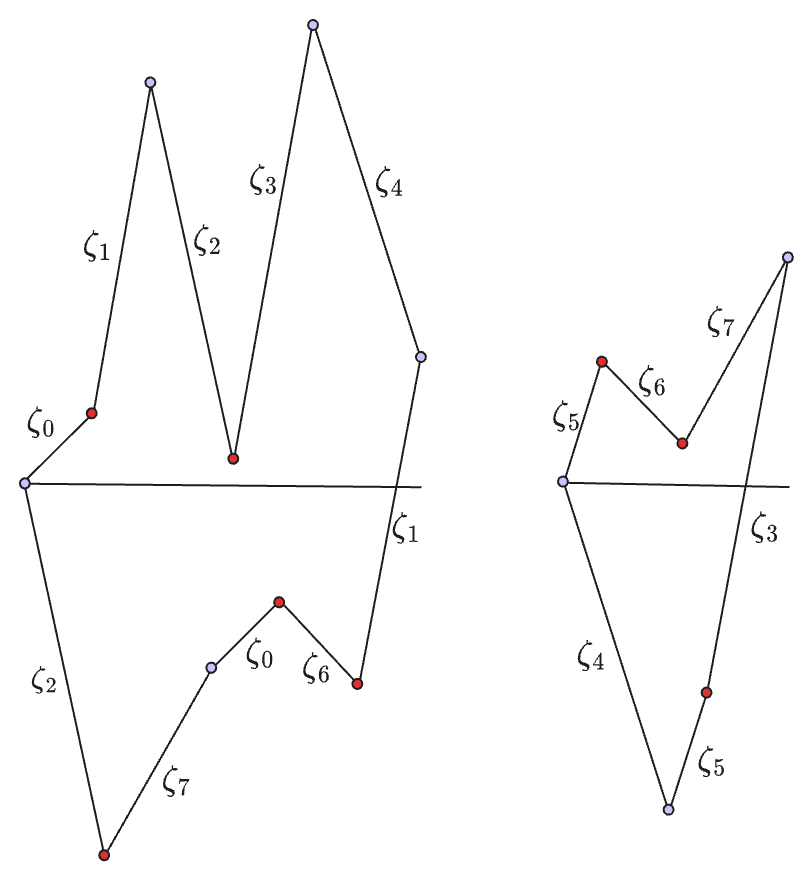}
\caption{An example of a suspension over a multi-IET. The underlying multi-permutation is
$\pi=\begin{pmatrix}
0&1&2&3&4\\ 2&7&0&6&1
\end{pmatrix} \begin{pmatrix}
5&6&7 \\ 4&5&3
\end{pmatrix}$. Compare with~\Cref{fig:multi-IET} and~\Cref{ex:perm}. The associated translation surface belongs to $\mathcal{H}(1,3)$.}
\label{fig:suspension}
\end{figure}

Let $T=(\pi,\lambda)$ be a multi-IET. We assume that the combinatorial datum is regular. 
Let $\tau  \in \mathbb{R}^{\mathcal{A}}$ be a suspension vector. We will construct from these data a translation surface $S$. As for the classical case, we first give a simple version of the construction that unfortunately is not valid for all values of the data, see~\Cref{fig:suspension}. 

To any letter $\alpha\in A$, we associate a complex vector $\zeta_\alpha = \lambda_\alpha + i\tau_\alpha$.

Let us consider a family of disjoint intervals $(I_i)_{i=0,\dots,l-1}$ embedded into the complex plane $\mathbb C$ on the real line. We denote the leftmost point of $I_i$ by $p_i$.

For every interval $I_i$ with $i\in \{0,\dots,l-1\}$, we consider the ``top'' polygonal line connecting the points, in this order, $p_i$, $\zeta_{\pi_{t,i}(1)}$, $\zeta_{\pi_{t,i}(1)} + \zeta_{\pi_{t,i}(2)}$, $\dots$, 
$\zeta_{\pi_{t,i}(1)} + \zeta_{\pi_{t,i}(2)} + \dots + \zeta_{\pi_{t,i}(m_i)}$. We also consider the ``bottom'' polygonal line connecting the points, in the same order, $p_i$, $\zeta_{\pi_{b,i}(1)}$, $\zeta_{\pi_{b,i}(1)} + \zeta_{\pi_{t,i}(2)}$, $\dots$, $\zeta_{\pi_{b,i}(1)} + \zeta_{\pi_{b,i}(2)} + \dots + \zeta_{\pi_{b,i}(n_i)}$.

The first item of~\Cref{def:suspension} gives that both lines associated to $I_i$ have the same
endpoints. The two others items ensure that all intermediary points in the top
(respectively bottom) lines lie in the upper half-plane (respectively the lower half-plane).

When the two lines associated to $I_i$ do not intersect except from their endpoints, their union is a Jordan curve. If this is the case for every $i\in \{0,\dots,l-1\}$, with the top line above the bottom (it might not be the case if the top or bottom line consists of just one segment), we can construct a translation surface as usual. 
For every letter $\alpha\in \mathcal A$, we identify the $\zeta_\alpha$ side of the top to the $\zeta_\alpha$ side of the bottom through a translation. Since $\pi$ is regular, by~\Cref{prop:regular}, $T$ is not the concatenation of two multi-IET, thus the quotient is a connected translation surface $S=S(\pi,\zeta)$, and the singularities (possibly marked points) are the images of the vertices of the polygons (see~\Cref{fig:suspension}).

Similarly to the classical case, this construction is not valid for all values of the data. To resolve this problem, we will use a variation of the Veech's  Zippered rectangles construction.

\subsection{Zippered rectangles}
\label{sec:zippered}
We are going to describe a useful alternative construction of the suspension of a multi-IET, similar to Veech's construction~\cite{veech1982}.

Given an irreducible multi-IET $\pi$ and a suspension data $(\lambda,\zeta)$, for each $\alpha\in\mathcal{A}$, we denote by
$$
t_\alpha=\sum_{\pi_{t,j}^{-1}(\beta) \leq \pi_{t,j}^{-1}(\alpha)} \tau_\beta
\qquad \mathrm{and} \qquad
t_\alpha'= \sum_{\pi_{b,i}^{-1}(\beta) \leq \pi_{b,i}^{-1}(\alpha)} \tau_\beta,
$$
where $\alpha$ appears on the top of the block $I_j$ and on the bottom of the block $I_i$.

We also consider
\begin{equation}
\label{eq:h}
h_\alpha=t_\alpha-t_\alpha'.
\end{equation}

Observe that since $\tau$ satisfies the suspension condition of~\Cref{def:suspension}, $\pi$ being regular, one has
$h_\alpha > 0$ for all $\alpha\in \mathcal A$, and
\begin{equation}
\label{eq:equality:t}
    t_{\alpha_i} = t'_{\beta_i},
\end{equation}
where $\alpha_i=\pi_{t,i}^{-1}(m_i)$ and $\beta_i=\pi_{b,i}^{-1}(n_i)$ are the right most letters of the block $i$ on the top and on the bottom.

\subsubsection{Gluing the horizontal sides}
Now for each $\alpha\in \mathcal A$ consider the rectangle $R_\alpha$ of width $\lambda_\alpha$ and
height $h_\alpha$. Let $(i,j)$ be the indices such that $\alpha$ appears on the top of the block $I_j$ and on the bottom of the block $I_i$.
We glue the bottom of $R_\alpha$ on the subinterval of $I_j$
corresponding to $\alpha$ 
and the top of $R_\alpha$ is glued on the subinterval of $I_i$ on the subinterval corresponding to $\alpha$. 

\begin{figure}[htbp]
    \includegraphics[width=0.6\linewidth]{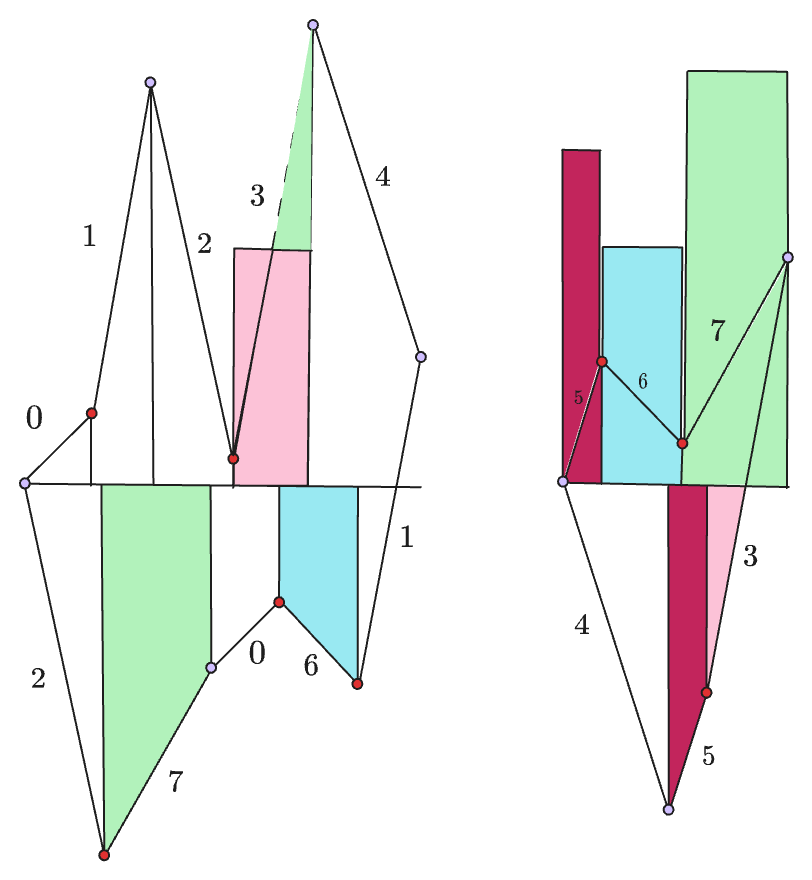}
\caption{Zippered rectangles over a multi-IET. The underlying multi-permutation is
$\pi=\begin{pmatrix}
0&1&2&3&4\\ 2&7&0&6&1
\end{pmatrix} \begin{pmatrix}
5&6&7 \\ 4&5&3
\end{pmatrix}$. Compare with~\Cref{fig:suspension}. The associated translation surface belongs to $\mathcal{H}(1,3)$. We have represented only a few rectangles.}
\label{fig:zip}
\end{figure}
Now we need to define the vertical identifications of these rectangles in order to obtain a closed translation surface. This is done in a similar way to the classical case.

\subsubsection{Gluing the vertical sides}
Let $\alpha\in\mathcal{A}$ be a letter. We consider two cases, depending whether $\alpha$ is the extreme right letter of some block, or not.

{\bf The letter $\alpha$ is not at the extreme right of any block.} This means that $\pi_{t,k}^{-1}(\alpha) < m_k$ and $\pi_{b,k}^{-1}(\alpha) < n_k$ (for some $k$ for which this value is well defined).

The letter $\alpha$ appears on the top of the block $i$ and on the bottom of the bock $j$. We define 
$\beta_1:=\pi_{t,i}(\pi_{t,i}^{-1}(\alpha)+1)$ and
$\beta_2:=\pi_{b,j}(\pi_{b,j}^{-1}(\alpha)+1)$ the letters on the right of $\alpha$ on the top and  bottom line.

\begin{figure}[htbp]
    \includegraphics[width=0.8\linewidth]{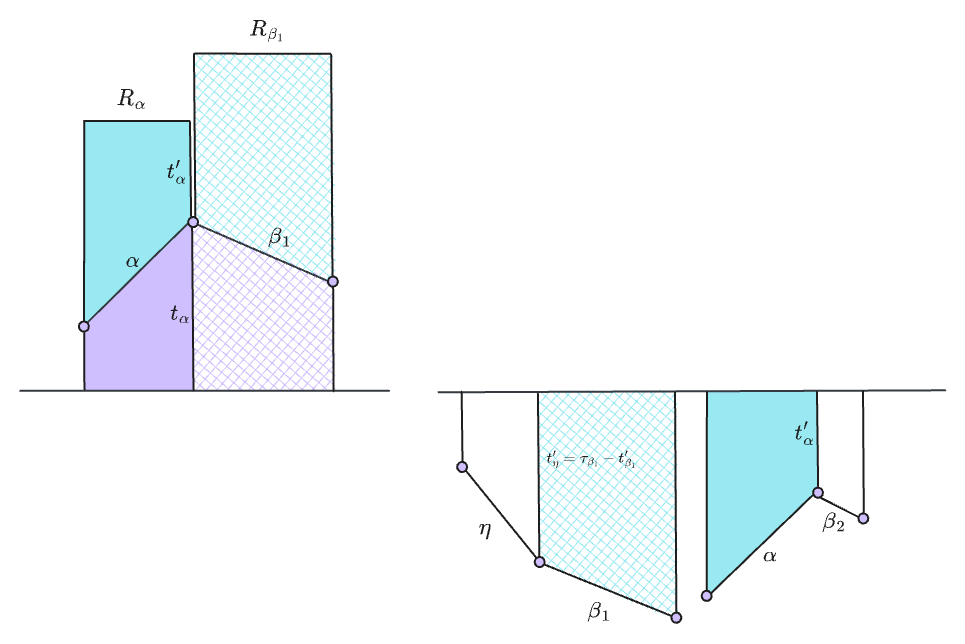}
\caption{Gluing the vertical sides of the rectangles in the Zippered rectangles construction.}
\label{fig:gluings:1}
\end{figure}

By definition, we have
$$
h_{\beta_1} = t_{\beta_1} - t'_{\beta_1} = 
t_\alpha + \tau_{\beta_1} - t'_{\beta_1}.
$$
The second term $\tau_{\beta_1} - t'_{\beta_1}$ is precisely $-t'_{\eta}$ where $\eta$ is the letter on the left of $\beta_1$ on the bottom line. Thus $-t'_{\eta} \geq 0$ (possibly $\tau_{\beta_1} - t'_{\beta_1}=0$ if $\beta_1$ is the first letter on the bottom of the block). In particular
\begin{equation}
\label{eq:h:2}
h_{\beta_1} \geq t_\alpha.
\end{equation}
Similarly,  $h_{\beta_2}\geq -t_\alpha'$. See~\Cref{fig:gluings:1}.

Therefore we can identify by translation the bottom right segment of $R_\alpha$ of length $t_\alpha$ with the bottom left segment of $R_{\beta_1}$ of the same length, and we identify by translation the top right segment of $R_\alpha$ of length $-t'_\alpha$ with the top left segment of $R_{\beta_2}$ of the same length.

{\bf The letter $\alpha$ appears at the extreme right of some block.} Up to a permutation of the blocks, the multi-permutation $\pi$ can be written as
$$
\pi=
\begin{pmatrix}**\alpha_1 \\ **\alpha_0
\end{pmatrix} \begin{pmatrix}**\alpha_2 \\ **\alpha_1
\end{pmatrix}  \dots 
\begin{pmatrix}**\alpha_{k-1} \\ **\alpha_{k-2}
\end{pmatrix} \begin{pmatrix}**\alpha_{k} \\ **\alpha_{k-1}
\end{pmatrix}, 
$$ 
where $\alpha_0,\ldots,\alpha_k$ are pairwise distinct elements of $\mathcal{A}$, $k$ is maximal, and $\alpha\in \{\alpha_0,\ldots,\alpha_k\}$. We claim that the other occurrences of $\alpha_0,\alpha_k$ are not on the extreme right of a block. This is the content of the next lemma.
\begin{lemma}\label{CN:irred}
Let $\pi$ be an irreducible multi-permutation.   There do not exists a subset of the blocks of the form (up to permutation of the blocks):
$$\begin{pmatrix}**\alpha_1 \\ **\alpha_0
\end{pmatrix} \begin{pmatrix}**\alpha_2 \\ **\alpha_1
\end{pmatrix}  \dots 
\begin{pmatrix}**\alpha_{k-1} \\ **\alpha_{k-2}
\end{pmatrix} \begin{pmatrix}**\ \alpha_{0} \\ **\alpha_{k-1}
\end{pmatrix}, 
$$ 
where $\alpha_0,\dots ,\alpha_{k-1}\in \mathcal{A}$ for some $k>1$.
\end{lemma}
\begin{proof}[Proof of~\Cref{CN:irred}]
Let $\tau$ be a suspension data. We analyze the first block. By definition, $t_{\alpha_1} = t'_{\alpha_0}$. Moreover, $t_{\alpha_1} - \tau_{\alpha_1} = t_\beta \geq 0$, where $\beta$ is the letter on the left of $\alpha_1$ on the top (if $\alpha_1$ is the unique letter on the top of the first block then $t_{\alpha_1} - \tau_{\alpha_1} = 0$).

For the bottom line, we also have $t'_{\alpha_0} - \tau_{\alpha_0} \leq 0$. Since $t_{\alpha_1} = t'_{\alpha_0}$ (see~\Cref{eq:equality:t}) we draw $t_{\alpha_1} - \tau_{\alpha_1} \geq 0 \geq t_{\alpha_1} - \tau_{\alpha_0}$, or
$$
\tau_{\alpha_1}\leq \tau_{\alpha_0},
$$
with equality if and only if the block is $\begin{pmatrix}\alpha_1 \\ \alpha_0
\end{pmatrix}$.

Similarly, we get
$$
\tau_{\alpha_0} \leq \tau_{\alpha_{k-1}} \leq \tau_{\alpha_{k-2}} \leq \dots \leq \tau_{\alpha_2} \leq \tau_{\alpha_1}\leq \tau_{\alpha_0}.
$$
If one inequality is strict then we get a contradiction. Otherwise, 
the blocks are
$$\begin{pmatrix}\alpha_1 \\ \alpha_0
\end{pmatrix} \begin{pmatrix}\alpha_2 \\ \alpha_1
\end{pmatrix}  \dots 
\begin{pmatrix}\alpha_{k-1} \\ \alpha_{k-2}
\end{pmatrix} \begin{pmatrix}\ \alpha_{0} \\ \alpha_{k-1}
\end{pmatrix}, 
$$ 
and the multi-permutation is not regular, hence not irreducible. The lemma is proved.
\end{proof}
We consider the rectangles $\cup_{i=0}^{k-1}R_{\alpha_i}$. The right boundary component consists of a vertical segment $l$ of length $\sum_{i=0}^{k-1} h_{\alpha_i}$. Moreover, for all $1\leq i \leq k-1$,~\Cref{eq:equality:t} gives  $t_{\alpha_i}'=t_{\alpha_{i+1}}$. Hence
$$
\sum_{i=0}^k h_{\alpha_i}=t_{\alpha_0}-t_{\alpha_k}'.
$$

Now we can identify this vertical component with subintervals of left components of some other rectangles as in the previous case. More precisely:

\begin{itemize}
\item We consider $\beta_1$ the letter of the right of $\alpha_0$ on the top line, \emph{i.e.} $\beta_1=\pi_{t,i}(\pi_{t,i}^{-1}(\alpha_0)+1)$ for a suitable $i$. It is well defined by hypothesis on $\alpha_0$. 
\item We consider $\beta_2$ the letter of the right of $\alpha_k$ on the bottom line, \emph{i.e.} $\beta_2=\pi_{b,j}(\pi_{b,j}^{-1}(\alpha_k)+1)$ for a suitable $j$. It is well defined by hypothesis on $\alpha_k$. 
\item We have  $h_{\beta_1}\geq t_{\alpha_0}$ and $h_{\beta_2}\geq -t_{\alpha_k}'$ (compare with~\Cref{eq:h:2}).
\item Therefore we can identify by translation the bottom  segment of $l$ of length $t_{\alpha_0}$ with the bottom left segment of $R_{\beta_1}$ of the same length, and we identify by translation the top segment of $l$ of length $-t_{\alpha_k}'$ with the top left segment of $R_{\beta_2}$ of the same length.
\end{itemize}

\subsubsection{Constructing the translation surface}
After gluing the horizontal and vertical edges, we observe that the left side of all rectangles is glued on the right side of some rectangle. Hence we have constructed a compact translation surface, with no boundary.

\begin{remark}
\label{rk:suspension:horizontal:interval}
Assume that $T$ has no connections (see the definition in \Cref{sec:Rauzy}).
In the situation where a vector $\tau\neq 0$ satisfies a weaker condition than that of~\Cref{eq:suspension}, namely with large inequalities, we can generalize the zippered rectangle construction in a similar way as in~\cite[Section 5.1]{BL09}. We replace each interval $I_i$ by a rectangle $W_i=I_i\times[-\varepsilon,\varepsilon]$. We define the rectangles $R_\alpha$ as before (note that some $R_\alpha$ might have zero height, but not all of them since $\tau\neq 0$) and the bottom of each $R_\alpha$ is glued on the top side of such rectangle, and the top of each $R_\alpha$ is glued on the bottom side of such rectangle. The left/right identification for the $(R_\alpha)_\alpha$ is done as before, and for each vertical side of $W_i$ we glue the top half with the bottom half by a half-turn, creating a singularity of angle $\pi$. We obtain a half-translation surface $S_\varepsilon$. Since $T$ has no connection, the only vertical saddle connections of the surface are the ones corresponding to the vertical sides of the rectangles $(W_i)_i$. When $\varepsilon$ tends to zero, the surface $S_\varepsilon$ tend to a translation surface $S$. Note that if $\tau$ is not a suspension, then $S$ necessarily has a horizontal saddle connection.
\end{remark}

\subsection{Admissible multi-intervals and zippered rectangles}
As in the classic case, the construction in~\Cref{sec:zippered} admits a converse: any translation surface $S$ equipped with a collection of admissible intervals can be reconstructed in this manner, namely $S=S(\pi,\lambda,\tau)$, with the first return map of the vertical translation flow recovering $T=(\pi,\lambda)$.
\begin{proposition}\label{intervals:to:pi_zeta}
Let $S$ be a translation surface and let $I_0,\ldots,I_{l-1}$ be disjoint open horizontal intervals such that:
\begin{itemize}
\item The left end points of $I_0,\ldots,I_{l-1}$ are singularities,
\item all vertical leaves of $S$ intersect one of the $I_i$,
\item the vertical leaf starting from the right end of each of the $I_j$ hits a singularity before intersecting any other $I_i$ (in the positive or negative direction).
\end{itemize}
Then there exists $(\pi,\zeta)$ such that $S$ is obtained from $(\pi,\zeta)$ by the Veech construction on the set of intervals $I_0,\ldots,I_{l-1}$.
\end{proposition}
\begin{proof}[Proof of~\Cref{intervals:to:pi_zeta}]
The proof is the same as in classical case $l=1$.
\end{proof}
We will say that the intervals $I_0,\ldots,I_{l-1}$ satisfying the above condition are {\em admissible}.

\begin{definition}
Let $S$ be a translation surface and let $p\in S$ be a singularity. A horizontal separatrix adjacent to $p$ is an equivalent class of horizontal segments whose left end is $p$, and such that two segments are equivalent if and only if they coincide on a subsegment whose left end is $p$.
\end{definition}
\begin{lemma}
\label{lm:admin}
Let $S$ be a translation surface that either does not contain any vertical saddle connection, or does not contain any horizontal saddle connection. Choose any set of $l>0$ distinct horizontal separatrices starting from some singularities of $S$. Then there exist admissible intervals $I_0,\ldots,I_{l-1}$, representatives of the horizontal separatrices. In particular, there exists a suspension datum $(\pi,\zeta)$ on a multi-IET on $l$ intervals such that $S$ is obtained from the Veech construction from $(\pi,\zeta)$.
\end{lemma}
\begin{proof}[Proof of~\Cref{lm:admin}]
We denote by $s_1,\ldots,s_l$ the separatrices. We consider $I_1$ representing $s_1$ and  satisfying the usual condition, \emph{i.e.} the vertical geodesic starting from $I_1$ hits a singularity before intersecting  $I_1$ again. Such interval exists by the hypothesis on the saddle connection and a classical argument.

The pair $(S,I_1)$ defines a zippered rectangle construction in the usual sense with rectangles $(R_\alpha)_\alpha$. For each $i=1,\ldots,l$, we consider a horizontal trajectory starting from a singularity and corresponding to the separatrix $s_i$. This trajectory first lies in a rectangle $R_{\alpha_i}$. When reaching the right side of this rectangle, we get an interval $I_i$. We observe that the intervals $I_1,\ldots,I_l$ satisfy the hypothesis since all $I_i$ for $i=1,\ldots,l$ are inside different rectangle defined by the first interval $I_1$.
If there are no horizontal saddle connections, then we can consider horizontal saddle connections representing the other separatrices, and we can make them long enough such that their endpoint belongs to $L$, since any infinite horizontal trajectory is dense and therefore will intersect $L$.
\end{proof}

\section{Rauzy--Veech induction}
\label{sec:Rauzy}

The aim of the Rauzy--Veech induction, as in the classical situation, is to understand the dynamics of a multi-IET by looking at the first return map on shorter and shorter intervals. One important feature we will ask for this induction is that the return maps are still multi-IET with bounded combinatorial complexity.
Actually, by choosing the small intervals carefully, they will have the same number of singularities than the multi-IET we started with.

\subsection{The induction}
For a classical interval exchange transformation $T$ on an interval $J=[0,s[$, the Rauzy induction $\mathcal R(T)$ is the first return map to $[0,x'[$ where $x'$ is the rightmost discontinuity point of $T$ or $T^{-1}$, assuming that these points are different. If they are the same, the induction is not well defined.
 We follow the same definition in our context.

Let $T=(\pi,\lambda)$ be a multi-IET defined over $l$ blocks with combinatorial data $\pi$ and $\lambda$. Fix $0\leq k < j$.  The Rauzy induction $\mathcal R_k(T)$ on the block $k$ is the first return map on $I'_0,\ldots,I'_{l-1}$, where $I_i=I'_i$ if $i\neq k$ and $I'_k\subset I_k$ is defined analogously as for the usual Rauzy induction. 
More precisely, denote by $T=(\pi,\lambda)$ and write the $k-$th block as:
$\begin{pmatrix}
*&\ldots&*&\alpha \\
*&\ldots&*&\beta  
\end{pmatrix}, $ and assume for instance that $\lambda_{\alpha}>\lambda_{\beta}$ (we will say, for short, $\alpha$ is winner, and $\beta$ is loser).
We obtain $T'=(\pi',\lambda')$ in the following way. To define $\pi'$, we first remove the label $\beta$ on the bottom line of the $k$ block of $\pi$. The label $\alpha$ is on the bottom line of a unique block $k'$ (we might have $k'\neq k$). We insert $\beta$ on the right of this label $\alpha$. We define $\lambda'$ to be $\lambda'_\alpha=\lambda_\alpha-\lambda_\beta$, and $\lambda'_\gamma=\lambda_\gamma$ for $\gamma\neq \alpha$. 
Note that Rauzy induction on the block $k$ might not be possible even for generic $\lambda$ and $\pi$ irreducible. Indeed, it is possible for a block to be of the form $\begin{pmatrix}
a \\ b
\end{pmatrix}
$.\\
For a move $(\alpha,\beta)$, where $\alpha$ is winner and $\beta$ is loser, we  define the matrix $V_{\alpha\beta}:=\mathrm{Id}+E_{\alpha\beta} \in \mathbb R^{\mathcal A}$. The lengths of the intervals before and after the induction are related as follows:
\begin{equation}
\label{eq:lengths:lambda}
\lambda' = V^{-1}_{\alpha\beta} \lambda.
\end{equation}
As for the case of classical interval exchange maps, {\em a connection} is a finite sequence $x_0, T(x_0),\ldots, T^m(x_0)$ where $x_0$ is a discontinuity point for $T^{-1}$, $m$ is a
non negative integer and $ T^m(x_0)$ is a discontinuity point for $T$. We say that the interval exchange map satisfies the Keane's i.d.o.c. property if it has no connections. We are mainly interested in the case of multiple blocks interval exchanges coming from a first return map of the vertical translation flow on $l$ admissible intervals $I_0,\dots,I_{l-1}$ in $S$. In this context, the Keane's property is equivalent to the property that there is no vertical saddle connections on $S$. The next lemma is a simpler version of~\cite[Theorem 23]{rauzy1979} adapted for multiple blocks interval exchanges.

\begin{lemma}
\label{lemme:rauzy}
Let $(\pi,\lambda)$ be an interval exchange on $l$ intervals $I_0,\ldots,I_{l-1}$ with no connections. Let $x$ be a discontinuity point of the map $T$ or $T^{-1}$ on the interval $I_k$. Then, iterating the Rauzy induction on the $k-$th interval only eventually puts the element $x$ at the right end of this interval.

Equivalently, let $S$ be a translation surface with no vertical saddle connections and let $(I_0,\ldots,I_{l-1})$ be a collection of admissible intervals. We replace $I_k$ by an interval $I'_k$ such that $(I_0,\ldots,I'_k,\ldots, I_{l-1})$ is still admissible. Then, there is a sequence of Rauzy induction on the $k-$th interval that changes $I_k$ to $I'_{k}$.
\end{lemma}
\begin{proof}[Proof of~\Cref{lemme:rauzy}]
Let us denote by $T^{(n)}=\mathcal{R}_k^n(T)$
the map after $n$ iterations of Rauzy inductions on the $k-$th block, and $I_k^{(n)}$ the corresponding $k-$th interval. If $x\in I_k^{(n)}$, then $x$ is still a discontinuity point for $T^{(n)}$ or its inverse (and not for both by the Keane's property), hence $T$ is well defined. If there exists $n$ such that $x\in I_k^{(n)}$ and $x \not\in I_k^{(n+1)}$, then $x$ is at the right end of the interval $I_k^{(n+1)}$ as desired. 

If for all $n>0$,  $x\in I_k^{(n)}$, then as in~\cite[Theorem 23]{rauzy1979}, there is a proper subset of letters $\mathcal{A}' \subset \mathcal{A}$ that are winner infinitely often, and the length of the intervals $I_{\alpha'}^{(n)}$, for any $\alpha'\in \mathcal A'$, tends to zero when $n$ tends to infinity, while the length of the other interval are constant for $n$ large enough. Note that in this case, the classical argument is valid because we only iterate on block $k$, hence if a letter is winner, it is either winner or loser in the following step, and eventually will become loser. This is not necessarily the case in general, see the discussion in the proof of \Cref{prop:multi:Keane}. 
For $n$ large enough, the top line and bottom line of $\pi^{(n)}$ consist of letters of $\mathcal{A}\backslash \mathcal{A'}$ on the left, and then letters of $\mathcal{A}'$ on the right. Then, $T^{(n)}$ has a connection, which implies that $T$ has a connection, which contradicts the hypothesis.
\end{proof}

\begin{proposition}\label{prop:rauzy:b:intervalles}
Let $S$ be a translation surface with no vertical saddle connections, and let $(I_0,\ldots,I_{l-1})$ be admissible intervals. Let $(I_0',\ldots,I'_{l-1})$ be another collection of admissible intervals, with $I_i'\subset I_i$ for all $0\leq i \leq l-1$. Then there exists a sequence of Rauzy moves that changes $(I_0,\ldots,I_{l-1})$ to $(I_0',\ldots,I'_{l-1})$. 
\end{proposition}
Note that this proposition can also be stated in the context of multi-IET, once properly defined the notion of admissible subintervals. This is left to the reader.

\begin{proof}[Proof of~\Cref{prop:rauzy:b:intervalles}]
We start from the vertical trajectory emanating from the right endpoint of $I_0'$ and that hits a singularity before intersecting any of the $I_j'$. If it doesn't intersect any of the $I_j$, we apply directly~\Cref{lemme:rauzy}. Otherwise, we consider the last intersection point $x$, and the vertical geodesic starting from $x\in I_j$ hits a singularity before intersecting any other $I_i$. Hence $x$ is a discontinuity point of the underlying interval exchange transformation on $l$ intervals. Then, by~\Cref{lemme:rauzy}, iterating the Rauzy induction on this interval shortens the interval $I_j$ until $x$ is its right end. Iterating this process, we obtain a sequence of Rauzy operations that changes $(I_0,\ldots,I_{l-1})$ to $(I_0',I_1'',\ldots,I_{l-1}'')$. We must have $I_k'\subset I_k''\subset I_k$. Then, we consider the vertical trajectory that starts from the right endpoint of $I_1'$. Note that it doesn't intersect $I_0'$ by hypothesis on $(I_0',\ldots,I'_{l-1})$. Then by the same procedure as before, there is a sequence of Rauzy operations that changes  $(I_0',I_1'',\ldots,I_{l-1}'')$ to $(I_0',I_1',I_2^{(3)}\ldots,I_{l-1}^{(3)})$.
Iterating the process eventually replaces $(I_0',I_1',I_2^{(3)}\ldots,I_{l-1}^{(3)})$ to $(I_0',\ldots,I'_{l-1})$.
\end{proof}

We also have the following proposition related to i.d.o.c. Keane's property.
\begin{proposition}\label{prop:multi:Keane}
Let $T=(\pi,\lambda)$ be a multi-interval exchange transformation with $\pi$ regular. Then the following are equivalents.
\begin{enumerate}
\item $T$ has no connections.
\item There exists an infinite sequence of multi-Rauzy moves such that all the intervals tends to zero.
\item For any infinite sequence of of multi-Rauzy moves all the intervals tends to zero.
\end{enumerate}
Moreover if $T$ has no connections then $T$ is minimal, and for any infinite sequence of multi-Rauzy moves, all letters are winner and loser infinitely often.
\end{proposition}

\begin{proof}[Proof of~\Cref{prop:multi:Keane}]
First, we remark that if $T$ has no connections, then it is necessary minimal. Indeed, we consider the first return map $T'$ to the interval $I_i$ (which is well defined because $T$ preserves the Lebesgue measure). The derivative map of $T'$ is the product of the derivative maps of $T$ along an orbit, thus this is $+1$.
To compute the singularities of $T'$, we have to consider first intersections with $I_i$ of the backward orbits of the singularities of $T$ (if the intersection exists). Since the number of blocks of $T$ is finite, there are a finite number of such intersections. Hence $T'$ has a finite number of singularities, and therefore is defined over {\em finitely} many intervals. Hence it is a classical interval exchange map. Since it has no connections, the map $T'$ is minimal. Furthermore, the assumption that no union of blocks is invariant imply that an infinite trajectory will visit (and therefore be dense in) any block. 

We assume (2), and suppose that there is a connection $c=(x_0,T(x_0),\ldots,T^k(x_0))$. After one step on multi-Rauzy induction, the new multi-interval exchange is a first return map of $T$ on a (union of) subintervals $\cup _i I_i'$, hence we still have a connection that we denote by $c'$ obtained by removing elements of $c$ that are not in $\cup_i I_i'$, or none of the elements of $c$ are in $\cup_i I_i'$.
 Denote by $T^{(n)}=(\pi^{(n)},\lambda^{(n)})$ the $n-$th iterate by the infinite sequence of multi-Rauzy moves. Since the length of the intervals tends to zero, there exists $n_0$ such that $c^{(n_0)}$ is a connection for $T^{(n_0)}$ that does not appear any more in $T^{(n_0+1)}$. In particular, the interval removed by the multi-Rauzy induction contains all the elements of $c^{(n_0)}$, hence a singularity for $T^{(n_0)}$ and a singularity for its inverse. In particular, the rightmost discontinuity of $T$ and $T^{-1}$ is the same, hence $T^{(n_0+1)}$ is not defined.
 
Now we assume (1) and prove (3). In the classical case, we use the fact that if a letter is winner for one step of Rauzy induction, then it is necessarily either winner or loser in the next step, hence eventually loser, and therefore its length is removed to the length of some other interval (the winner). Hence for a letter which is winner infinitely many time, the corresponding length $\lambda_{\alpha}^{(n)}$ tends to zero because it is loser infinitely many time. Here a letter might be winner, when inducing on block $i$, is neither winner of loser in the next step because we induce on another block, and the configuration might change when we come back inducing block $i$ after a long time, or we might (a priori) never induce again on block~$i$.

We first prove that if a letter $\alpha$ is winner an infinite number of time,  the length $\lambda_{\alpha}^{(n)}$ tends to zero. We assume that it is not the case, hence it is loser a finite number of time, then up to applying a finite number of steps for the multi-Rauzy induction, we can assume that~$\alpha$ is never loser and hence stays in the same block. So there is a block which is induced infinitely many times, for instance block 0, where $\alpha$ remains and is always winner when we apply $\mathcal{R}_0$. We can assume that $\alpha$ is on the bottom. By hypothesis, the length $|I_0^{(n)}|$ of the block 0,  does not tend to zero, and is non-increasing and non-stationary. Denote by $x$ its limit. This limit $x$ can be seen as an element of $I_0$ and we may consider the orbit of $x$ by~$T$. Then by minimality either an iterate of $x$ by $T$ is in the block 0 in the interval $]0,x[$, or an iterates of $x$ is a singularity. In the first case, the same is true for any $y$ close enough to~$x$. Since $\alpha$ is infinitely a winner and is on the bottom, iterates of $x_n=|I_0^{(n)}|$ by $T$ reach a singularity before falling in $]0,x[$. This is a contradiction because we can have $y=x_n$. 
In the second case, we extend $T$ by continuity on the right and we obtain an iterates for the extended map $\widetilde{T}$ that is in $]0,x[$ and the proof is similar. Hence for a letter which is winner infinitely many time, the length of the interval tends to zero even if it might not be loser infinitely many time.

Now we consider an infinite sequence of multi-Rauzy moves and show that each letter is winner infinitely many times and we induce on each blok infinitely many time. After a finite number of multi-Rauzy moves, we can assume that a letter is either never winner nor loser, or it is winner an infinite number of times. Note that as in the classical case, if a letter is infinitely many time loser, the corresponding length tends to zero hence, the letter must be infinitely time winner.
\begin{itemize}
\item
Assume that on a block $i$ there are letters of both types, then is is exactly the same case as the classical one: the letters that are never winner are on the left of the letters that are infinitely many times winner. Since the length of the intervals corresponding to the infinitely winner letters tends to zero, we must have a connection. 
\item Assume that on a block $i$ there are only letters that are never winner or loser, then by the regularity hypothesis of $\pi$, there is another block on which the letters of both type appears, and therefore there is a connection. 
\end{itemize}
So we have proven that if there are no connections all letters are infinitely many time winner and the length of the corresponding intervals tends to zero. In particular the total length of each block tends to zero, which means that we induce on each block infinitely many time.
If there is a letter which is loser only a finite number of times. Then after some steps of multi-Rauzy moves it is never loser, but infinitely many times winner. Then it is necessary the leftmost letter for $\pi^{(n)}$, on top and on bottom, and therefore it is also the case for $\pi$. This case was excluded since $\pi$ is regular.
\end{proof}

\subsection{Induction on the set of suspension data}

The Rauzy induction on the set of multi-IET has a natural extension on the set of suspension data. More precisely. Let $T=(\pi,\lambda)$ be a multi-IET, with $\pi$ admissible, and let $\tau$ be a suspension datum. Denote by $T'=\mathcal{R}_k(T)=(\pi',\lambda')$ the image of $T$ by the Rauzy induction on the block $k$, and $\lambda'=V_{\alpha\beta}^{-1}\lambda$ (see~\Cref{eq:lengths:lambda}). We define the Rauzy--Veech induction for $(\pi,\zeta)=(\pi,\lambda+i\tau)$ on the block $I_k$ by $$
\mathcal{R}_k(\pi,\zeta)=(\pi',V_{\alpha\beta}^{-1}\lambda+iV_{\alpha\beta}^{-1}\tau).
$$
The following lemmas are similar to the classical case and left to the reader. 

\begin{lemma}
\label{lm:fpi:invariant}
Let $\pi$ and $\pi'$ be two multi-permutations related by a Rauzy move: $\pi' = \mathcal R_{\varepsilon,k}(\pi)$. We have the following properties:
\begin{enumerate}
    \item The subspace defined by~\Cref{eq:sev:F}, is stable by the Rauzy induction in the sense that $V_{\alpha\beta}^{-1}(F_\pi) = F_{\pi'}$.
    \item \Cref{eq:suspension} are invariant by the Rauzy--Veech induction, \emph{i.e.} if $\zeta$ satisfies $E(\pi)$, then $\zeta'=V_{\alpha\beta}^{-1}$ satisfies $E(\pi')$.
    \item If $\pi$ is irreducible then $\pi'$ is irreducible.
\end{enumerate}
\end{lemma}

\begin{lemma}
\label{rk:isometric}
The  two  translation  surfaces  $S(\pi,\zeta)$  and
$S(\mathcal{R}_k(\pi,\zeta))$ are naturally isometric (as translation surfaces), namely they define the same point in the moduli space $\mathcal{H}_g$ containing the surfaces.
\end{lemma}

Similarly to~\Cref{eq:lengths:lambda}, the heights of the rectangles before and after the induction are related as follows:
\begin{equation}
\label{eq:lengths:h}
h' = {}^tV_{\alpha\beta} h.
\end{equation}

\section{Rauzy classes}
\label{sec:Classes}
Let $\pi$ be an irreducible multi-permutation. We denote by $C(\pi)$ the set of all multi-permutations obtained from $\pi$ by sequences of possible Rauzy moves.

In this section, we generalize two results that are known in the classical case.
\begin{enumerate}
\item $C(\pi)$ is actually a class, \emph{i.e.} for any $\pi'\in C(\pi)$, we have $\pi\in C(\pi')$.
\item The classification of Rauzy classes in terms of connected components of strata.
\end{enumerate}

\subsection{Irreducible multi-permutations and framed surfaces}
Let $\pi$ be an irreducible multi-permutation and $\zeta$ be a suspension datum, we define $\Sf(\pi,\zeta)$ the framed translation surface obtained by the Veech construction (see~\Cref{sec:zippered}), where the horizontal separatrices are labeled according to the alphabet $\mathcal A$ over which $\pi$ is defined. More, precisely, if
$$\pi = \begin{pmatrix} x_0*** \\ y_0***
\end{pmatrix}\begin{pmatrix} x_1*** \\ y_1***
\end{pmatrix}\begin{pmatrix} x_{l-1}***\\ y_{l-1}***
\end{pmatrix},
$$
then, we have:
\begin{enumerate}
\item the separatrices corresponding to the left ends of the blocks are labeled by the pairs $(x_0,y_0), \dots ,(x_{l-1},y_{l-1})$.
\item all other separatrices correspond to a unique rectangle in the Veech construction, and are labeled accordingly to the corresponding letter (which is not in $\{x_0,\dots ,y_{l-1}\}$).
\end{enumerate}

We denote by $\Hf$ the moduli space of translation surfaces with such markings (see~\Cref{sec:def:background} for the moduli space of translation surfaces). This moduli space is naturally stratified by the set of degrees $\kappa$ of the zeroes. We will simply denote a stratum by $\Hf(\kappa)$.

The next results are analogous to~\Cref{intervals:to:pi_zeta}  and ~\Cref{rk:isometric}, but adapted to the setting of framed translation surfaces.

\begin{proposition} \label{prop:interval:to:pi:zeta:framed}
let $S^{\mathrm fra}\in \Hf$ be a framed translation surface, \emph{i.e.} with $l$ horizontal separatrices doubly labeled and the other separatrices with a simple label. Consider $I_0,\ldots,I_{l-1}$ be as in \Cref{intervals:to:pi_zeta} with the intervals corresponding to the doubly labeled separatrices. Then there exists a unique $(\pi,\zeta)$ such that $S^{\mathrm fra}$ is obtained from $(\pi,\zeta)$ be the framed Veech construction on the set of intervals $I_0,\ldots,I_{l-1}$.    
\end{proposition}
Note that the difference with~\Cref{intervals:to:pi_zeta} is the unicity of $\pi$: in~\Cref{intervals:to:pi_zeta}, $\pi$ is defined up to a change of labels, while in this case, the letters in $\pi$ are naturally inherited from the labels of the separatrices.

\begin{lemma}
For any suspension datum $\zeta$ for $\pi$ and any $k\in \{0,\ldots,l-1\}$, such that $\mathcal{R}_k(\pi,\zeta)$ is well defined, we have $\Sf(\mathcal{R}_k(\pi,\zeta))=\Sf(\pi,\zeta)$ in $\Hf$. \end{lemma}

\subsection{Rauzy classes}
We show that $C(\pi)$ is actually a class.
\begin{theorem}
\label{thm:class}
Let $\pi$ be an irreducible combinatorial datum, if $\pi'\in C(\pi)$ then $\pi\in C(\pi')$.
\end{theorem}
\begin{proof}[Proof of~\Cref{thm:class}]
It is enough to consider the case where $\pi'$ is the image of $\pi$ by an elementary move of the Rauzy induction. By irreducibility, there exist a suspension datum $\zeta$ and $k\in \{0,\dots ,l-1\}$ such that $\mathcal{R}_k(\pi,\zeta)=(\pi',\zeta')$.
We consider the corresponding surface $\Sf(\pi,\zeta) \in \Hf$. Since $\Hf$ is a finite covering of $\mathcal{H}_g$, it admits a finite measure that is invariant under the Teichmüller geodesic flow $g_t$. Recall that $g_t S(\pi,\zeta) = S(\pi,g_t\zeta)$ where
$g_t\zeta =g_t(\lambda,\tau)= (e^t\lambda,e^{-t}\tau)$. The action of $g_t$ on $\Hf$ is the same (it preserves the marking).

Local coordinates for the stratum are given by pairs $\zeta=(\lambda,\tau)$. Thus, up to slightly change $\zeta$, we can assume that the image of $\Sf(\pi,\zeta)$ under the Teichmüller geodesic flow is recurrent in $\Hf$. 
Hence there exists $t>0$ arbitrarily large such that $\Sf_t:=g_t \Sf(\pi',\zeta')=\Sf(\pi',g_t\zeta')$ belongs to a given neighborhood of $\Sf(\pi,\zeta)$. In particular, there exists $\zeta''$ close to $\zeta$ such that $\Sf_t=\Sf(\pi,\zeta'')$. It can be interpreted in terms of first return maps to an admissible family of intervals as follows:
\begin{itemize}
\item $(\pi',g_t\zeta')$ appears as the first return map to a family of (very long) multi-interval $\mathcal{I'}$.
\item $(\pi,\zeta'')$ appears as the first return map to a multi-interval $\mathcal{I''}$ whose lengths are close to the ones of $\mathcal{I}$.
\item Since the surfaces are {\em framed} translation surfaces, $\mathcal{I''} \subset \mathcal{I'}$ in the sense that, for every $i=0,\ldots,l-1$,  $I''_i \subset I'_i$.
\end{itemize}
Hence, by~\Cref{prop:rauzy:b:intervalles} and \Cref{prop:interval:to:pi:zeta:framed}, there exists a sequence of combinatorial Rauzy moves sending $\pi'$ to $\pi$.
\end{proof}

\subsection{Connected components}

In this last subsection, we will prove
\begin{theorem}
\label{thm:connected:component}
Multi-Rauzy classes are in one to one correspondence with the connected components of the strata of $\Hf$.
\end{theorem}
This statement is analogous to the main statement of \cite{B_labeled}. The idea of the proof is to reduce to this theorem.
Before giving the proof, we introduce the notion of splitting and merging.

Let $\pi$ be a combinatorial datum defined over the alphabet $\mathcal{A}$, on $l$ blocks. Let $z\in \mathcal{A}$ be a letter which does not appear on the left end of any blocks of $\pi$. Let $x,y\not \in \mathcal{A}$ be two symbols. We can define a combinatorial datum on $l+1$ blocks by {\em splitting} $z$ in $x,y$ in the following way:
$$\pi=\begin{pmatrix}**z** \\ ***
\end{pmatrix}\dots \begin{pmatrix} ****\\ **z**
\end{pmatrix} \rightarrow
\tilde{\pi}=\begin{pmatrix}**y** \\ ***
\end{pmatrix}\dots \begin{pmatrix} ****\\ **x**
\end{pmatrix} \begin{pmatrix}x \\ y
\end{pmatrix}
$$
The reverse operation, erasing the last block, if it is of the form $\begin{pmatrix}
    x\\ y
\end{pmatrix}$, and replacing the corresponding letters $x,y$  by a single letter $z$ is called \emph{merging} letters.

\begin{lemma}
\label{lm:merging}
Let $\pi$ be a combinatorial datum, and $\tilde{\pi}$ obtained from $\pi$ by splitting a letter $z$ into a pair of letters $x,y$. Then splitting the letter $z$ into $x,y$ induces a map from the Rauzy class $C(\pi)$ to the Rauzy class $C(\tilde{\pi})$. 
\end{lemma}
\begin{proof}[Proof of~\Cref{lm:merging}]
We consider a combinatorial Rauzy move $\mathcal{R}_{\varepsilon,i}$ on $\pi$, for $\varepsilon\in \{t,b\}$ and $i\in \{0,\dots ,l-1\}$. If $z$ is not winner, then it is clear that the splitting of $z$ into $x,y$ on $\mathcal{R}_{\varepsilon,i}(\pi)$ is $\mathcal{R}_{\varepsilon,i}(\tilde{\pi})$.

Otherwise, say $\varepsilon=t$, and $i=0$. We have:
$$\pi=\begin{pmatrix} **z \\ **\beta
\end{pmatrix}\dots \begin{pmatrix} ****\\ **z**
\end{pmatrix} \longrightarrow  \mathcal{R}_{\varepsilon,i}(\pi)=\begin{pmatrix} **z \\ **
\end{pmatrix}\dots \begin{pmatrix} ****\\ **z\beta**
\end{pmatrix}
$$
On the level of the splitting of $\pi$, we have:
$$\tilde{\pi}=\begin{pmatrix} **y \\ **\beta
\end{pmatrix}\dots \begin{pmatrix} ****\\ **x**
\end{pmatrix} \begin{pmatrix}x \\ y
\end{pmatrix}
\longrightarrow \mathcal{R}_{\varepsilon,i}(\tilde{\pi})= \begin{pmatrix} **y \\ **
\end{pmatrix}\dots \begin{pmatrix} ****\\ **x**
\end{pmatrix}\begin{pmatrix}x \\ y \beta
\end{pmatrix}
$$
Then applying $\mathcal{R}_{t,l-1}$ on the latter datum gives the splitting of $\mathcal{R}_{\varepsilon,i}(\pi)$, namely  $\widetilde{\mathcal{R}_{t,0} (\pi)} = \mathcal{R}_{t,l-1}\circ \mathcal{R}_{t,0}(\tilde{\pi})$ This ends the proof.
\end{proof}
\begin{lemma}\label{multi:rauzy:class:from:rauzy:class}
Let $\pi$ be an irreducible combinatorial datum  on $l$ blocks. There exists a sequence of Rauzy moves on the block $l-1$, that leads to the element $\pi'$ such that
\begin{itemize}
\item $\pi'$ is irreducible,
\item the block $l-1$ is of the form $\begin{pmatrix} x \\ y
\end{pmatrix}
$.
\end{itemize}
In particular, according to~\Cref{lm:merging}, $C(\pi)$ is obtained from a standard Rauzy class by splitting a sequence of letters.
\end{lemma}
\begin{proof}[Proof of~\Cref{multi:rauzy:class:from:rauzy:class}]
We write the last block as $\begin{pmatrix}x\ a_1\ \dots \ a_m \\ y\ b_1\ \dots\  b_n
\end{pmatrix}
$, with $m,n\geq 0$. At each step, either the loser stays in this block or the loser leaves this block. We only need to show that if $m,n$ are not both equal to zero, we can show that one letter will eventually leave the block. We then  conclude by induction.
\begin{itemize}
\item if $a_m$ and $b_n$ appear only once on the block, then any Rauzy move will make the loser leave the block.
\item if for instance $a_m$ appears only once on the block and $b_n$ appears twice. Then the ``top'' move is possible (the value $\lambda_{b_n}$ is free) and $b_n$ leaves the block.
\item if both $a_m,b_n$ appear twice, any move will preserve the number of elements. Observe that there must be an element, in $a_1,\dots ,b_n$ that appears only once, otherwise there is no possible suspension datum so $\pi$ is not irreducible. We can assume that the element appears in the top and denote it by $a$. We fix a suspension datum $\zeta$ so that the surface $S(\pi,\zeta)$ has no vertical saddle connections. The right end of the subinterval corresponding to $a$ is a discontinuity point of the first return map, hence by~\Cref{lemme:rauzy}, we can iterate the Rauzy induction on the block until the interval, hence the letter $a$ is the rightmost. Note that during the process, this interval will be unchanged since $a$ is not winner. Hence we are in one of the first two cases.
\end{itemize}
This proves the lemma.
\end{proof}
Let $C$ be a multi-Rauzy class. For $\pi\in C$ we consider the set $\mathcal S(\pi)$ of suspension data for $\pi$ (see~\Cref{eq:suspension}). 
The image of $\mathcal S(\pi)$ by $\Sf$ is connected (since $\mathcal S(\pi)$ is convex and $\Sf$ is continuous), and by~\Cref{multi:rauzy:class:from:rauzy:class} if $\pi'$ is a successor of $\pi$ in $C(\pi)$, then $\Sf(\mathcal S(\pi))$ and $\Sf(\mathcal S(\pi'))$ intersect. Therefore $\cup_{\pi \in C}\Sf(\pi)$ is a subset of a connected component of $\Hf$. 

Furthermore, if $\tilde{\pi}$ is a splitting of $\pi$, then up to a change of labels, we have $\Sf(\mathcal S(\pi))=\Sf(\mathcal S(\tilde \pi))$ in $\Hf$.

\begin{proof}[Proof of~\Cref{thm:connected:component}]
Let $C$ be a multi-Rauzy class, and $C_0$ be a standard Rauzy class as in~\Cref{multi:rauzy:class:from:rauzy:class}. By the above observation:
$$\Sf(\cup_{\pi_0\in C_0}S(\pi_0))\subset \Sf(\cup_{\pi \in C}S(\pi))\subset \mathcal{C},$$
where $\mathcal{C}$ is a connected component of $\Hf$. From~\cite{B_labeled},
$C_0$ is uniquely determined by $\mathcal{C}$. Since there cannot be two multi-Rauzy classes that are obtained as splittings of $C_0$, we conclude the proof of the theorem.
\end{proof}

\subsection{Reduced multi-Rauzy class vs labeled multi-Rauzy class}

As in the classical case, we distinguish \emph{labeled} Rauzy classes and \emph{reduced} Rauzy classes (for which one consider elements up to a permutation of the letters in the alphabet). Note that in our case, we must take into account that there are several blocks.

We will say that
$\pi=((\pi_{t,i})_{i\in\{0,\ldots,l-1\}},
(\pi_{b,i})_{i\in \{0,\ldots, l-1\}})$ 
and $\pi'=((\pi'_{t,i})_{i\in\{0,\ldots,l-1\}},(\pi'_{b,i})_{i\in \{0,\ldots, l-1\}})$ are equivalent $\pi\sim \pi'$ 
if there exists a permutation $\tau$ of $\{0,\ldots, l-1\}$ and a permutation $\sigma$ of $\mathcal{A}$ such that 
$$\forall \varepsilon\in \{t,b\}, \forall i\in \{0,\ldots,l-1\},\ \pi'_{\varepsilon,t}=\sigma \circ \pi_{\tau^{-1}(i),t}$$
In particular, if the block $i$ of $\pi$ is
$$\begin{pmatrix}
a_1&\ldots&a_m \\ b_1&\ldots&b_n
\end{pmatrix}$$
then the block $\tau(i)$ of $\pi'$ is
$$\begin{pmatrix}
\sigma(a_1)&\ldots&\sigma(a_m) \\ \sigma(b_1)&\ldots&\sigma(b_n)
\end{pmatrix}.$$

Note that $\sigma$ uniquely defines $\tau$ because if $\pi\sim \pi'$ and $\alpha$ is on the top line of the block $i$, then the block containing $\sigma(\alpha)$ on its top line is unique and is, by definition, $\tau(i)$. In particular we will just write $\pi':= \sigma\circ \pi$.

The reduced multi-Rauzy class is the quotient of $C$ by this equivalent relation.

\section{Invariant antisymmetric form}
\label{sec:Invariant antisymmetric}
\label{sec:invariant:form}

\subsection{The antisymmetric matrix $\Omega_\pi$}
Let $\pi$ be an irreducible multi-permutation and $\zeta=\lambda+i\tau$ be a suspension datum. We denote by $h$ the vector giving the height of the rectangles in the Veech construction (see~\Cref{eq:h}).
We define a matrix $\Omega_\pi$, depending only on $\pi$, such that $\Omega_\pi \lambda=\delta$ where $\delta$ is the (generalized) translation vector, $\Omega_\pi(\tau)=-h$, and $\Omega_\pi$ is invariant by the multi-Rauzy induction, i.e. if $\pi,\pi'$ are two consecutive combinatorial data, and $V$ is the corresponding Rauzy--Veech matrix ($V\lambda'=\lambda$), then $^tV\Omega_{\pi}V=\Omega_{\pi'}$.

\begin{definition}
\label{def:Omega}
For a letter $\alpha \in \mathcal A$, we will denote by $\alpha^{t}$ the index of the block that contains it on top row. That is to say, $\alpha \in \mathrm{Im}(\pi_{t,\alpha^t})$. We define similarly $\alpha^b$.

For $\varepsilon,\varepsilon'\in \{t,b\}$ we define the number $\omega_{\varepsilon,\varepsilon'}(\alpha,\beta)$ as follows. If $\alpha^\varepsilon\neq \beta^{\varepsilon'}$  then $\omega_{\varepsilon,\varepsilon'}(\alpha,\beta)=0$. Otherwise, there are six possibilities:
$$
\omega_{\varepsilon,\varepsilon'}(\alpha,\beta): = \left\{
\begin{array}{rllll}
\scriptstyle{1/2} & \mathrm{if} & (\varepsilon,\varepsilon')=(t,t) & \mathrm{and} & \pi_{t,\alpha^t}^{-1}(\alpha) < \pi_{t,\beta^t}^{-1}(\beta), \\
-\scriptstyle{1/2} & \mathrm{if} & (\varepsilon,\varepsilon')=(t,t) & \mathrm{and} & \pi_{t,\alpha^t}^{-1}(\alpha) > \pi_{t,\beta^t}^{-1}(\beta), \\
-\scriptstyle{1/2} & \mathrm{if} & (\varepsilon,\varepsilon')=(b,b) & \mathrm{and} & \pi_{b,\alpha^b}^{-1}(\alpha) < \pi_{b,\beta^b}^{-1}(\beta), \\
\scriptstyle{1/2} & \mathrm{if} & (\varepsilon,\varepsilon')=(b,b) & \mathrm{and} & \pi_{b,\alpha^b}^{-1}(\alpha) > \pi_{b,\beta^b}^{-1}(\beta), \\
-\scriptstyle{1/2} & \mathrm{if} & (\varepsilon,\varepsilon')=(t,b), \\
\scriptstyle{1/2} & \mathrm{if} & (\varepsilon,\varepsilon')=(b,t). \\
\end{array} \right.
$$
The matrix $\Omega_\pi\in M(\mathbb{Z}^\mathcal{A})$ is defined by $(\Omega_{\pi})_{\alpha,\beta}:=\sum_{\varepsilon,\varepsilon'\in \{t,b\}}\omega_{\varepsilon,\varepsilon'}(\alpha,\beta)$. By construction, it is anti-symmetric.
\end{definition}

\begin{example}
\label{ex:omega}
To clarify this definition, we provide a few instructive examples.
\begin{enumerate}
\item If $\pi$ contains two blocks of the following form
$$\begin{pmatrix}
*\ \beta\ **\ \alpha\ ***\\
*****\ \beta\ ***
\end{pmatrix} \begin{pmatrix}
******\\
***\ \alpha\ ***
\end{pmatrix}$$ 
then $(\Omega_{\pi})_{\alpha,\beta}=\omega_{t,t}(\alpha,\beta) + \omega_{t,b}(\alpha,\beta) + \omega_{b,t}(\alpha,\beta) + \omega_{b,b}(\alpha,\beta) = -1/2-1/2+0+0=-1$.
\item If $\pi$ contains a block of the following form
$$\begin{pmatrix}
*\ \alpha\ **\ \beta\ ***\\
*\ \beta\ **\ \alpha\ ***
\end{pmatrix}$$ 
then $(\Omega_{\pi})_{\alpha,\beta} = 1/2+1/2-1/2+1/2=1$.
\item If $\pi$ contains a block of the following form
$$\begin{pmatrix}
**\ \alpha\ *\ \beta\ **\\
**\ \alpha\ *\ \beta\ ***
\end{pmatrix}$$ 
then $(\Omega_{\pi})_{\alpha,\beta}=1/2-1/2+1/2-1/2=0$.

Observe that in the two last cases, the definition coincides with the opposite of the classical intersection number, and it corresponds to the definition of $\Omega$ in the classical interval exchange transformation case.
\end{enumerate}
\end{example}

\subsection{Invariance of $\Omega_\pi$}
The constructed matrix $\Omega_\pi$ is invariant by the Rauzy induction, namely
\begin{proposition}
\label{prop:invariance:omega}
If $V\in M(\mathbb Z^{\mathcal A})$ is the Rauzy matrix associated to a Rauzy move $\pi\to\pi'$ then
$^tV\Omega_{\pi}V=\Omega_{\pi'}$.
\end{proposition}

\begin{proof}[Proof of~\Cref{prop:invariance:omega}]
Denote as usual by $(\alpha,\beta)$ the pair (winner, loser), we have $V=I_d+E_{\alpha\beta}$. 
Denote by $\Omega_\pi'=^tV\Omega_{\pi}V$. We obtain $\Omega'$ from $\Omega_\pi$ by adding the column $C_\alpha$ to the column $C_\beta$, then adding the resulting line $L_{\alpha}$ to the line $L_{\beta}$.
Hence we only need to check that $(\Omega_{\pi'})_{i,\beta}=(\Omega_{\pi})_{i,\beta}+(\Omega_{\pi})_{i,\alpha}$ for all $i\neq \beta$.
Without loss of generality, we can assume that the move is $\mathcal{R}_t$. Note that in this case, the elements $\omega_{t,b}(i,\beta)$ and $\omega_{b,b}(i,\beta)$ are the only ones that change after the induction.  There are two cases to consider.
\begin{enumerate}
\item We assume that we have the following configuration
$$\begin{pmatrix}
*****\ \alpha\\
**\ \alpha\ ****\ \beta
\end{pmatrix}.$$
If $i^\varepsilon\neq \alpha^t$ , then $\omega_{\varepsilon,\varepsilon'}(i,\alpha)=\omega_{\varepsilon,b}(i,\beta)=0$ and it remains zero after the Rauzy move, and 
$\omega_{\varepsilon,t}(i,\beta)$, that might be nonzero, does not change neither.
Assume  that either $\varepsilon=t$ or $\varepsilon=b$ and $i$ is on the left of $\alpha$ on the bottom line. Then $\omega_{\varepsilon,t}(i,\alpha)+\omega_{\varepsilon,b}(i,\alpha)=0$ and we see that $\omega_{\varepsilon,b}(i,\beta)$ is invariant by the Rauzy move. 
Now if $\varepsilon=b$ and $i$ is between  $\alpha$ and  $\beta$ in the bottom line. Then $\omega_{\varepsilon,t}(i,\alpha)+\omega_{\varepsilon,b}(i,\alpha)=1$ and $\omega_{\varepsilon,b}(i,\beta)$ changes from $-1/2$ to $1/2=-1/2+1$.
Also, $\omega_{\varepsilon,t}(i,\beta)$ is invariant.

Summing up the contributions we get that $(\Omega_{\pi'})_{i,\beta}=(\Omega_{\pi})_{i,\beta}+(\Omega_{\pi})_{i,\alpha}$.
\item The second case is the following configuration:
$$\begin{pmatrix}
*****\alpha\\
*****\beta
\end{pmatrix}  \ \begin{pmatrix}
*****\\
**\alpha**
\end{pmatrix}$$
If an occurence of $i$ is not in one of the two blocks, then its contribution to $\Omega_{i,\alpha}$ is zero, and its contribution do $\Omega_{i,\beta}$ does not change.
If $i^\varepsilon=\alpha^t$ , we see that $\omega_{\varepsilon,b}(i,\alpha)=\omega_{\varepsilon,b}'(i,\beta)=0$, and $\omega_{\varepsilon,b}(i,\beta)=-\omega_{\varepsilon,t}(i,\alpha)$, hence 
$$\omega_{\varepsilon,t}'(i,\beta)+\omega_{\varepsilon,b}'(i,\beta)=\omega_{\varepsilon,t}(i,\beta)+\omega_{\varepsilon,b}(i,\beta)+\omega_{\varepsilon,t}(i,\alpha)+\omega_{\varepsilon,b}(i,\alpha).$$
If $i^\varepsilon=\alpha^b$ it is similar.

Summing up the contributions we get that $(\Omega_{\pi'})_{i,\beta}=(\Omega_{\pi})_{i,\beta}+(\Omega_{\pi})_{i,\alpha}$.
\end{enumerate}
The proof of~\Cref{prop:invariance:omega} is now complete.
\end{proof}
As in the classical case, we can recover the heights of the rectangles and the translation lengths from the suspension data $(\lambda,\tau)$ with the matrix $\Omega_\pi$.
\begin{proposition}
\label{prop:omega:tau:h}
$\Omega_\pi \tau=-h$ and $\Omega_\pi \lambda=\delta$.
\end{proposition}
\begin{proof}[Proof of~\Cref{prop:omega:tau:h}]
We prove the first equality.  By definition, $\Omega_\pi (\tau)_\alpha = \sum_\beta (\Omega_{\pi})_{\alpha,\beta} \tau_\beta = 
\sum_\beta \sum_{\varepsilon,\varepsilon'\in \{t,b\}}\omega_{\varepsilon,\varepsilon'}(\alpha,\beta) \tau_\beta$.

We denote by $i$ (resp. $j$), the index of the block where $\alpha$ appears on the bottom (resp. top). Then
$$
h_\alpha =  - \sum_{\pi_{b,i}^{-1}(\beta) < \pi_{b,i}^{-1}(\alpha)} \tau_\beta + \sum_{\pi_{t,j}^{-1}(\beta) < \pi_{t,j}^{-1}(\alpha)} \tau_\beta,
$$
Let $\beta \in \mathcal A$. If $\beta$ does not appear on the top of the block $I_j$ nor the bottom of the block $I_i$ then $(\Omega_{\pi})_{\alpha,\beta} = 0$. We first assume that $i=j$ ({\em i.e.} $\alpha$ appears on the top and on the bottom of the same block). We observe that permuting the two lines multiplies both results $h_\alpha,\ (\Omega_\pi \tau)_\alpha$ by the same value $-1$. Thus, up to these symmetries, there are four cases to consider:
$$
\begin{pmatrix}
**\ \alpha\ *\ \beta\ *\\
**\ \beta\ *\ \alpha\ \ *
\end{pmatrix}, \
\begin{pmatrix}
**\ \beta\ *\ \alpha\ *\\
**\ \beta\ *\ \alpha\ *
\end{pmatrix},\ 
\begin{pmatrix}
**\ \alpha\ *\ \beta\ *\\
**\ \alpha\ *\ \beta\ *
\end{pmatrix}, \
\begin{pmatrix}
*\ \alpha\ *\ \beta\ *\\
*\ \alpha\ **
\end{pmatrix}.
$$
For each case, we compute the value of the intersection form $(\Omega_{\pi})_{\alpha,\beta}$ (see~\Cref{ex:omega}). It gives $1$ for the first block, and $0$ for all the other ones. On the other hand, in the formulae for $h_\alpha$, the coefficient for $\tau_\beta$ is $-1$ for the first permutation, and $0$ for the other ones. This covers all cases when $i=j$ and we have $h_\alpha=-(\Omega_\pi \tau)_\alpha$ as desired.

Now, if $i\neq j$ the situation is very similar. There are more cases to consider:
$$
\begin{array}{llll}
\begin{pmatrix}
*\ \alpha\ *\ \beta\ *\\
*\ \beta\ **
\end{pmatrix}  \begin{pmatrix}
**\\
*\ \alpha\ \ *
\end{pmatrix}, &
\begin{pmatrix}
*\ \beta\ *\ \alpha\ *\\
*\ \beta\ **
\end{pmatrix}  \begin{pmatrix}
**\\
*\ \alpha\ \ *
\end{pmatrix}, &
\begin{pmatrix}
*\ \alpha\ *\ \beta\ *\\
***
\end{pmatrix}  \begin{pmatrix}
***\\
*\ \beta\ *\ \alpha\ \ *
\end{pmatrix}, \\
\begin{pmatrix}
*\ \beta\ *\ \alpha\ *\\
***
\end{pmatrix}  \begin{pmatrix}
**\\
*\ \alpha\ \ *
\end{pmatrix}, &
\begin{pmatrix}
*\ \alpha\ *\ \beta\ *\\
**
\end{pmatrix}  \begin{pmatrix}
**\\
*\ \alpha\ \ *
\end{pmatrix}, & 
\begin{pmatrix}
*\ \alpha\ **\\
*\ \beta\ *
\end{pmatrix}  \begin{pmatrix}
***\\
**\ \alpha\ \ *
\end{pmatrix}.
\end{array}
$$
Again, for each case, we compute the value of the intersection form $(\Omega_{\pi})_{\alpha,\beta}$. According to~\Cref{ex:omega}, in each cases, it gives the opposite of the coefficient for $\tau_\beta$ in the formulae for $h_\alpha$. Finally we have completed the proof and $h = -\Omega_\pi (\tau)$.

The proof of the second equality $\Omega_\pi \lambda=\delta$ is the same: compare~\Cref{eq:delta} and~\Cref{eq:h}.
\end{proof}

\subsection{Paths and homology}
The geometric interpretation of the matrix $\Omega_\pi$ is more subtle and, as we shall see, corresponds to half-intersections. Let $S=S(\pi,\lambda,\zeta)$ be a suspension.

We consider the polygonal model given by the suspension data $(\lambda,\tau)$ explained in~\Cref{sec:polygonal}. To each interval of $\mathcal{I}=(I_i)_{i=0,\dots,l-1}$ we denote the leftmost point of $I_i$ by $p_i$.

For a letter $\alpha \in \mathcal A$, we will denote by 
$p_{\alpha^t}$ the singularity $p_i$ where $i$ is the label of the block containing $\alpha^t$ (see~\Cref{def:Omega}). Similarly, we define $p_{\alpha^b}$.

We define the path $\gamma_\alpha^t$ by a path constructed from a horizontal segment starting from $p_{\alpha^t}$, then followed by a vertical segment to the middle of the top edge $\zeta_\alpha$. Similarly, we construct $\gamma_\alpha^b$ by a vertical segment from the middle of the bottom edge $\zeta_\alpha$ and followed by a horizontal segment ending to $p_{\alpha^b}$.

\begin{figure}[htbp]
    \includegraphics[width=0.6\linewidth]{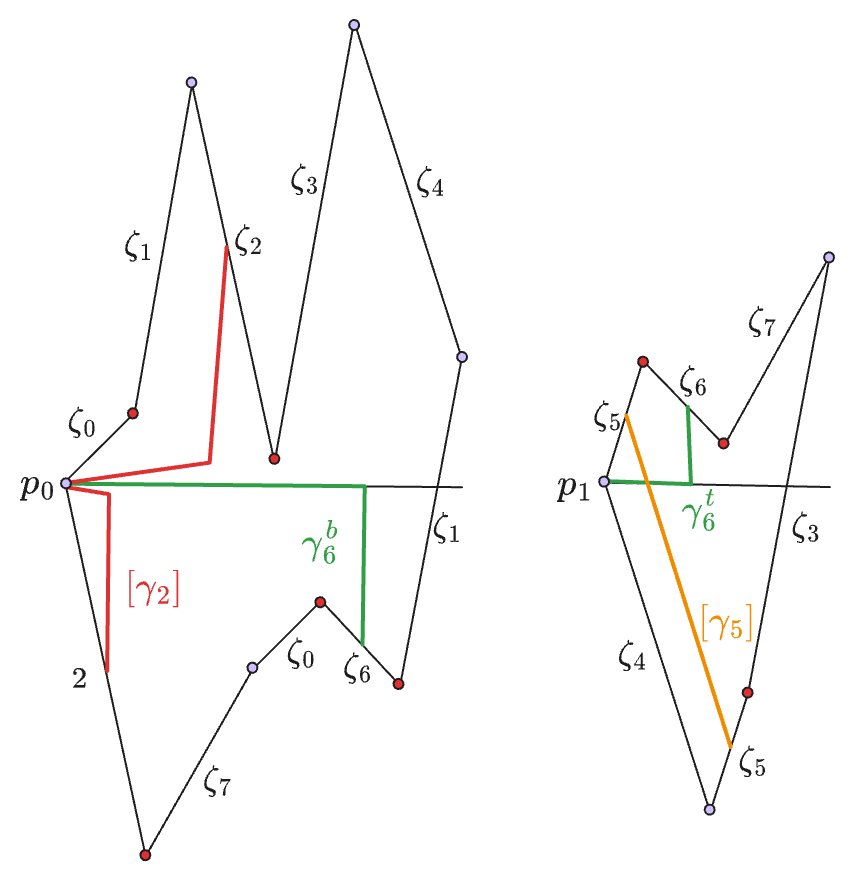}
\caption{The paths $\gamma_\alpha$ decomposed into  $\gamma_\alpha^t$ and $\gamma_\alpha^b$. For $\alpha=5$, the path $\gamma_\alpha$ is homologous to the closed geodesic in $S$ passing trough the middle of $\zeta_5$ as in the classical case.}
\label{fig:cycle:suspension}
\end{figure}

Finally we construct the relative homology class $[\gamma_\alpha] \in H_1(S,\{p_1,\dots,p_{l-1}\};\Z)$ by the concatenation of $\gamma_\alpha^t$ and $\gamma_\alpha^b$ (see~\Cref{fig:cycle:suspension}).
\begin{remark}
In case $\alpha^\varepsilon=\beta^{\varepsilon'}$, the corresponding curves intersect at least on the left endpoint $p_{\alpha^\varepsilon} = p_{\beta^{\varepsilon'}}$. 
\begin{itemize}
\item We can arrange so that this is the unique intersection point, and in this case we define the intersection index to be zero (see~\Cref{fig:cycle:suspension}).
\item There is one intersection point and we can define the intersection index as usual.
\item If there are more than one intersection point, we sum the intersection indices and get one of the previous two cases.
\item We average between the first two possibilities.
\end{itemize}
\end{remark}

\subsection{Intersection matrices $\Omega_{0,\pi}$}
Surprisingly, $\Omega_\pi$ is not the only non identically zero (projective) anti-symmetric matrix that is invariant under the full Rauzy monoid, contrarily to IETs or generalized IETs (private communication with Rodolfo Gutiérrez-Romo).

We first construct an antisymmetric matrix $\Omega_{0,\pi}$ such that $\Omega_{0,\pi}\lambda=0$ (and more generally $F_\pi \subset \mathrm{ker}(\Omega_{0,\pi})$, compare with~\Cref{prop:omega:tau:h}). 
The construction will depend on the cyclic ordering of the blocks (see~\Cref{rk:ordering}).
\begin{definition}
Consider the blocks with the cyclic ordering $0\to 1 \to\ldots\to l-1\to 0$. Let $\alpha,\beta\in \mathcal{A}$. for $\varepsilon\in\{t,b\}$ we define $\omega_{0,\varepsilon}(\alpha,\beta)$ as:
\begin{itemize}
\item If $\beta^\varepsilon \in \{\alpha^t, \alpha^b\}$, then $\omega_{0,\varepsilon}(\alpha,\beta)=0$.
\item If $\alpha^t=\alpha^b$, then $\omega_{0,\varepsilon}(\alpha,\beta)=0$.
\item Otherwise we start from the block $\beta^\varepsilon$ and we consider the first block (for the cyclic order) containing one occurence of $\alpha$, say $\alpha^{\varepsilon'}$. If $\varepsilon=\varepsilon'$, then $\omega_{0,\varepsilon}(\alpha,\beta)=1$, otherwise $\omega_{0,\varepsilon}(\alpha,\beta)=-1$. 
\end{itemize}
We define $(\Omega_{0,\pi})_{\alpha,\beta}:=\omega_{0,t}(\alpha,\beta)+\omega_{0,b}(\alpha,\beta)$. 
\end{definition}
\begin{remark}
Obviously, if $\beta^b,\beta^t$ are in the same block, $(\Omega_{0,\pi})_{\alpha,\beta}=0$. Remark also that reversing the cyclic order changes $\Omega_{0,\pi}$ into its opposite. Note also that if there are two blocks ($l=2$), then $\Omega_{0,\pi}=0$.
\end{remark}
\begin{proposition}
\label{prop:omega0}
The matrix $\Omega_{0,\pi}$ is antisymmetric. Moreover, if $V\in M(\mathbb Z^{\mathcal A})$ is the Rauzy matrix associated to a Rauzy move $\pi\to\pi'$ then
$^tV\Omega_{0,\pi}V=\Omega_{0,\pi'}$.
\end{proposition}
\begin{proof}[Proof of~\Cref{prop:omega0}]
We need first to check that $(\Omega_{0,\pi})_{\alpha,\beta}=-(\Omega_{0,\pi})_{\beta,\alpha}$. It is clear if $\alpha^t=\alpha^b$  or $\beta^t=\beta^b$  because in this case $(\Omega_{0,\pi})_{\alpha,\beta}=(\Omega_{0,\pi})_{\beta,\alpha}=0$. Also if one block contains an occurrence of $\alpha,\beta$ and another block contains the other occurrence of $\alpha,\beta$, then $\Omega_{0,\pi}(\alpha,\beta)=0=(\Omega_{0,\pi})_{\beta,\alpha}$. We look in more details the remaining cases.
\begin{itemize}
\item Up to a cyclic permutation, the blocks are of the form $(*\alpha*),(*\alpha*),(*\beta*),(*\beta*)$. Then $(\Omega_{0,\pi})_{\alpha,\beta}=-(\Omega_{0,\pi})_{\beta,\alpha}=0$.
\item Up to a cyclic permutation, we have
$$\begin{pmatrix}
*\alpha*\\ ***
\end{pmatrix}\begin{pmatrix}
*\beta*\\ ***
\end{pmatrix} \begin{pmatrix}
***\\ *\alpha*
\end{pmatrix}\begin{pmatrix}
***\\ *\beta*
\end{pmatrix}$$
Then, $(\Omega_{0,\pi})_{\alpha,\beta}=2=-(\Omega_{0,\pi})_{\beta,\alpha}$.
\item Up to a cyclic permutation, we have
$$\begin{pmatrix}
*\alpha*\\ ***
\end{pmatrix}\begin{pmatrix}
***\\*\beta *
\end{pmatrix} \begin{pmatrix}
***\\ *\alpha*
\end{pmatrix}\begin{pmatrix}
*\beta*\\ ***
\end{pmatrix}$$
Then, $(\Omega_{0,\pi})_{\alpha,\beta}=-2=-(\Omega_{0,\pi})_{\beta,\alpha}$.
\item Up to a cyclic permutation and exchange of top/bottom, we have
$$\begin{pmatrix}
*\alpha *\beta*\\ **
\end{pmatrix}\begin{pmatrix}
**\\ *\beta *
\end{pmatrix} \begin{pmatrix}
**\\ *\alpha*
\end{pmatrix}$$
Then, $(\Omega_{0,\pi})_{\alpha,\beta}=-1=-(\Omega_{0,\pi})_{\beta,\alpha}$.
\item Up to a cyclic permutation and exchange of top/bottom, we have
$$\begin{pmatrix}
*\alpha *\beta*\\ ***
\end{pmatrix}\begin{pmatrix}
**\\ *\alpha* 
\end{pmatrix} \begin{pmatrix}
***\\ *\beta*
\end{pmatrix}$$
Then, $(\Omega_{0,\pi})_{\alpha,\beta}=1=-(\Omega_{0,\pi})_{\beta,\alpha}$.
\end{itemize}

Now we look at how $\Omega_{0,\pi}$ is modified by one step of the Rauzy induction. Let $(\alpha,\beta)$ be the winner and loser. We must check that $(\Omega_{0,\pi'})_{i,\beta}=(\Omega_{0,\pi})_{i,\beta}+(\Omega_{0,\pi})_{i,\alpha}$ for all $i\neq \beta$.
As for the proof of~\Cref{prop:invariance:omega} of the invariance of $\Omega_{\pi}$, there are two cases to consider.
\begin{enumerate}
\item  We assume that we have the following configuration
$$
\begin{pmatrix}
****\alpha\\
*\alpha***\beta
\end{pmatrix}   $$
In this case, $(\Omega_{0,\pi})_{i,\beta}$ do not change and $(\Omega_{0,\pi})_{i,\alpha}=0$.
\item The second case is the following configuration
$$ \begin{pmatrix}
*****\\ **\alpha**
\end{pmatrix} \ldots
\begin{pmatrix}
***\alpha\\
****\beta
\end{pmatrix}$$
In this case, we see that $\omega_{0,t}(i,\alpha)+\omega_{0,b}(i,\beta)=0$, adding $(\Omega_{0,\pi})_{i,\alpha}$ to $(\Omega_{0,\pi})_{i,\beta}$ is equivalent to replacing the contribution $\omega_{0,b}(i,\beta)$ by $\omega_{0,b}(i,\alpha_b)$ which is exactly what we expect.
\end{enumerate}
This concludes the proof of~\Cref{prop:omega0}.
\end{proof}

\begin{remark}
\label{rk:ordering}
If we replace the cyclic ordering of the blocks $0\to 1 \ldots \to l-1\to 0$ by another permutation then we obtain a new matrix $\Omega_{0,\pi}'$ that is still invariant  by the Rauzy moves in the sense of \Cref{prop:omega0}. However, as we will see in Section~\ref{sec:construction}, we must in fact consider an invariance by matrices of the form $V_1\ldots V_n P$, where $P$ is a permutation matrix and $V_i$ are matrices of elementary Rauzy moves. In this case, it remains invariant if the cyclic order is of the form $0\to k \to 2k \to \ldots$ for $k$ relatively prime to $l$.
For instance, when $l=5$, there are two possibilities up to inverting the cyclic order: $0\to 1 \to 2 \to 3\to 4\to 0$ and $0\to 2 \to 4 \to 1 \to 3 \to 0$. 
Note that it is unclear in general what is the dimension of the space of invariant intersection forms, and whether the constructed matrices generates this space.
\end{remark}

\subsection{Action on homology}

We consider the vector space $F_\pi \subset \mathbb{R}^\mathcal{A}$ defined by~\Cref{eq:sev:F}. Denote by $N_{\pi} \subset F_\pi$ the kernel of the restriction of the two form $\Omega_\pi$ restricted to $F_\pi$. We will prove

\begin{proposition}
\label{lm:homology}
The homology $H_1(S,\R)$ is naturally identified with $F_\pi/N_\pi$.
\end{proposition}
We postpone the proof of~\Cref{lm:homology} to the end of this section. 

We denote by $\Sigma \subset S$ the set of singularities of $S$, and we use the notation $S^*=S\backslash \Sigma$. We consider the homology groups $H_1(S^*,\mathbb{Z})$ and $H_1(S,\Sigma,\mathbb{Z})$. The intersection form $i:H_1(S^*,\mathbb{Z})\times H_1(S,\Sigma,\mathbb{Z})\to \mathbb{Z}$ is non degenerate, hence these two vector spaces are dual to each other.

\begin{figure}[htbp]
    \includegraphics[width=0.3\linewidth]{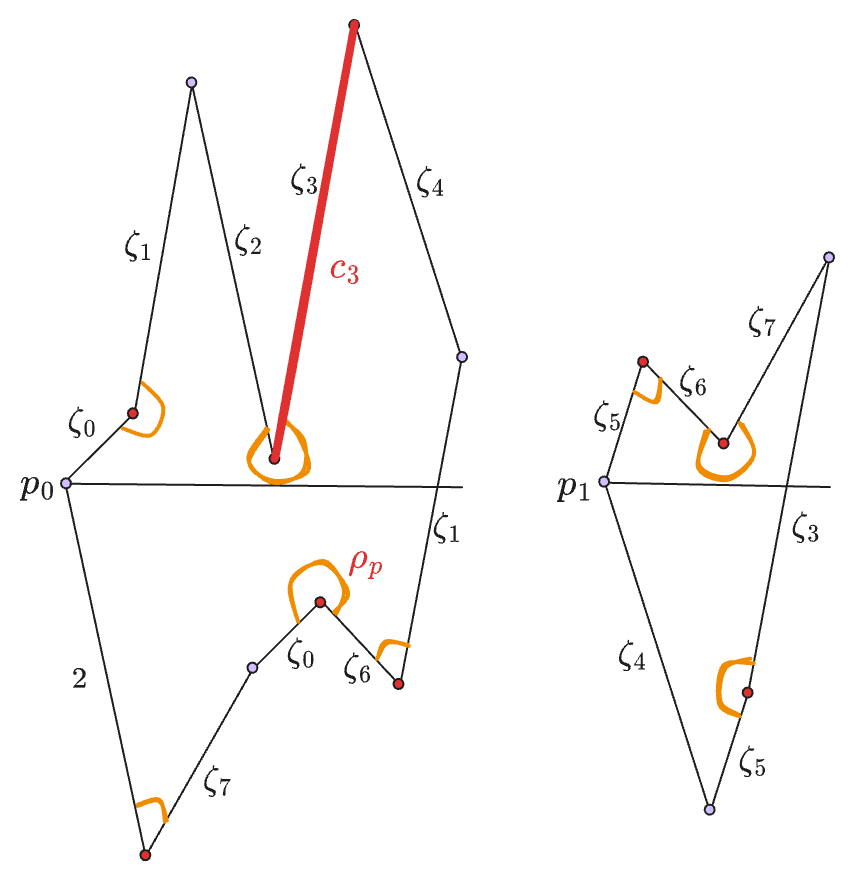}
\caption{The cycle $c_\alpha$ with $\alpha=3$ and the loop $\rho_p$ encircling the singularity $p$ of order $3$.}
\label{fig:loops}
\end{figure}

For $p\in \Sigma$, we will consider the cycle $\rho_p\in  H_1(S^*,\mathbb{Z})$ corresponding to a small curve (oriented counterclockwise) around the singularity $p$. We will also consider, for each $\alpha\in \mathcal{A}$, the cycle $c_\alpha\in H_1(S,\Sigma,\mathbb{Z})$ corresponding to the side of the polygon in the suspension construction (in terms of zippered rectangle, it corresponds to the segment joining the singularity on the left of the rectangle $R_\alpha$ to the singularity on the right of this rectangle; see~\Cref{fig:loops}).

Finally, we define the vector $v_{p,\pi}=(i(\rho_p,c_\alpha))_{\alpha\in \mathcal{A}}\in \mathbb{R}^\mathcal{A}$. We have the following lemma:
\begin{lemma}\label{lemme:restriction:F0}
Let $\pi$ be an irreducible multi-permutation with suspension data  $(\lambda,\zeta)$. We denote by $\Sigma=\{p_0,\dots ,p_{r-1}\}$ the set of singularities of $S(\pi,\lambda,\zeta)$.
\begin{enumerate}
\item For all $p\in \Sigma$, $v_{p,\pi}\in F_\pi$ and $\sum_{p\in \Sigma} v_{p,\pi}=0$.
\item For any path $\gamma$ in the Rauzy diagram joining $\pi$ to $\pi'$, with Rauzy matrix $V_\gamma$, we have $V_\gamma v_{p,\pi'}=v_{p,\pi}$.
\item $(v_{p,\pi})_{p\neq p_0}$ is a basis for $N_\pi=\ker(\Omega_\pi|F_\pi)$, the kernel of the restriction of the two-form associated to $\Omega_\pi$ on $F_\pi$.
\end{enumerate}
\end{lemma}
\begin{proof}[Proof of~\Cref{lemme:restriction:F0}]
For (1), we consider a block $k$ and denote by $\pi_{t,k}(1),\dots ,\pi_{t,k}(m_k)$ the letters on the top, and by $\pi_{b,k}(1),\dots ,\pi_{b,k}(n_k)$ the letters on the bottom. We have
$\sum_{i=1}^{m_k} c_{\pi_{t,k}(i)}=\sum_{j=1}^{n_k} c_{\pi_{b,k}(j)}$ in $H_1(S,\Sigma,\mathbb{Z})$ (see~\Cref{eq:suspension}, third equation). Hence $v_{p,\pi}\in F$. Also, $\sum_p \rho_p=0$ implies $\sum_p v_{p,\pi}=0$.

For (2), it is enough to consider the path where $\gamma$ is an elementary move the Rauzy induction. In this case, $\alpha$ is the winner and $\beta$ is the loser, we have $c_\alpha'=c_\alpha-c_\beta$ and $c_\beta'=c_\beta$, and the result follows.

For (3), we first assume that  $\pi$ is obtained after splitting letters from a standard Rauzy class.  
We denote by $\pi_0$ the corresponding element in a standard Rauzy class and $\Omega_{\pi_0}$ the usual antisymmetric matrix for $\pi_0$.
Recall that in this case, $\pi$ is of the form:
$$ \begin{pmatrix} *** \\ ***
\end{pmatrix}
\begin{pmatrix} x_1 \\ y_1
\end{pmatrix}
\dots 
\begin{pmatrix} x_{b-1} \\ y_{b-1}
\end{pmatrix}
$$
and $\pi_0$ is obtained by keeping only the first block of $\pi$ and replacing the occurrences of $x_i,y_i$ in the first block by a new label $z_i$. We obtain a combinatorial datum with the alphabet $\mathcal{A}_0=\mathcal{A}\cup \{z_1,\dots ,z_{b-1}\}\backslash \{x_1,\dots ,y_{b-1}\}$.
A natural basis for $F_\pi$ is given by $(e_{x_i}+e_{y_i})_{i\in \{1,\dots ,b-1\}} \cup (e_z)_{z\in \mathcal{A}'}$, where $\mathcal{A}'=\mathcal{A}\backslash \{x_1,\dots ,y_{b-1}\}$ and $(e_\alpha)_{\alpha\in \mathcal{A}}$ is the canonical basis of $\mathbb{R}^\mathcal{A}$. There is a natural isomorphism $\Phi$ between $F_\pi$ and $\mathbb{R}^{\mathcal{A}_0}$ obtained by sending this basis of $F$ to the canonical basis of $\mathbb{R}^{\mathcal{A}_0}$: $\Phi(e_{x_i}+e_{y_i})=e_{z_i}$ and $\Phi(e_z)=e_z$ for $z\in \mathcal{A}'$. Denote by $\omega_{\pi_0}$ the antisymmetric 2-form induced by $\Omega_{\pi_0}$ on $\mathbb{R}^{\mathcal{A}_0}$, and denote by $\omega_{F_\pi}$ the antisymmetric 2-form on $F_\pi$ induced by $\Omega_\pi$.
\begin{itemize}
\item We have, for $u,v\in \mathbb{R}^{\mathcal{A}_0}$, $\omega_{\pi_0}(u,v)=\omega_{F_\pi}(\Phi^{-1}(u),\Phi^{-1}(v))$. It is enough to check this on the canonical basis of $\mathbb{R}^{\mathcal{A}_0}$, and in this case it is easy.
\item In particular, $\Phi^{-1}(\ker(\omega_{\pi_0}))=\ker(\omega_{F_\pi})$.
\item We can define for $\pi_0$ the elements $v_{p,\pi_0}$ in the same way. It is proven in \cite[Lemma 2.18]{Viana} that these elements form a basis for $\ker(\omega_{\pi_0})$.
\item For all $p$, $\Phi^{-1}(v_{p,\pi_0})=v_{p,\pi}$.
\end{itemize}
This proves the statement (3) for the particular case of $\pi$ obtained as a splitting of $\pi_0$.

Now let  $\pi$ be any element in the multi-Rauzy class. There is a path $\gamma$ joining $\pi$ to $\pi'$ obtained by a splitting. Then, (2) and the formula $^tM_\gamma \Omega_{\pi}M_\gamma=\Omega_{\pi'}$ imply (3).
\end{proof}

\begin{proof}[Proof of~\Cref{lm:homology}]
Let $\gamma$ be a closed curve. We consider $[(i(\gamma,c_\alpha))_\alpha]\in F_\pi/N_\pi$. We check that this only depends on the class of $\gamma$ in $H_1(S,\R)$. We just need to see that it is zero if $\gamma$ is homologous to zero. In this case, up to adding a linear combination of the $\rho_p$, we obtain an element which is zero in $H_1(S^*,\Z)$. By duality, we see that the intersection with any element of $H_1(S,\Sigma,\Z)$ is zero.

Hence this gives a well defined linear map from $H_1(S,\Z)$ to $F_\pi/N_\pi$. This map is injective. Indeed, if $[(i(\gamma,c_\alpha))_\alpha]=0$, by \Cref{lemme:restriction:F0} up to adding to $\gamma$ a linear combination of the $\rho_p$ to get a curve $\gamma'$, we have $(i(\gamma',c_\alpha))_\alpha=0$, hence $[\gamma']=0$ in $H_1(S^*,\Z)$, hence $[\gamma]=0$ in $H_1(S, \Z)$. We conclude by observing that $F_\pi/N_\pi$ is of dimension $2g$.
\end{proof}

\section{Multiple interval exchange transformations and pseudo-Anosov maps}
\label{sec:pA}

In all of this section, we will consider positive pseudo-Anosov maps $\phi$: the invariant foliations are orientable and $\phi$ fixes the orientation of each foliation. Moreover, we will assume that the foliations are horizontal and vertical.

We propose a new algorithm, based on the classical Rauzy--Veech induction, to capture this class of pseudo-Anosov maps. This is~\Cref{Th:construction:pA} and~\Cref{thm:we:construct:everything}.

\subsection{Construction of pseudo-Anosov maps}
\label{sec:construction}
Let $\gamma$ be a path of length $n$ from a multi-permutation $\pi$ to $\pi'\sim \pi$ in a Rauzy diagram. We assume that $\gamma$ is closed in the {\em reduced} Rauzy diagram. One associates  a matrix $M_\gamma$ as  follows. 
We  have  a sequence $(\alpha_k,\beta_k)_{k=1,\dots,n}$ of winners/losers. We consider the corresponding product of the Rauzy matrices as follows:
$$
V_\gamma := V_{\alpha_1\beta_1}V_{\alpha_2\beta_2} \ldots V_{\alpha_n\beta_n}.
$$
Let $(\pi_t, \pi_b)$, respectively $(\pi_t',\pi_b')$, be the starting, respectively ending, labeled  multi-permutations of the path $\gamma$. By definition there exist $\tau$ a permutation of $\{0,\ldots,l-1\}$ and $\sigma$ a permutation of $\mathcal{A}$ such that for all $\varepsilon\in\{t,b\}$ and all $i\in\{0,\ldots,l-1\}$ we have $\pi'_{\varepsilon,i}=\sigma\circ \pi_{\varepsilon,\tau^{-1}(i)}$.

\begin{figure}[htbp]
    \centering
    \begin{tabular}{@{} c @{\hspace{0.25cm}} c @{\hspace{0.25cm}} c @{\hspace{0.25cm}} c @{\hspace{0.25cm}} c @{}}
        \raisebox{\dimexpr -0.45\height \relax}{\includegraphics[width=0.24\textwidth]{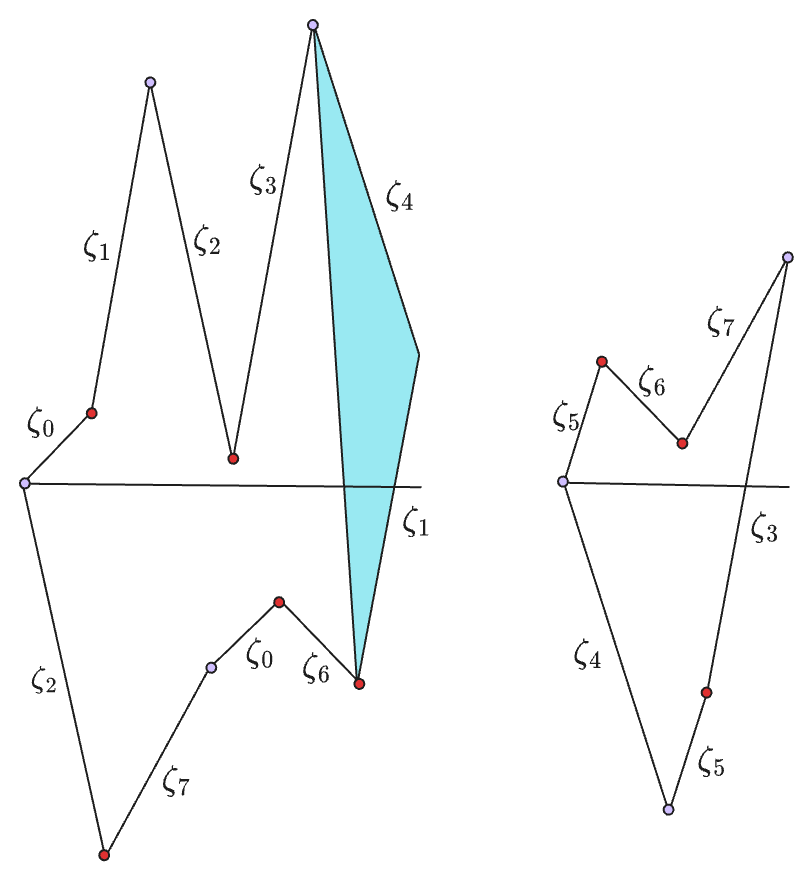}} &
        \begin{tabular}{@{}c@{}} $\scriptstyle{\xrightarrow{\scriptstyle{\mathcal R_{0,t}}}}$ \end{tabular} &
        \raisebox{\dimexpr -0.57\height \relax}{\includegraphics[width=0.24\textwidth]{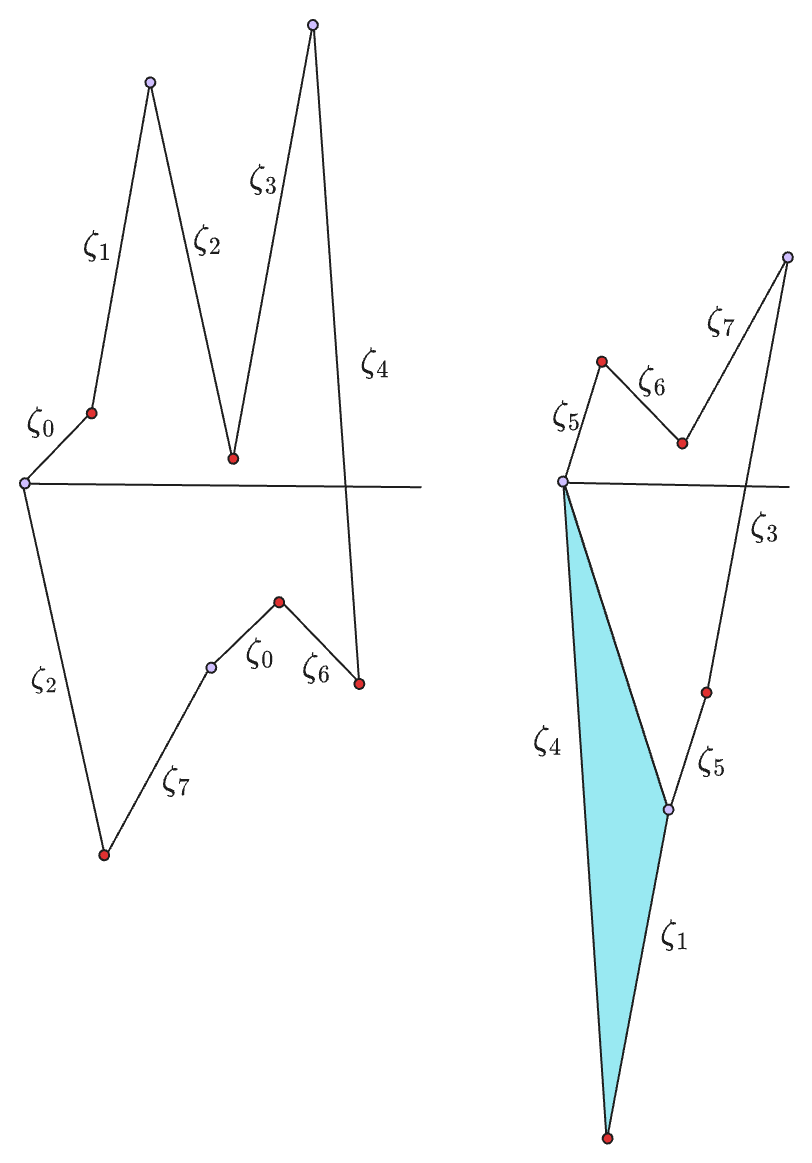}} &
        \begin{tabular}{@{}c@{}} $\scriptstyle{\xrightarrow{\scriptstyle{\mathcal Id}}}$ \end{tabular} &
        \raisebox{\dimexpr -0.57\height \relax}{\includegraphics[width=0.24\textwidth]{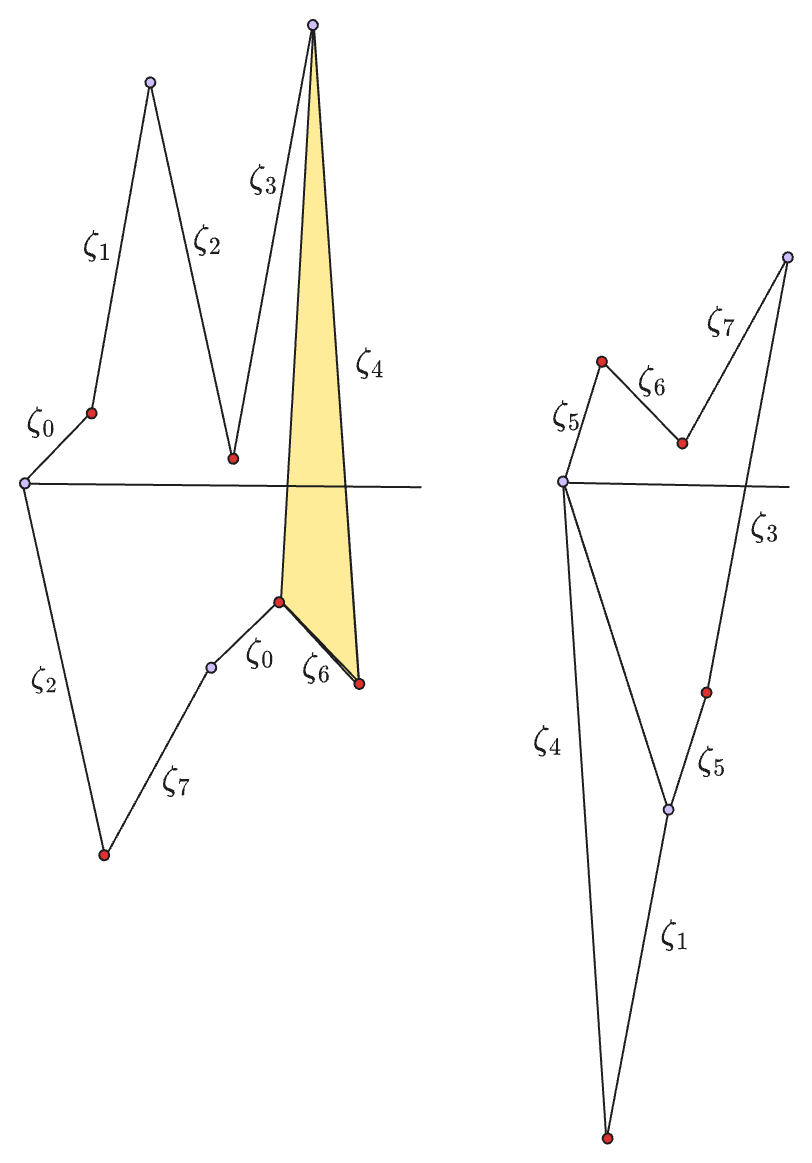}}
        \begin{tabular}{@{}c@{}} $\scriptstyle{\xrightarrow{\scriptstyle{\mathcal R_{0,b}}}}$ \end{tabular} \\[2.5em]

        \begin{tabular}{@{}c@{}} $\scriptstyle{\xrightarrow{}}$ \end{tabular}
        \raisebox{\dimexpr -0.47\height \relax}{\includegraphics[width=0.24\textwidth]{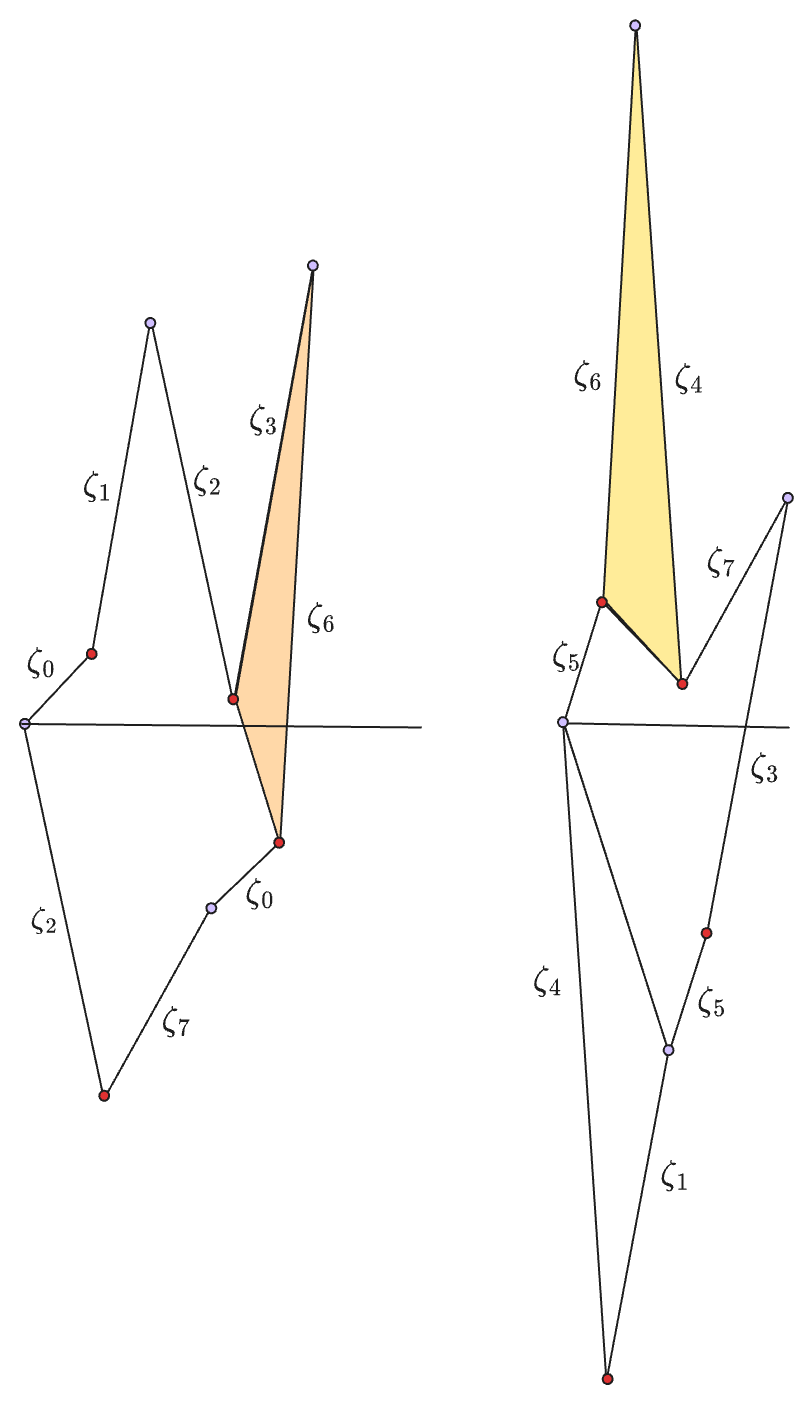}} &
        \begin{tabular}{@{}c@{}} $\scriptstyle{\xrightarrow{\scriptstyle{\mathcal R_{0,t}}}}$ \end{tabular} &
        \raisebox{\dimexpr -0.47\height \relax}{\includegraphics[width=0.24\textwidth]{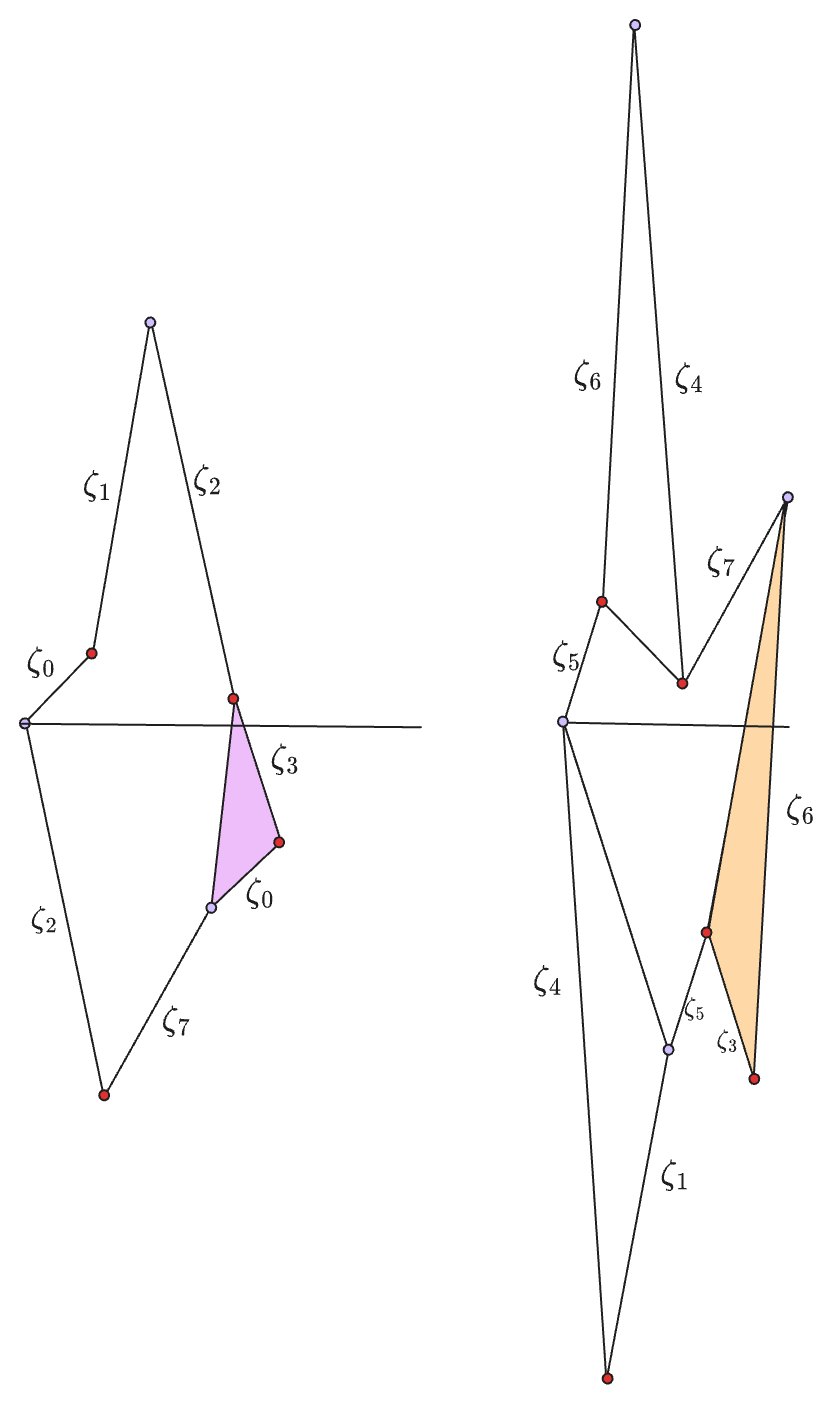}} &
        \begin{tabular}{@{}c@{}} $\scriptstyle{\xrightarrow{\scriptstyle{\mathcal R_{0,b}}}}$ \end{tabular} &
        \raisebox{\dimexpr -0.47\height \relax}{\includegraphics[width=0.24\textwidth]{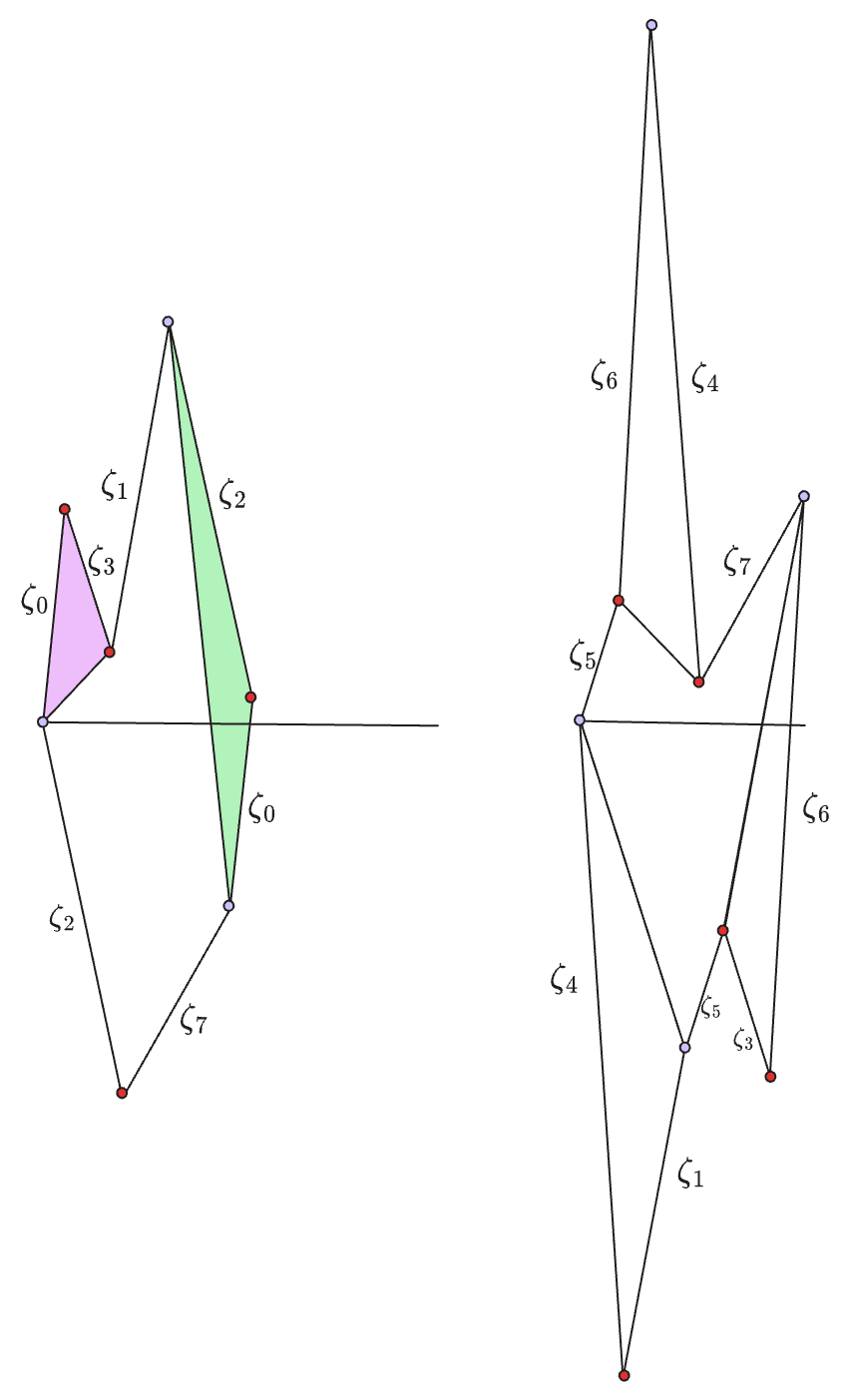}} \\[2.5em]

        \begin{tabular}{@{}c@{}} $\scriptstyle{\xrightarrow{\scriptstyle{\mathcal R_{0,t}}}}$ \end{tabular}
        \raisebox{\dimexpr -0.47\height \relax}{\includegraphics[width=0.24\textwidth]{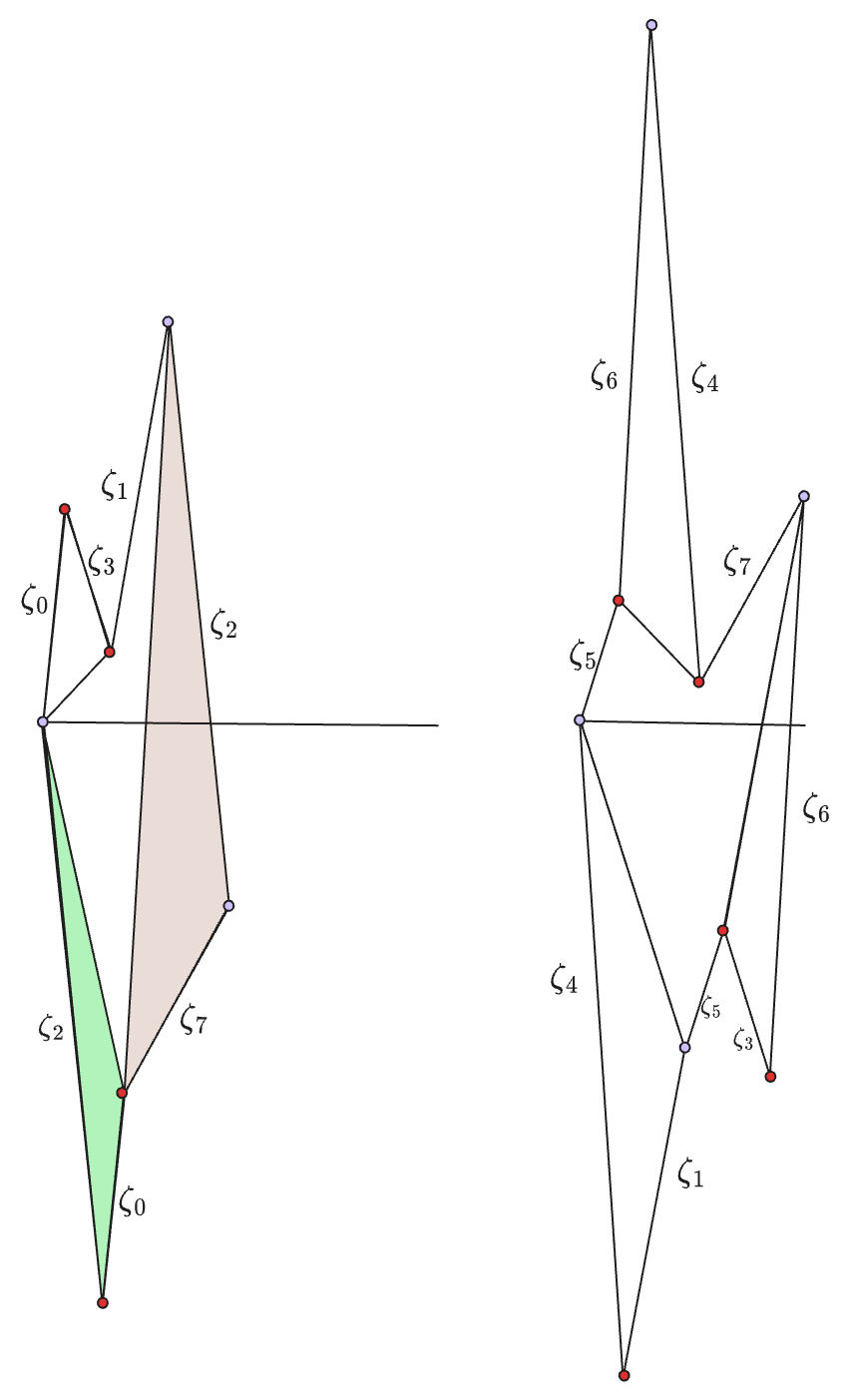}} &
        \begin{tabular}{@{}c@{}} $\scriptstyle{\xrightarrow{\scriptstyle{\mathcal R_{0,b}}}}$ \end{tabular} &
        \raisebox{\dimexpr -0.45\height \relax}{\includegraphics[width=0.24\textwidth]{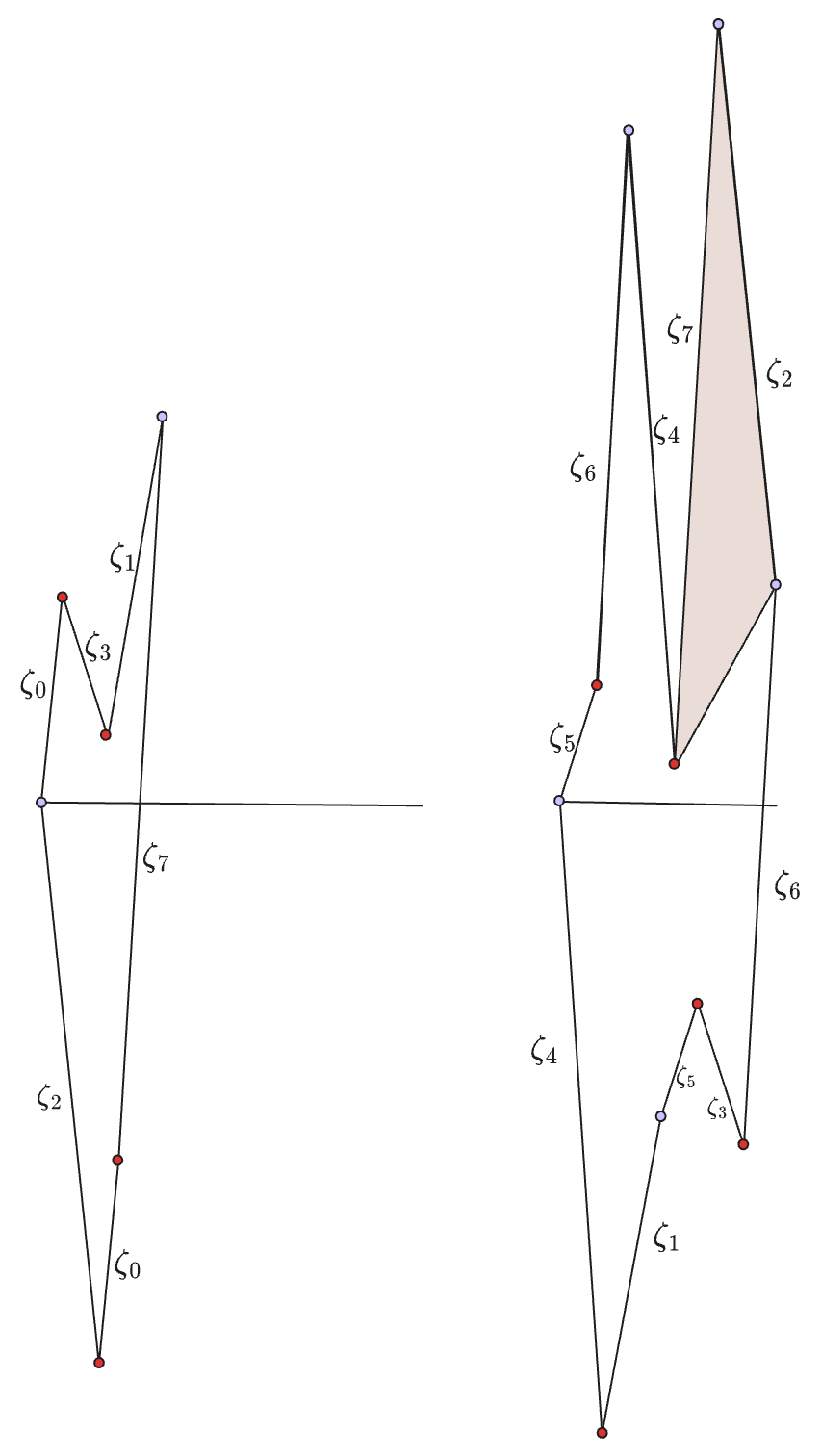}} &
        \begin{tabular}{@{}c@{}} $\scriptstyle{\xrightarrow{\scriptstyle{\left(\begin{smallmatrix}
\theta&0\\
0&\theta^{-1}
\end{smallmatrix} \right)}}}$ \end{tabular} &
        \raisebox{\dimexpr -0.45\height \relax}{\includegraphics[width=0.24\textwidth]{suspensions2.png}}
    \end{tabular}
    \caption{
    \label{fig:RV}
    Sequence of Rauzy--Veech inductions, with moves $t,b,t,b,t,b$,    
     given by a positif pseudo-Anosov map with stretch factor $\theta$. See~\Cref{ex:perm}. }
\end{figure}

Let $P$ be  the permutation matrix defined by permuting the columns of the  $d\times  d$  identity  matrix  according  to  the map $\sigma$, \emph{i.e.} $P=[p_{\alpha\beta}]_{\alpha,\beta\in \mathcal{A}^2}$, with $p_{\alpha\beta}=1$ if $\beta=\sigma^{-1}(\alpha))$ and $0$ otherwise.
The transition  matrix $M_\gamma$, associated to the path $\gamma$, is then:
$$
M_\gamma = V_\gamma \cdot P
$$
\begin{example}
\label{ex:perm}
Let $\pi=\begin{pmatrix}
0&1&2&3&4\\ 2&7&0&6&1
\end{pmatrix} \begin{pmatrix}
5&6&7 \\ 4&5&3
\end{pmatrix}$. This multi-permutation corresponds to surfaces in $\mathcal{H}(1,3)$, with separatrices attached to the singularity of degree 1.
The sequence of Rauzy moves $t,b,t,b,t,b$ on block 0 gives the new multi-permutation:
$$\pi'=\begin{pmatrix}
0&3&1\\ 2&0&7
\end{pmatrix} \begin{pmatrix}
5&6&4&7&2 \\ 4&1&5&3&6
\end{pmatrix}.$$
We have $\pi\sim \pi'$ and the corresponding Rauzy matrix $V$ 
and permutation matrix $P$ are:
$$
V = \left(
\begin{smallmatrix}
1 & 0 & 0 & 1 & 0 & 0 & 0 & 0 \\
0 & 1 & 0 & 0 & 0 & 0 & 0 & 0 \\
1 & 0 & 1 & 0 & 0 & 0 & 0 & 0 \\
0 & 0 & 0 & 1 & 0 & 0 & 1 & 0 \\
0 & 1 & 0 & 0 & 1 & 0 & 0 & 0 \\
0 & 0 & 0 & 0 & 0 & 1 & 0 & 0 \\
0 & 0 & 0 & 0 & 1 & 0 & 1 & 0 \\
0 & 0 & 1 & 0 & 0 & 0 & 0 & 1 
\end{smallmatrix}
\right) \qquad
 \textrm{and}
 \qquad
P=\left(
\begin{smallmatrix}
0& 0& 0& 0& 0& 1& 0& 0\\
0& 0& 0& 0& 0& 0& 0& 1 \\
0& 0& 0& 0& 1& 0& 0& 0\\
0& 0& 0& 0& 0& 0& 1& 0\\
0& 0& 1& 0& 0& 0& 0& 0\\
1& 0& 0& 0& 0& 0& 0& 0\\
0& 1& 0& 0& 0& 0& 0& 0\\
0& 0& 0& 1& 0& 0& 0& 0
\end{smallmatrix}
\right)
$$
\end{example}
The matrix $M=VP$ is primitive thus from \Cref{Th:construction:pA} we can construct a suspension over $T=(\pi,\lambda)$ where $\lambda$ is the Perron Frobenius eigenvector of $M$ associated to the Perron Frobenius eigenvalue $\theta \simeq 1.76$. The resulting surface is presented in~\Cref{fig:suspension}. See also~\Cref{fig:RV} for the sequence of Rauzy--Veech inductions.

\begin{remark}
The relation $\pi\sim \pi'$ induces a permutation $\tau$ of the blocks. We can always assume that 
$\tau$ is a cyclic permutation of $\{0,\ldots, l-1\}$, otherwise we can construct the pseudo-Anosov map with $l'<l$ blocks. Up to permuting the blocks (\emph{i.e.} choosing the multi-Rauzy class properly), we will make the assumption that the corresponding permutation of the blocks is just the ``shift by one block'', \emph{i.e.} $\tau(i)=i+1 \mod l$.
\end{remark}

\begin{proposition}
\label{prop:invariance:omega:bis}
Let $\gamma$ be a path in the Rauzy diagram, closed in the reduced Rauzy diagram, with $\pi$ has starting point and let $M_\gamma$ be as above. Then the antisymmetric matrices $\Omega_\pi$ and $\Omega_{0,\pi}$ satisfy:
$$^tM_\gamma \Omega_\pi M_\gamma=\Omega_\pi  
\qquad\textrm{and} \qquad ^tM_\gamma \Omega_{0,\pi} M_\gamma=\Omega_{0,\pi}.$$
\end{proposition}
\begin{proof}[Proof of~\Cref{prop:invariance:omega:bis}]
    The path $\gamma$ is a path from $\pi$ to $\pi'\sim \pi$. We have $M_\gamma=V_\gamma P$, where $V_{\gamma}=V_1\ldots V_n$ is the product of the elementary Rauzy matrices along the path.
    From \Cref{prop:invariance:omega}, we have $^tV_\gamma \Omega_\pi V_\gamma=\Omega_{\pi'}$ (and a similar statement for $\Omega_{0,\pi}$ from \Cref{prop:omega0}). 
    We need to check that $^tP\Omega_{\pi'}P=\Omega_{\pi}$. Let $(E_\alpha)_{\alpha \in \mathcal{A}}$ be the canonical basis of $\mathbb{C}^\mathcal{A}$, expressed in column vectors. We compute
    $$^tE_\alpha^tP\Omega_{\pi'}PE_\beta=(\Omega_{\pi'})_{\sigma(\alpha),\sigma(\beta)}=(\Omega_\pi)_{\alpha,\beta},$$
    since the relative positions of the occurences of $\sigma(\alpha),\sigma(\beta)$ in the block $k+1$ of $\pi'$ are the same as the relative positions of the occurences of $\alpha,\beta$ in the block $k$ of $\pi$.
    For the case of $\Omega_{0,\pi}$, it is similar since we look at the relative positions of $\alpha,\beta$ within the different blocks, and then we just translate the blocks. 

    As seen in \Cref{rk:ordering} we can define another $\Omega_{0,\pi}$ matrix for each cyclic order on the blocks (which is equivalent to permuting first the blocks). In general, this will not give a matrix invariant by the permutation matrix $P$, since the map $\tau$ will not be a translation anymore. However, if the cyclic order is $0\to k\to 2k\ldots,l-k$ for $k$ relatively prime to $l$, then, after rearranging the blocks the permutation $\tau$ defining $P$ becomes $i\to i+ k'$, where $k'$ is the inverse of $k $ modulo $l$. In this case the corresponding matrix $\Omega^{(k)}_{0,\pi}$ satisfies $^tP\Omega^{(k)}_{0,\pi'}P=\Omega^{(k)}_{0,\pi}$, hence $^tM_\gamma \Omega^{(k)}_{0,\pi} M_\gamma=\Omega^{(k)}_{0,\pi}$.
    \end{proof}

\begin{theorem}\label{Th:construction:pA}
Let $\gamma$ be a closed path in the reduced Rauzy diagram.
Then the followings hold.
\begin{enumerate}
\item The characteristic polynomial of $M_\gamma$ is reciprocal.
\item If $M_\gamma$ is primitive, we construct $\lambda$ a Perron-Frobenius eigenvector associated to the largest eigenvalue $\theta$ of $M_{\gamma}$. By $(1)$, let $\tau$ be an eigenvector for $1/\theta$. Up to replacing $\tau$ by $-\tau$, the complex vector $\zeta=\lambda+i\tau$ is a suspension datum for $\pi$: it satisfies~\Cref{eq:suspension}.

Moreover, the linear map $\left(\begin{smallmatrix}
\theta^{-1}&0\\
0&\theta
\end{smallmatrix} \right)
$ is affine for the flat metric $S(\pi,\zeta)$. In particular, it defines an affine pseudo-Anosov map with stretch factor $\theta$.
\end{enumerate}
\end{theorem}
For the proof, we will use
\begin{proposition}\label{prop:decom:matrice:M}
Let $M_\gamma$ be a Rauzy matrix associated to a path $\gamma:\pi\to \tilde{\pi}$.
The vector spaces $N_\pi:=\ker(\Omega_\pi|F_\pi)\subset F_\pi\subset \mathbb{R}^\mathcal{A}$ are stable under the action of $M_\gamma$. Moreover, there exists an adapted basis $\mathcal{B}$ such that
$$ Mat(M_\gamma,\mathcal{B})= \begin{pmatrix} A_0&*&* \\ 0 &A_1&* \\ 0&0&A_2
\end{pmatrix}
$$
where $A_0,A_2$ satisfy $A_0^{r}=I_{r-1}$ and $A_2^{l}=I_{l-1}$, and $A_1\in \textrm{Sp}(2g,\mathbb{R})$. 
In particular, the characteristic polynomial of $M_\gamma$ is reciprocal. 
\end{proposition}

\begin{remark}
\label{rk:homology}
Following~\Cref{lm:homology}, $A_1 \in Sp(2g,\mathbb{R})$ corresponds to the action in $H_1(S,\R)$ that is naturally identified to $F_\pi/N_\pi$.
\end{remark}

\begin{proof}[Proof of~\Cref{prop:decom:matrice:M}]
We first describe $A_2$. By~\Cref{lm:fpi:invariant}, the subspace $F_\pi$ is stable by $M_\gamma$ so the dual space $F_\pi^\perp$ is stable by $^tM_\gamma$. We denote by $(e_\alpha)_{\alpha\in \mathcal{A}}$ the canonical basis of $\mathbb{R}^\mathcal{A}$, and by $(e_\alpha^*)_{\alpha\in \mathcal{A}}$ the dual basis. For $k\in \{0,\dots ,l-1\}$, we define $$
\phi_{k,\pi}=\sum_{i=1}^{m_k} e_{\pi_{t,k}(i)}^*-\sum_{j=1}^{n_k} e_{\pi_{b,k}(j)}^*.
$$
Clearly $(\phi_{0,\pi},\dots ,\phi_{l-2,\pi})$ is a basis for $F_\pi^\perp$ and $\phi_{l-1}=-\sum_{i=0}^{l-2}\phi_i$.
We claim that $^tM\phi_{i,\pi}=\phi_{i+1,\pi}$ for $i\leq l-2$. Hence the restriction $A_2$ of $^tM$ to a basis of $F_\pi^\perp$ satisfyies $A_2^{l}=I_{l-1}$. In particular its characteristic polynomial is a product of cyclotomic polynomials.
To prove the claim, recall that $M=V_1\ldots V_l P$. We clearly have $^tP\phi_{i,\pi'}=\phi_{i+1,\pi}$, we need to check that for an elementary Rauzy move, we have $^tV\phi_{i,\pi}=\phi_{i,\pi'}$.
As usual, we denote by $\alpha$ (resp. $\beta$) the winner (resp. loser) and we may assume that the Rauzy move is of type ``top''. We have  $^tVe_\alpha^*=e_\alpha^*+e_\beta^*$ and $^tVe_\delta^*=e_\delta^*$ for all $\delta\neq \alpha$.

In this case either 
$\pi$ is if the form $$\dots  \begin{pmatrix} *&*&*&\alpha \\ *&\alpha&*&\beta
\end{pmatrix}\dots 
$$
or $\pi$ is of the form $$\dots  \begin{pmatrix} *&*&\alpha \\ *&*&\beta
\end{pmatrix}\dots \begin{pmatrix} *&*&* \\ *&\alpha&*
\end{pmatrix}\dots 
$$  In both case, it is an elementary check, this proves the claim.

Now we look at the restriction of $M_\gamma$ on $F_\pi$. We essentially follow \cite{Viana}. The antisymmetric matrix induces an antisymmetric form on $F_\pi$ defined by $\omega_{F_\pi}(u,v)=\ ^tu\Omega_\pi v$. 
We define a symplectic form $\omega$ on $F_\pi/N_\pi$ by $\omega([u],[v])= \omega_{F_\pi}(u,v)$. Since $N_\pi$ is the kernel of $\omega_{F_\pi}$, we see that $\omega_{F_\pi}$ is well defined, antisymmetric and non degenerate.

Since $N_\pi,F_\pi$ are stable by $M_\gamma$, this linear map induces a linear map $\widetilde{M_\gamma}$ on $F_\pi/N_\pi$, and we have  $\omega(\widetilde{M_\gamma}[u],\widetilde{M_\gamma}[v])=\ ^t(M_\gamma u) \Omega_\pi M_\gamma v=\ ^tu^tM_\gamma\Omega_\pi M_\gamma v=\omega([u],[v])$, hence, $\widetilde{M_\gamma}$ is a symplectomorphism of $F_\pi/N_\pi$. Hence its characteristic polynomial $\chi=\chi_{A_1}$ is reciprocal.

It remains to see that there is a basis of $N_\pi$ for which the matrix of the restriction of $M_\gamma$ is a permutation matrix. ~\Cref{lemme:restriction:F0} provides a generating family for $N_\pi$ on which $M_\gamma$ acts by permutation. 
\end{proof}

\begin{proof}[Proof of~\Cref{Th:construction:pA}]
The first point is contained in~\Cref{prop:decom:matrice:M}.

Let us prove the second point, that is $(\lambda,\tau)$ is a suspension data. Since $M_\gamma$ is primitive, the Perron--Frobenius theorem gives an eigenvector $\lambda\in \mathbb{R}_{>0}^\mathcal{A}$ associated to the largest eigenvalue $\theta=\rho(M_\gamma)$. By~\Cref{prop:decom:matrice:M}, the characteristic polynomial of $M_\gamma$ is reciprocal, thus $1/\theta$ is also an eigenvalue. We consider an associated eigenvector $\tau$. By Perron--Frobenius theorem, there is no other eigenvalues of modulus $\theta$ or $1/\theta$.

Moreover, by~\Cref{prop:decom:matrice:M}, $\theta$ and $1/\theta$ are eigenvalues of $A_2$. Thus $\lambda, \tau \in F_\pi$ (and $\lambda\in F^{+}_\pi$).

It remains to check that $\tau$ or $-\tau$ is a suspension datum for $\pi$. The argument is similar to the classical case. By~\Cref{rk:open:cone}, the set $S(\pi)$ of suspension data is an open cone of $\mathbb{R}^\mathcal{A}$. The intersection $S_{F,\pi} = S(\pi) \cap F_\pi$ is a non empty convex open subset of $F_\pi$, and, by~\Cref{lm:fpi:invariant}, it is stable by $M_\gamma^{-1}$.

The matrix $M_{\gamma}^{-1}$ acts on the projective space $\mathbb P S_{F,\pi}$. By Brouwer theorem, there exists a fixed point $[\tau'] \in \mathbb P \overline{S_{F,\pi}}$, namely $M_{\gamma}^{-1} \tau' = \alpha\tau'$ for some real eigenvalue $\alpha$ of $M_{\gamma}^{-1}$.
Since $M_{\gamma}^{-1}$ acts as a contraction on $S_{F,\pi}$, the eigenvalue $\alpha$ is necessarily the largest eigenvalue of $M^{-1}_\gamma$, namely $\alpha = \theta$. Hence we have $\tau = \tau' \in \overline{S_{F,\pi}}$ (up to replacing $\tau$ by $-\tau$).

We need to show that $\tau \in S(\pi)$. Let us postpone this for later, and let us prove the last part of the theorem. We construct the translation surface $S(\pi,\lambda, \tau)$. The multi-Rauzy induction reads
$$
\mathcal{R}^{(n)}(\pi,\lambda,\tau)  = (\pi,M_\gamma^{-1}\lambda,M_\gamma^{-1}
\tau)   =   (\pi,\theta^{-1}\lambda,\theta   \tau).
$$
In particular, the  two surfaces $S(\pi,\lambda,\tau)$  and $A\cdot S(\pi,\lambda,\tau)$, where $A=\left(\begin{smallmatrix}
\theta^{-1}&0\\
0&\theta
\end{smallmatrix} \right)
$ acts linearly on $S$,  differ
by    some    element    of    the   mapping    class    group    (see
Remark~\ref{rk:isometric}).    In   other   words   there   exists   an affine 
pseudo-Anosov  map   $\phi$ such that $D \phi  = A$ with stretch factor $\theta$.

To complete the proof, we need to show that $\tau \in C(\pi)$. By contradiction, we assume that $\tau \in \partial C$. By~\Cref{rk:suspension:horizontal:interval}, the data $(\pi,\lambda,\tau)$ still defines a translation surface $S$, but in this situation, $S$ has a horizontal saddle connection. We can perform the same argument as above to construct 
a pseudo-Anosov map $\phi : S \rightarrow S$, with stretch factor $\theta$, and  preserving the horizontal and vertical foliation. But we get a contradiction since the stable and unstable foliations are minimal. Hence $\tau \in C(\pi)$ as required and~\Cref{Th:construction:pA} is proved.
\end{proof}

\subsection{Completeness of the construction}
In this section, we show that the previous construction is complete, namely it gives all the  {\em positive} pseudo-Anosov maps $\phi$ {\em i.e.} satisfying the two conditions of~\Cref{def:two:conditions}.

\begin{theorem}\label{thm:we:construct:everything}
Any positive pseudo-Anosov map $\phi$ is obtained by the multi-Rauzy construction, namely by~\Cref{Th:construction:pA}.
\end{theorem}
The key argument is the following lemma (see~\cite[Theorem 3.6]{BL22} for a related statement).
\begin{lemma}\label{lemme:we:construct:everything}
Let $\phi$ be a positive affine pseudo-Anosov map. There exists an admissible collection of intervals (see~\Cref{intervals:to:pi_zeta}) $I_0,\ldots,I_{l-1}\subset S$  such that $\phi(I_i)\subset I_{i+1}$ for $i=0,\dots,l-2$, and $\phi(I_{l-1})\subset I_0$.
\end{lemma}

We first show how to obtain~\Cref{thm:we:construct:everything} from the lemma.

\begin{proof}[Proof of~\Cref{thm:we:construct:everything}]
We consider $I_0,\ldots, I_{l-1}$ as in~\Cref{lemme:we:construct:everything}. This is an admissible collection of intervals. By construction, we have $\phi(I_i)\subset I_{i+1}$ for all $i < l-1$, and $\phi(I_{l-1})\subset I_{0}$. Moreover, the translation surface has no vertical saddle connection, since the vertical foliation is fixed by a pseudo-Anosov map.

Since $(\phi(I_{l-1}),\phi(I_0),\ldots,\phi(I_{l-2}))$ is an admissible collection of intervals, we conclude by~\Cref{prop:rauzy:b:intervalles}.

It remains to show that the corresponding matrix $M_\gamma = V_\gamma P$, where $\gamma$ is the path associated to the Multi-Rauzy induction, is primitive. Up to considering a suitable power of $M_\gamma$ we can assume that $P$ is the identity matrix {\em i.e.} $\gamma$ is closed in the labelled Rauzy diagram.

The matrices $V_\gamma = V_1V_{2}\dots V_n$ describe how the lengths of intervals change under the multi-Rauzy--Veech induction. More precisely, for every $\alpha,\beta\in\mathcal{A}$, the coefficient $V_{\alpha\beta}$ gives the number of visits of the subinterval $I^{(n)}_{\alpha}$ in $I_{\beta}$ before its first return to $\mathcal{I}^{(n)}$. In other words, it encodes the dynamics of the vertical translation flow, namely the whole set $\mathcal{I}$ can be decomposed into the disjoint union of towers of intervals:
$$
\mathcal{I}=\bigsqcup_{\alpha\in\mathcal{A}}\bigsqcup_{i=0}^{q^{(n)}_{\alpha}-1}T^i I^{(n)}_{\alpha},
$$
where $q^{(n)}_{\alpha}=\sum_{\beta\in\mathcal{A}}V_{\alpha\beta}^{(n)}$ is the sum of the coefficients of the columns $\alpha$ of $V$.

By the minimality of the vertical flow, the matrix $M$ is primitive.
\end{proof}

\begin{definition}\label{def:L:shaped}
A L-shaped curve $L$ associated to a separatrix $s$ is the concatenation of a horizontal segment $I$ 
on $s$ (starting from its attached singularity), with a vertical segment ending at a singularity, with no self-intersections in its interior. 
It is said rectangular if $L$ bounds an embedded open rectangle. 
A collection $(L_0,\dots ,L_k)$ of $L$-shaped curves associated to (distinct) separatrices $s_0,\dots ,s_k$ is admissible if they do not intersect transversely pairwise. In particular a family $(I_0,\dots ,I_k)$ of horizontal intervals is admissible if and only if it consists of the horizontal parts of an admissible collection of $L$-shaped curves.
\end{definition}

\begin{proof}[Proof of~\Cref{lemme:we:construct:everything}]
The map $\phi$ permutes the finite set of horizontal separatrices. Let $\theta>1$ denote its stretch factor. Consider an orbit $\varepsilon_0,\varepsilon_1\dots ,\varepsilon_{l-1}$ of separatrices given by $\varepsilon_k=\phi^{k}(\varepsilon_0)$.

If $l=1$, the statement is immediate because $\phi$ contracts the horizontal direction (and $\phi$ arises from the standard Rauzy--Veech construction if and only if it fixes a horizontal separatrix).

Assume $l>1$. We construct an initial curve $L$-shaped curve $L_0$ formed by concatenating a horizontal segment $I_0$ on $\varepsilon_0$ (starting from its attached singularity) with a vertical segment ending at a singularity. The interval $I_0$ is an admissible segment for the first return map of the vertical flow. Furthermore, we can arrange that $L_0$ is rectangular (see \Cref{def:L:shaped}): if any singularities lie within the bounded region, we shorten $I_0$ and consider a vertical segment to a singularity in the interior of this region.

We will prove the lemma by induction. Let us assume that for some $1 \leq k < l-1$, we have constructed $L_0,\ldots,L_{k}$ a family of $L$-shaped curves such that:
\begin{enumerate}
\item the $L$-shaped curves are rectangular with no transverse intersection,
\item for each $0 \leq i \leq k-1$, the length of the horizontal part $I_{i}$ of $L_{i}$ satisfies
$$
\theta^{-1}\ \vert{}I_{i}\vert{} \leq \vert{}I_{i+1}\vert{} \leq \vert{}I_{0}\vert{},
$$
\item all vertical segments share the same vertical direction.
\end{enumerate}
By condition (1),  $(I_0,\ldots, I_{k})$ forms an admissible collection of intervals (in the sense of~\Cref{intervals:to:pi_zeta}), and condition (2) guarantees that $\phi(I_i)\subset I_{i+1}$ for all $0 \leq i \leq k-1$.  

To complete the induction step, we construct $L_{k+1}$ satisfying the previous conditions. Consider the image $\phi(L_k)$. If the interior of $\phi(L_k)$ does not intersect $L_0,\ldots, L_k$, then setting $L_{k+1} := \phi(L_k)$ satisfies all the conditions above. It completes the proof in this case.

Otherwise, there are two cases: there exists $i \leq k$ such that the interior of $\phi(I_k)$ intersects the vertical part of $L_i$, or the interior of the vertical part of $\phi(L_k)$ intersects $I_i$. We will discuss each case separately.

Let us first assume that the interior of $\phi(I_k)$ intersects the vertical part of $L_i$.
\begin{itemize}
\item If $i=0$: the length of $\phi(I_k)$, that is $\theta^{-1} | I_{k}|$, is strictly smaller than $|I_k|\leq \vert{}I_0\vert{}$. Consequently, the left endpoint of $\phi(I_k)$, which is a singularity, lies inside the open rectangle bounded by $L_0$. This contradicts condition (1). See~\Cref{fig:lk+1}, case (a).
\item If $i>0$:
Let $R_i = I_i \times H_i$ be the closed rectangle bounded by $L_i$. 
Now, condition~(1) implies that $R_i\cap \phi(I_k)$ contains a horizontal interval parallel to $I_i$ (see~\Cref{fig:lk+1}, case (b)). Similarly, $R_i \cap \phi(L_{i-1})$ contains a vertical interval that is parallel to $H_i$. Observe that this interval is possibly equal to $H_i$ (and this happens exactly if $H_i$ is the vertical part of $\phi(L_{i-1})$, namely $L_i=\phi(L_{i-1})$).

Since these two intervals intersects transversally inside $R_i$, $\phi(I_k)$ intersects the vertical part of $\phi(L_{i-1})$. Equivalently, $I_k$ intersects the vertical part of $L_{i-1}$: this is a contradiction with condition (2).
\end{itemize}

Let us finally assume that the interior of the vertical part of $\phi(L_k)$ intersects $I_i$, see~\Cref{fig:lk+1}, case (c).
\begin{figure}[htbp]
    \includegraphics[width=0.9\linewidth]{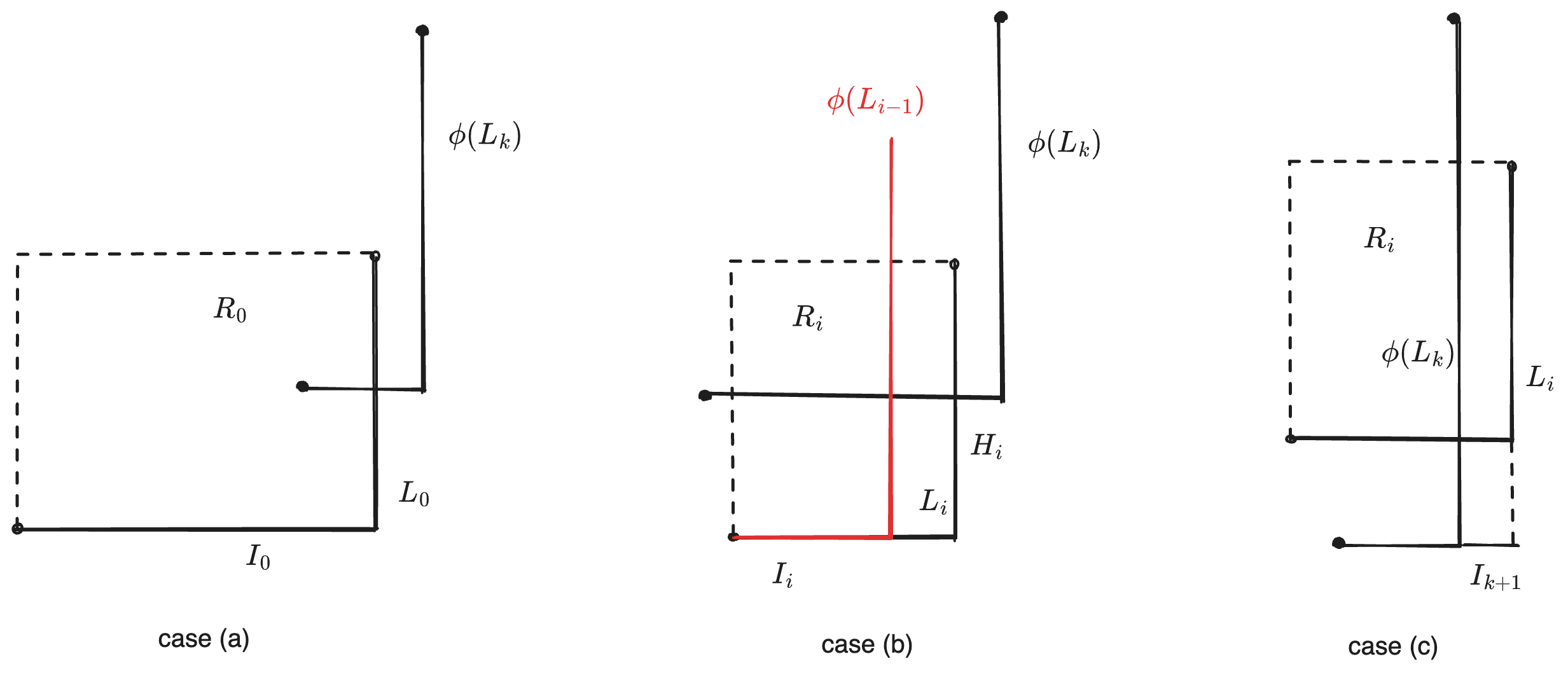}
\caption{Construction of $L_{k+1}$}
\label{fig:lk+1}
\end{figure}
In order to get a suitable curve, we will extend the interval $\phi(I_k)$ to the right as follows.
We extend the interval $\phi(I_k)$ until the vertical flow (in the same direction than the one of $L_i$) intersects the vertical part of $L_i$, or hits a singularity before intersecting $I_i$, and consider the corresponding vertical part. The union defines the $L-$shaped curve $L_{k+1}$.

Now, In all cases, the length of $I_{k+1}$ is (strictly) greater the length of the horizontal part of $\phi(L_k)$: namely $\frac{1}{\theta} \vert{}I_k\vert{} \leq \vert{}I_{k+1}\vert{}$. Moreover it is less than the length of $I_i$. Thus $\vert{}I_{k+1}\vert{} \leq \vert{}I_i\vert{}$, and by induction, we have $\vert{}I_i\vert{} \leq \vert{}I_0\vert{}$, hence condition (2) is satisfied. This completes the proof of~\Cref{lemme:we:construct:everything}.
\end{proof}

\subsection{Particular paths for small stretch factors}
\label{sec:particular:paths}

One important byproduct of our construction is that when the ``normalized'' stretch factor of the pseudo-Anosov map is small then it can be realized by a simple path in the Rauzy class. This contrasts with all the other algorithms.

From the previous section exploring all paths in a multi-Rauzy diagram gives all positive pseudo-Anosov maps in the corresponding stratum. However the number of these paths quickly becomes huge: for instance, in $\mathcal H(4)^{\mathrm{odd}}$ we need to analyse multi-permutations with $l=5$ blocks. The corresponding class has more than $6. 10^5$ elements, and for each multi-permutation there are up $5\times 2 = 10$ possible Rauzy moves.

In this section, we show that for stretch factors small enough (compared to the number of blocks), we can reduce the paths to analyse to a much simpler set of paths. This strongly reduces the computation. Also, these simple paths induce strong conditions on the initial multi-permutation that allow us to additionally eliminate most of the permutations. This last point is discussed in~\Cref{further:simple:path}.

We first define a particular type of path in the multi-Rauzy diagram.
\begin{definition}
A {\em level $0$ simple path} is defined as  a sequence of inductions steps exclusively on the block $0$.

Similarly, for $1 \leq i \leq l-1$, a {\em level $i$ simple path} is defined as  a sequence of inductions steps exclusively on block $0$, and then successively on blocks $(l-1,\dots, l-i)$.
\end{definition}

\begin{theorem}\label{th:simple:paths}
Let $\phi$ be a positive pseudo-Anosov map,
and $\theta$ its expansion factor. Let $\varepsilon_0,\ldots,\varepsilon_{l-1}$ be an orbit of separatrices for the action of $\phi$. If all orbits for the $\phi$-action on the set of separatrices have the same cardinality, we set $\rho=\delta^2 \simeq 5.83$, where $\delta = 1+\sqrt{2}$ is the silver ratio. Otherwise 
$\rho=\mu^2 \simeq 2.61$, where $\mu=\frac{1+\sqrt{5}}{2}$ is the golden mean.
\begin{enumerate}
    \item If $\theta^{l-1}<\rho$. Then $\phi$ is obtained by the multi-Rauzy-Veech construction on $l$ blocks with a level 0 simple path.
    \item If $\theta^{l-1-i}<\rho$ for some $1\leq i \leq l-2$ then either $\phi$ is obtained by the multi-Rauzy--Veech construction on $l$ blocks with a simple path of level at most $i$, or is obtained by the multi-Rauzy--Veech construction with at most $i$ blocks, perhaps with marked points on the left of the blocks.
\end{enumerate}
\end{theorem}

\begin{remark}
Assume that in the ambiant stratum is of dimension $n$, we consider a class with $l$ blocks, \emph{i.e.} with multi-permutations of $d=n+l-1$ letters. If we must consider multi-Rauzy classes with $i$ blocks and $i$ marked points, the corresponding multi-permutations have $d-l+2i$ letters, which might give larger classes than the initial one if $i$ is too large, and in this case it is not interesting to consider level $i$ simple paths.
Also, we necessarily have $\rho=\mu^2$ in the stratum with marked points.
\end{remark}

The idea of the proof of~\Cref{th:simple:paths} is to start from a well chosen $L_0$, a $L$-shaped curve as in the proof of~\Cref{lemme:we:construct:everything}, and to consider successively $L_k=\phi^{k}(L_0)$. If there are no intersections between the interiors of $\phi^{k}(L_0)$ for $k=0,\dots,l-2$ then it forms an admissible collection and we conclude with~\Cref{prop:rauzy:b:intervalles}. 
The first condition $\theta^{l-1}<\rho$ gives a sufficient condition for this situation to happen (this is the content of~\Cref{lm:minimal}).
The second case is a generalization.

For an $L$-shaped curve, we define its size as the product of its horizontal length by its vertical length.
\begin{lemma}
\label{L:minimal}
Let $\phi$ be a positive pseudo-Anosov map on $S$. Given a  separatrix $s_0$, there exists, adjacent to $s_0$, an $L$-shaped curve whose size is minimal among all admissible $L$ shaped curves associated to the separatrix $s_0$.
Such $L$ necessarily bounds an embedded rectangle.
\end{lemma}

\begin{proof}[Proof of~\Cref{L:minimal}]
We start from an $L$-shaped curve $L_0$. It defines a classical interval exchange. Rauzy--Veech induction gives the sequence $(L_n)_{n\in \mathbb{N}}$ of all $L-$shaped curves associated to $s_0$ whose horizontal part is smaller. Since there is a power of $\phi$, say $\phi^k$, that preserves $s_0$, there exists $m$ such that $\phi^k(L_{n})=L_{n+m}$, and these two have the same size. Hence 
we only need to look at a finite number of $L-$shaped curves $L_0,\dots ,L_{n-1}$, there is a minimal one $L_{\mathrm{min}}$.

Note that $L_{\mathrm{min}}$ necessarily bounds an embedded rectangle, otherwise there are some singularities inside the rectangle, and we can  find a smaller $L-$shape curve.
\end{proof}

\begin{lemma}\label{critere:classical}
Let $L$ be a rectangular $L$-shaped curve. If $\phi(L)$ intersects $L$ transversely, then $\phi$ is obtained by the classical Rauzy--Veech construction. 
\end{lemma}
\begin{proof}[Proof of~\Cref{critere:classical}]
By hypothesis, $\phi(L)$ bounds a rectangle. Hence, there is a rectangle $\mathcal{R}$ with the horizontal side of $\phi(L)$ as one horizontal side side of $\mathcal{R}$, and a subinterval of the horizontal side of $L$ as the other horizontal side of $\mathcal{R}$. In particular, $\phi$ fixes a vertical leaf. Hence it is obtained by the classical Rauzy--Veech construction.
\end{proof}

\begin{lemma}\label{lm:minimal}
Let $\phi$ be a positive pseudo-Anosov map with stretch factor $\theta$. We define $\mu,\delta$ as in~\Cref{th:simple:paths}. 
\begin{enumerate}
\item If $\theta<\mu^2$. 
Let $s$ be a separatrix not preserved by $\phi$ and 
let $L$ be a $L$-shaped curve adjacent to $s$, whose size is minimal among all $L$-shaped curves adjacent to the same separatrix as in \Cref{L:minimal}.
\item If $\theta<\delta^2$ and all orbits for the $\phi$-action on the set of separatrices have the same cardinal greater than one. Let $L$ be of minimal size among all $L-$shaped curves of $S$ and of $-S$.
\end{enumerate}
 Then 
  $L$ and $\phi(L)$ do not intersect transversely.
\end{lemma}

\begin{proof}[Proof of~\Cref{lm:minimal}]
Denote by $h$ the length of the horizontal part $I$ of $L$ and let $v$ be the length of the vertical part of $L$. We may assume up to rescaling the surface that $h=v=1$, and also that the vertical part is positive. Recall that by the minimality assumption, $L$ bounds a euclidean rectangle $\mathcal R$. If $\phi(L)$ intersects $L$, then as in~\Cref{lemme:we:construct:everything}, there are two cases:  the interior of $\phi(I)$ intersects the vertical part of $L$, or the interior of the vertical part of $\phi(L)$ intersects $I$. 

In the first case, the length of $\phi(I)$, that is $\theta^{-1} | I |$, is strictly smaller than $| I |$. Consequently, the left endpoint of $\phi(I)$, which is a singularity, lies inside $\mathcal R$: this is not possible.

Thus let us assume by contradiction that the vertical part of $\phi(L)$ intersects $I$. 

We say that an element of $S$ has $(x,y)$ coordinates relatively to $L$, with $0<x<1$, if it is obtained starting from the left singularity of $I$, followed by the positive horizontal flow with time $x$, and then by the positive vertical flow with time $y$, with $y\in \mathbb{R}$ (see~\Cref{fig:small:dilatation} case (a)). 

Denote by $(x,y)$ the coordinates of the left singularity of $\phi(I)$. Observe that $y<0$ since there is no singularity inside $\mathcal R$. The minimality assumption on $L$ implies $-xy = |xy|\geq 1$, or, equivalently $y \leq -1/x$.

The end point of $\phi(L)$ has coordinate $(x+1/\theta,y+\theta)$ and the minimality hypothesis implies $(x+1/\theta)(y+\theta)\geq 1$. By the above inequality, we draw $(x+1/\theta)(-1/x+\theta)\geq 1$. 

Reducing to the same denominator $z=x\theta$, we get $z^2-z-1\geq 0$, hence $z\geq \mu$.

We also must have $x+\frac{1}{\theta}\leq 1$ since $L$ and $\phi(L)$ intersect, hence $z\leq \theta-1$. Finally, $\theta\geq z + 1 \geq \mu+1=\mu^2$.
\begin{figure}[ht]
\def\svgwidth{120pt}
    \includegraphics[width=0.75\linewidth]{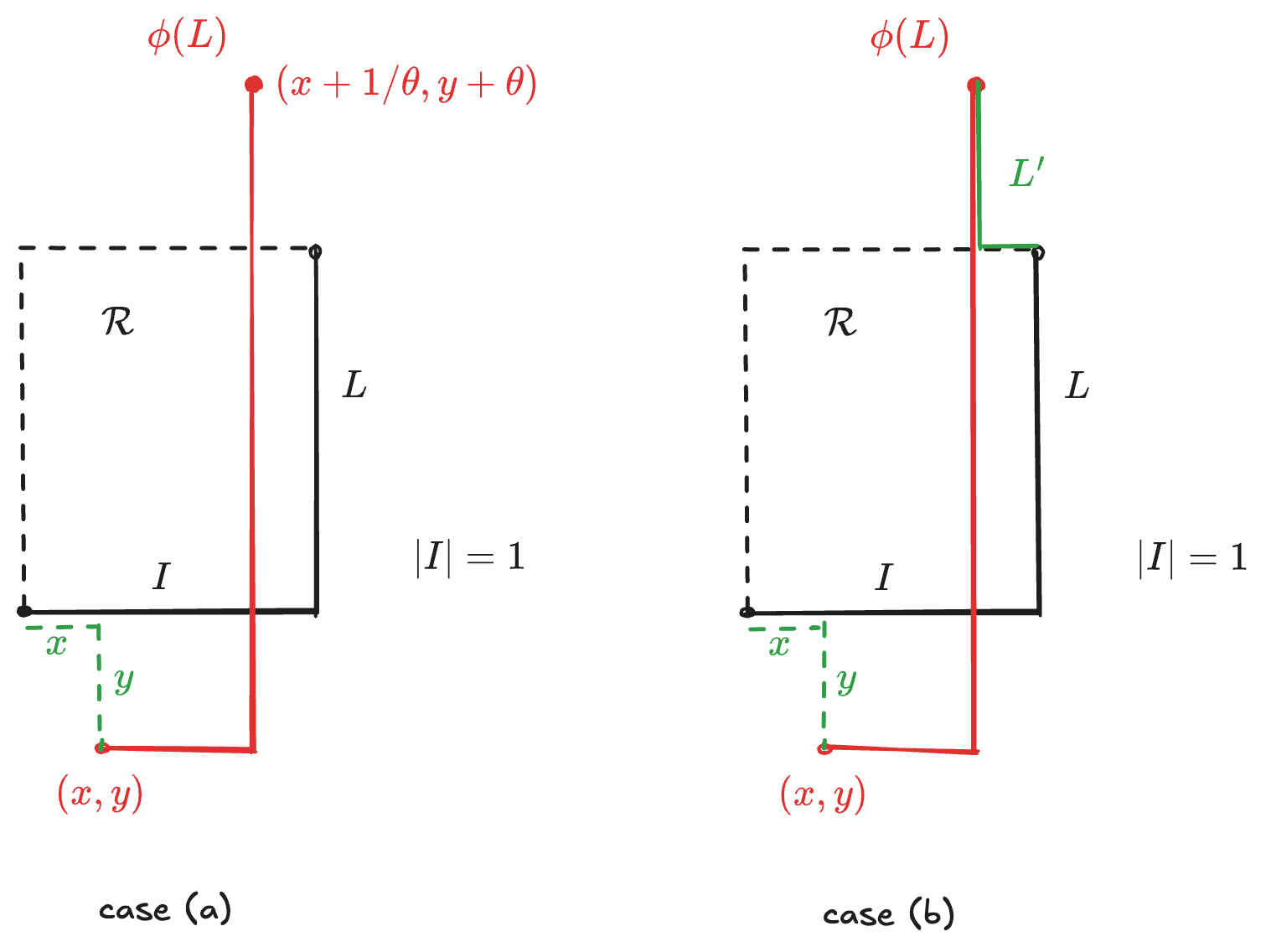}
\caption{Intersections between $L$ and $\phi(L)$.}
\label{fig:small:dilatation}
\end{figure}
We now refine our analysis, and assume all separatrices have the same cardinal of orbit by $\phi$. And $L$ is minimal among all ingoing and outgoing separatrices.
 Let us consider the $L$-shaped curve $L'$ obtained by concatenating the intervals as follows (see~\Cref{fig:small:dilatation} case (b)):
\begin{itemize}
\item the horizontal interval of length $1-x-\theta^{-1}$ and ending at the endpoint of the vertical part of $L$,
\item the vertical interval of length $y+\theta-1$ and ending at the end point of $\phi(L)$.
\end{itemize}
The minimality assumption implies that $(1-x-\theta^{-1})(y+\theta-1)\geq 1$.

Using the inequality $y \leq -1/x$ obtained in the previous discussion, and the fact that $1-x- \theta^{-1} > 0$,
we draw
$$
(1-x-\theta^{-1})(-x^{-1}+\theta-1)\geq 1.
$$
Multiplying by $x\theta$ gives
$$
(\theta-x\theta-1)(-1+x\theta -x) - x\theta \geq 0.
$$
It expands to
$$
\theta^2(x-x^2)+\theta(x^2-2x-1)+x+1 \geq 0,
$$
or
$$
(1-\theta)(\theta x^2 - \theta x + x + 1)\geq 0.
$$
Since $\theta > 1$, we get $\theta x^2 - \theta x + x + 1 =x\theta (x - 1) + x + 1  \leq 0$, or
$$
\theta \geq \cfrac{1+x}{x(1-x)}.
$$
The function $x\mapsto \frac{1+x}{x(1-x)}$ reaches its minimum value on $(0,1)$ at $x=\sqrt{2}-1$, with value $3+2\sqrt{2}$. This ends the proof of the lemma.
\end{proof}

\begin{definition}\label{def:parallel}
Let $L_0,\ldots, L_{l-1}$ be an admissible family of $L-$shaped curves. 
We say that $L_k$ is parallel to $L_j$ if there is an Euclidean rectangle whose bottom boundary is the horizontal side of $L_k$ and whose upper boundary is a subset of the horizontal side of $L_j$, and that does not intersect any other $L_i$ in its interior.
Remark that in terms of associated multi-permutation, it means that the top side of the block $k$ consists of just one letter.
\end{definition}

\begin{proposition}\label{prop:level:i}
Let $\phi$ be a positive pseudo-Anosov map,
and $\theta$ its expansion factor. Let $\varepsilon_0,\ldots,\varepsilon_{l-1}$ be an orbit of separatrices for the action of $\phi$, and $\rho$ as in Theorem~\ref{th:simple:paths}. 
Assume that $\phi$ is not obtained by a simple path of level zero.
Let $i\in \{1,\ldots,l-2\}$.
If $\theta^{l-1-i}\leq \rho$ and there are no orbits of separatrices (up to marking regular points) of length at most $i$. Then, up to conjugating $\phi$ by the map that reverses top and bottom, there exists $L_0,\ldots,L_{l-1}$ an admissible family of rectangular $L$-curves, and an integer $m$ satisfying  $l-1-i\leq m <l-1$ such that:
\begin{enumerate}
\item For all $j$, the vertical part of $L_j$ is in the positive direction. 
\item $\forall k\leq m$, $L_k=\phi^k(L_0)$.
\item $L_{m+1}\neq \phi(L_m)$
\item $\forall k>m$, $L_k$ is parallel to $L_j$ for some $j \in \{0,\ldots,l-1\}\backslash\{k\}$. 
\item $\forall k>m$, either $L_k=\phi(L_{k-1})$ or $\phi(L_k)$ intersects $L_0$ transversely, and 
$\phi(I_k)\subsetneq I_{k+1}$, where we denote by $I_k$ (resp. $I_{k+1}$) the horizontal part of $J_k$ (resp. $J_{k+1}$).

\end{enumerate}
In particular, $\phi$ is obtained by a simple path of level at most $i$.
\end{proposition}

\begin{proof}[Proof of~\Cref{prop:level:i}]
We consider $L_0$ a minimal $L$-shaped curve associated to an orbit of length $l$ on the separatrices. Up to reversing the top/bottom directions of $S$, we can assume that the vertical direction of $L_0$ is positive.

Let $l'=l-1-i$. From \Cref{lm:minimal}, $L_0$ and $\phi^{l'}(L_0)$ do not intersect transversely. This implies that  the family $(\phi^j(L_0))_{j\leq l'}$ has no transverse intersection.
Indeed, assume on the contrary that there are $0\leq j_1 <j_0<l'$ such that $\phi^{j_0}(L_0)$ intersect $\phi^{j_1}(L_0)$ transversely. We consider $j_0$ minimal for this property. If $j_1>0$, then $\phi^{j_0-1}(L_0)$ intersects $\phi^{j_1-1}(L_0)$, which contradicts the minimality of $j_0$. If $j_1=0$, we have $\theta^{j_0}\leq \theta^{l'-1}$ and this contradicts \Cref{lm:minimal}. Define $m$ to be the maximal integer such that $(\phi^k(L_0))_{k\leq m}$ has no transverse intersection, we have $m\geq l-1-i$. 

We proceed by induction. We suppose that we have constructed $L_0,\ldots, L_{k-1}$ as in the proposition, for some $k<l$.  If $k\leq m$ we just define $L_{k}=\phi(L_{k-1})$ and we see that it is not possible to have $L_{m+1}=\phi(L_m)$ by maximality of $m$.

Now we can assume that $k>m$. If $\phi(L_{k-1})$ does not intersect $L_0,\ldots, L_{k-1}$ transversely, then we define $L_k=\phi(L_{k-1})$. By induction hypothesis, the curve $L_{k-1}$ is parallel to $L_j$. for some $j<k-1$, hence $L_k$ is parallel to $L_{j+1}$. Also, assume there is a curve $L_j$ which is parallel to $L_i$ when considering $(L_0,\ldots, L_{k-1})$, but is not parallel to $L_i$ when we add $L_k$, then is is necessarily parallel to $L_k$. Indeed, the horizontal part $I_k$ of $L_k$ intersects the rectangle between $L_{j}$ and $L_i$ (otherwise $L_j$ would remain parallel to $L_i$), but since there is no singularity in this rectangle, $I_k$ intersects the two vertical sides of the rectangle.

Otherwise $\phi(L_{k-1})$ intersects $L_j$ transversely, for some $j\leq k-1$. If $1\leq j \leq m$, $L_j=\phi(L_{j-1})$ and $L_{j-1}$ intersects $L_{k-1}$  transversely, which is not possible. If $j>m$, then $\phi^{k-j}(I_j)$ is a subset of $\phi(I_{k-1})$, hence there is an embedded rectangle $R$ whose bottom side is $\phi^{k-j}(I_j)$ and whose top side is a subset of $I_j$.
This implies that $\phi^{k-j}$ fixes a separatrix, hence there is a separatrix orbit of length $k-j$. Since $j>m\geq l-1-i$ and $k\leq l-1$ we have $k-j\leq i$, which contradicts the hypothesis. Therefore $\phi(L_{k-1})$ intersects $L_0$ transversely, and we define $L_k$ as in \Cref{thm:we:construct:everything}. Then $L_k$ is parallel to $L_0$. 
As in the previous paragraph, it is possible that by adding $L_k$, a curve $L_j$ parallel to $L_0$ becomes parallel to $L_k$.

Hence by induction we construct $L_0,\ldots,L_{l-1}$ as required. Now we check that we can pass from $(L_0,\ldots, L_{l-1})$ to $(\phi(L_{l-1}), \phi(L_0),\ldots, \phi(L_{l-2}))$ by a sequence of multi-Rauzy moves on block 0, then on blocks $l-1,l-2,\ldots,m+1$ in this order.

First we observe that $(\phi(L_{l-1}),L_1,\ldots, L_{l-1})$ is admissible. Indeed, otherwise $\phi(L_{l-1})$ intersects $L_j$ transversely. We must have $j> m$ (otherwise $L_{j-1}$ and $L_{j-1}$ intersect). By a previous argument, $\phi^{l-j}$ fixes a separatrix and $l-j\geq i$, which contradict the hypothesis. Hence by a sequence of inductions on the block 0 we pass from $(L_0,\ldots, L_{l-1})$ to $(\phi(L_{l-1}),L_1,\ldots, L_{l-1})$.

Then we observe that $(\phi(L_{l-1}),L_1,\ldots, L_{l-2}, \phi(L_{l-2}))$ is admissible. 
As before, if $\phi(L_{l-2})$ intersects $L_j$ we must have $j>m$ and therefore $\phi^{l-1-j}$ fixes a separatrix which is not possible. Hence we pass to $(\phi(L_{l-1}),L_1,\ldots, \phi(L_{l-2}))$ by a sequence of inductions on block $l-1$.
Iterating the process, we successively induce on the block $l-2, \ldots, m+1$.
\end{proof}

We finally end this section with a proof our main result.

\begin{proof}[Proof of~\Cref{th:simple:paths}]

We first assume that all orbits for the $\phi$-action on the set of separatrices have the same cardinality. Let $L_0$ be a $L$-shaped curve of minimal size  adjacent to the separatrix $\varepsilon_0$. If all orbits of separatrices are of the same length we consider $L_0$ minimal among all separatrices of $S$ and of $-S$. If $\theta^{l-1}<\rho$, then $L_0$ and $\phi^{l-1}(L)$ do not intersect transversely by \Cref{lm:minimal}. By the same argument as in the proof of the previous proposition, we see that $L_0,\ldots,\phi^{l-1}(L_0)$ do not intersect transversely. So, $L,\ldots,\phi^{l-1}(L)$ is admissible and therefore $\phi^{l}(L),\phi(L),\ldots,\phi^{l-1}(L)$ is admissible too, with $\phi^{l}(L)$ adjacent to the separatrix $s_0$. From \Cref{prop:rauzy:b:intervalles}, there is a sequence of Rauzy moves on the block 0 that replace $L,\ldots,\phi^{b-1}(L)$ to $\phi^{l}(L),\phi(L),\ldots,\phi^{l-1}(L)$. This corresponds to a pseudo-Anosov map constructed by a level 0 simple path.

Now, if there are no orbits of separatrices (up to marking regular points) of length at most $i$, \Cref{th:simple:paths} reduces to~\Cref{prop:level:i}. Otherwise since there is an orbit of length at most $i$, $\phi$ is obtained by the multi-Rauzy construction with at most $i$ blocks. Note that in this case it can also be obtained by a simple path, but necessarily we have $\rho=\mu^2$.

\end{proof}

\subsection{Further study of simple paths}\label{further:simple:path}
Following the path simplification setting introduced in~\Cref{sec:particular:paths} for a given vertex, we observe that the computation can be further optimized. Indeed, only a tiny fraction of vertices of the Rauzy class need to be considered if one wants to construct pseudo-Anosov maps.

Let $\gamma$ be a path from $\pi$ to $\pi'\sim \pi$ such that the underlying block permutation is $\tau(i)=i+1$, \emph{i.e.} the block $i+1$ of $\pi'$ corresponds (after relabeling) to the block $i$ of $\pi$.

Recall (see~\Cref{sec:multi}) that the number of letters of the top (resp. bottom) of the block $j$ is $m_j$ (resp. $n_j$).

\begin{proposition}\label{contraintes1:simple:path}
Let $\gamma$ be a simple path of level $i$ from $\pi$ to $\pi'$. Then we have, for all $0\leq j\leq l-2-i$:
$$
m_j\geq m_{j+1}\qquad \textrm{and}\qquad n_j\geq n_{j+1}.
$$
Moreover,  as a direct application to  \Cref{prop:level:i} and \Cref{def:parallel}, we can reduce the study of simple path of level $i$ to multi-permutations that satisfy either $m_j=1$ for all $j\geq l-1-i$ or $n_j=1$ for all $j\geq l-1-i$. 
\end{proposition}

\begin{proof}[Proof of~\Cref{contraintes1:simple:path}]
For $i\in \{1,\ldots, l-1-i\}$, we do not induce on block $i$, hence the number of letters (on the top and on the bottom) can only increase. At the end of the path, it is equal to $m_{i-1}$ (resp. $n_{i-1}$), hence $m_i\leq m_{i-1}$ (resp. $n_i\leq n_{i-1}$).
\end{proof}
Once $\sigma$ is known, we can deduce additional restrictions on $\pi$, and also on the possible paths.
\begin{proposition}\label{contraintes2:simple:path}
Let $\gamma$ be a level $i$ simple path from $\pi$ to $\pi'\sim \pi$ of associated permutation $\sigma$.
Let $(\alpha_1,\dots ,\alpha_n)$ be a top (resp. bottom) line of a block $j\in \{1,\dots ,l-1-i\}$
then:
\begin{enumerate}
\item $\sigma^{-1}(\alpha_1),\dots ,\sigma^{-1}(\alpha_n)$ must appear on the top (resp.) bottom line of the block $j-1$, in this order (\emph{i.e.} $k\to \pi_{j-1,\varepsilon}^{-1}(\sigma^{-1}(\alpha_k))$ is increasing).
\item For any $k\in \{1,\dots ,n-1\}$, if $\sigma^{-1}(\alpha_k)$ and $\sigma^{-1}(\alpha_{k+1})$ are adjacent in the block $j-1$, then $\alpha_k$ is never winner.
\item For any $k\in \{1,\dots ,n-1\}$, if the letters $\beta_1,\dots ,\beta_s$ are between $\sigma^{-1}(\alpha_k)$ and $\sigma^{-1}(\alpha_{k+1})$, then $\alpha_k$ may be winner only against $\sigma(\beta_1),\dots ,\sigma(\beta_s)$.
\end{enumerate}
\end{proposition}

\begin{proof}[Proof of~\Cref{contraintes2:simple:path}]
We write the multi-permutation as 

$$
\pi=\begin{pmatrix}
\pi_{t,0}(1)&\dots &\pi_{t,0}(m_0)\\
\pi_{b,0}(1)&\dots &\pi_{b,0}(n_0)
\end{pmatrix} \ 
\begin{pmatrix}
\pi_{t,1}(1)&\dots &\pi_{t,1}(m_1)\\
\pi_{b,1}(1)&\dots &\pi_{b,0}(n_1)
\end{pmatrix} \dots 
$$
after a sequence of multi-Rauzy moves, we obtain
\begin{eqnarray*}
\pi'&=&\begin{pmatrix}
\pi_{t,0}'(1)&\dots &\pi_{t,0}'(m_0')\\
\pi_{b,0}'(1)&\dots &\pi_{b,0}'(n_0')
\end{pmatrix} \ 
\begin{pmatrix}
\pi_{t,1}'(1)&\dots &\pi_{t,1}'(m_1')\\
\pi_{b,1}'(1)&\dots &\pi_{b,0}'(n_1')
\end{pmatrix} \dots  \\
&=&
\begin{pmatrix}
\sigma(\pi_{t,l-1}(1))&\dots &\sigma(\pi_{t,l-1}(m_{l-1}))\\
\sigma(\pi_{b,l-1}(1))&\dots &\sigma(\pi_{b,l-1}(n_{l-1}))
\end{pmatrix} \ 
\begin{pmatrix}
\sigma(\pi_{t,0}(1))&\dots &\sigma(\pi_{t,0}(m_0))\\
\sigma(\pi_{b,0}(1))&\dots &\sigma({\pi_{b,0}(n_0)})
\end{pmatrix} 
 \dots
\end{eqnarray*}

Since the block $j$ is not winner, the line $(\alpha_1,\dots ,\alpha_n)$ becomes $\sigma(\pi_{\varepsilon,j-1}(1))\dots \sigma({\pi_{\varepsilon,j-1}(n_{j-1})})$ only by inserting letters. This imply (1).
Also, we insert a letter on the right of $\alpha_k$ only if $\alpha_k$ is winner against this letter (on another block). 
\end{proof}

\begin{remark}
By convention, we have, for all $(\varepsilon,i)\in \{t,b\}\times \{0,\ldots,l-1\}$,   $\sigma(\pi_{\varepsilon,i}(1))=\pi_{\varepsilon,i+1}(1)$. For the other letters, by  \Cref{thm:connected:component} $\sigma(\alpha)=\beta$ means that for the separatrices $l_\alpha,l_\beta$ naturally associated to $\alpha,\beta$, we have $\phi(l_\alpha)=l_\beta$, in this case if $l_{\alpha'},l_{\beta'}$ are the separatrices obtained by rotating $\l_\alpha,l_\beta$ by $2\pi$ we necessarily have also $\sigma(\alpha')=\beta'$. This strongly restricts the number of possible permutations $\sigma$, see the discussion in \Cref{ex:H13} and in the Appendix.
\end{remark}

\begin{example}
\label{ex:H13}
Let $\pi=\begin{pmatrix}
0&1&2&3&4\\ 2&7&0&6&1
\end{pmatrix} \begin{pmatrix}
5&6&7 \\ 4&5&3
\end{pmatrix}$ be the multi-permutation given by~\Cref{fig:suspension}. We recall that it corresponds to surfaces in $\mathcal{H}(1,3)$ with a pair of horizontal separatrices attached to the singularity of order 1. 
Then the possible $\sigma$ are:
\begin{enumerate}
\item $\sigma=(05)(24)$.\\
This corresponds to a map that preserves the separatrices $1,3,6,7$, hence is obtained by the classical construction with the Rauzy class corresponding to the singularity of order 3. It is a much smaller class and it is better to study this one directly.
\item $\sigma=(05)(24)(13)(67)$. \\
This corresponds to a map that rotates the separatrices by an angle $4\pi$ at the singularity of order 3. For this precise $\pi$, $(\pi,\sigma)$ does not satisfy Condition~2 of Proposition~\ref{contraintes2:simple:path}, hence there is no simple path of level 0 from $\pi$ to $\pi'$.
\item $\sigma=(05)(24)(1736)$.\\ This corresponds to a map that rotates by $2\pi$ the separatrices of the singularity of order 3. 
Similarly to case (2), there is no simple path of level 0 from $\pi$ to $\pi'$.
\item $\sigma=(05)(24)(1637)$.\\
\ This corresponds to a map that rotates by $6\pi$ the separatrices of the singularity of order 3. 
It satisfies Condition~2 of Proposition~\ref{contraintes2:simple:path}. A computation show that $5$ is not winner, $4$ is winner only on the letter $1$, the letter $3$ is winner on $6$, and $6$ is winner on $4$, and $7$ is winner on $2$.
\end{enumerate}
\noindent
\end{example}

\section{Practical computation}
\label{sec:practical}

\subsection{The algorithm}
\label{sec:algo}
We fix a connected component of a stratum. We describe how to produce all positive pseudo-Anosov maps with stretch factor $\theta<K$ for some given constant $K>1$. The algorithm is decomposed into $4$ steps. In parallel, to illustrate the algorithm, we revisit the example of the stratum~$\mathcal{H}(1,3)$~\Cref{fig:zip} and~\Cref{ex:H13} step by step and explain our approach.

\uline{First step}. Determine the appropriate Rauzy classes to consider. We choose a separatrix $s$ attached to some zero, and consider the class associated to the orbit $s,\phi(s),\ldots, \phi^{l-1}(s)$. There are several possibilities, depending the type of the singularities.

From \Cref{thm:connected:component}, it is enough to find one single (irreducible) multi-permutation $\pi$ and produce the associated multi-Rauzy class~$C$.

{\em For the stratum $\mathcal{H}(1,3)$, $\phi$ will necessarily fix pointwise the two zeroes, having $2$ and $4$ outgoing separatrices. We consider the singularity of order 1.
If it fixes one separatrix, it is obtained from the classical construction with the classical Rauzy class with 261 elements associated to this singularity. Otherwise it interchanges the two separatrices and is therefore obtained by our construction with the unique corresponding 2 blocks multi-Rauzy class. This class has 7276 elements. 
Note that one could consider the separatrices attached to the singularity of order 3, but we would have to consider multi-Rauzy classes up to 4 blocks, which have more elements. We may also consider the classical Rauzy class associated to the singularity of order 3, which allow us to limit the number of permutation matrices to consider when studying the two block Rauzy class (see \Cref{ex:H13}). A more complicated case is presented in \Cref{ex:H4}
}

Note that if we look for a pseudo-Anosov map with a specific action on the separatrices ({\em e.g.} if we know by advance the Lefschetz indices) then we have more restriction on the possible multi-permutations.

\uline{Second step}. For each class $C$ and for each necessary level $i$ of simple path, we construct from $C$ a set of pairs $(\pi,\sigma)$,  with $\pi \in C'\subset C$, satisfying the conditions of \Cref{further:simple:path}. 

{\em For the case of $\mathcal{H}(1,3)$, this reduces to 2485 multi-permutations for type 0 paths, satisfying the condition of \Cref{contraintes1:simple:path}. For each such elements, there are exactly $3$ possible permutation matrices (we exclude the one that corresponds to fixing the separatrices of the singularity of order 3). The set of pairs $(\pi,\sigma)$ such that $(\pi,\sigma)$ satisfies \Cref{contraintes2:simple:path} is of cardinal 1546\footnote{The reduction is stronger when there are more blocks. For instance for $H(4)^{odd}$, an initial class of 691005 multi-permutations reduces to 16 for the level 0 case, but in this situation we must also consider level 1 and 2.}.

Level $0$ paths will find all pseudo-Anosov maps of expansion factor smaller than $2.61$.} 

\uline{Third step}. Enumerate minimal paths in $C'$ leading to pseudo-Anosov maps with stretch factor less than $K$. Starting from $\pi$, we want to arrive at $\pi'=\sigma\circ\pi$. For all necessary $i$, 
we construct the tree of level $i$ simple paths starting from $\pi$ and satisfying the constraints of \Cref{contraintes2:simple:path}, and we cut the branches in the following 3 cases:
\begin{itemize}
    \item We have reached $\pi'$ and the associated Rauzy matrix $V$ satisfies $V.P$ is primitive ($P$ is the permutation matrix associated to $\sigma$).
    \item The leading eigenvalue of $M_n=V^{(n)}.P$ is greater than $K$. Indeed, in this case, if we reach $\pi'$ after going further, we will get a matrix
    $M$ with $M\geq M_n$, hence with top eigenvalue greater than $K$.
    \item To avoid infinite loops, we cut a branch if the permutation $\pi^{(n)}$ equals $\pi^{(n_0)}$ for some $n_0<n$ and if the associated matrix $V^{(n)}$ has the same zeroes as $V^{(n_0}$. In this case, this loop is unnecessary to produce a primitive matrix. 
\end{itemize}
Note that the last two cases imply that the algorithm ends in a finite time.

{\em For the case of $\mathcal{H}(1,3)$, we consider this for $K=2.3$. We find 30 multi-permutations leading to 116 paths, and pairs $(\pi,\zeta)$. The minimal expansion factor is $\sim 1.76$, root of $x^8 - 3x^6 - x^5 + x^3 + 3x^2 - 1$. We must however look for all squares of expansion factor smaller than $1.76^2\sim 3.1$. We find 6 expansion factors smaller than $K$. For 5 of these expansion factors, the map is not a square by \Cref{prop:roots}. For $\theta\sim 2.26$, the corresponding polynomial $P=x^8 - x^7 - 3x^6 + 3x^2 + x - 1$, satisfies the necessary condition of \Cref{prop:roots}. We find that it is actually  a square by comparing the corresponding polygons. More precisely we consider the translation surface defined by $(\pi,\lambda+i\tau)$, and compare with the one defined by $(s(\pi),\frac{1}{\sqrt{\theta}}\lambda+i\sqrt{\theta} \tau)$}, where $s(\pi)$ is the permutation "reversed" from $\pi$.

\uline{Fourth step}.  Start from the minimal paths producing a pseudo-Anosov with stretch factor smaller than $K$ and add all possible loops, and stop when the stretch factor is greater than~$K$.

{\em For the case of $\mathcal{H}(1,3)$, we get $28$ additional paths, all of them corresponds to one of the 6 previous expansion factors.}

\begin{example}
\label{ex:H4}
In the stratum $\mathcal{H}(4)^{odd}$, a positive pseudo-Anosov map $\phi$ preserves the singularity of order $4$, a horizontal separatrix $s$ is sent to the separatrix $s'$ obtained by rotating $s$ by $2\pi k$.
\begin{itemize}
    \item If $k=0$, $\phi$ is constructed from the classical construction. 
    \item If $k=1$,  $\phi$ is obtained from the multi-Rauzy class associated to the multi-permutation,
    $$\pi_1 = \begin{pmatrix} 0&1 \\ 1&2    \end{pmatrix}
    \begin{pmatrix}  2&3 \\ 7&6  \end{pmatrix}
    \begin{pmatrix}  4&5 \\ 3&0  \end{pmatrix}
    \begin{pmatrix} 6&7 \\ 9&4   \end{pmatrix}
    \begin{pmatrix} 8&9 \\ 5&8   \end{pmatrix}
    $$
    \item If $k=2$ $\phi$ is obtained from the multi-Rauzy class associated to the multi-permutation
        $$\pi_2=\begin{pmatrix} 0&1 \\ 1&2    \end{pmatrix}
    \begin{pmatrix}  4&5 \\ 3&0  \end{pmatrix}
    \begin{pmatrix} 8&9 \\ 5&8   \end{pmatrix}
    \begin{pmatrix}  2&3 \\ 7&6  \end{pmatrix}
    \begin{pmatrix} 6&7 \\ 9&4   \end{pmatrix} \sim  
    \begin{pmatrix} 0&1 \\ 1&6    \end{pmatrix}
    \begin{pmatrix}  2&3 \\ 7&0  \end{pmatrix}
    \begin{pmatrix} 4&5 \\ 3&4   \end{pmatrix}
    \begin{pmatrix}  6&7 \\ 9&8  \end{pmatrix}
    \begin{pmatrix} 8&9 \\ 5&2   \end{pmatrix}
    $$
    \item If $k=3$ or $k=4$, then conjugating $\phi$ with the negative determinant map that reverse top and bottom direction, we obtain a positive pseudo-Anosov map with the same expansion factor, and that satisfy $k=2$ or $k=3$, hence is obtained by one of the previous two multi-Rauzy class.
\end{itemize}
Recall that the order of the blocks are important (see~\Cref{def:multi-permutation}). In particular, we need to consider two classes of multi-permutations with 5 blocks associated to $\pi_1$ and $\pi_2$. \end{example}

\subsection{Finding square roots}
\label{sec:square}

The construction does not see negative pseudo-Anosov maps. In a early version of this paper, a variation of our construction was used to produce also the negative pseudo-Anosov maps, but the combinatorics becomes too complicated for pratical use: the classes are much bigger and we lose control of the permutation matrices. It is finally much simpler to look for positive pseudo-Anosov maps that are squares.

\begin{proposition}
\label{prop:roots}
Let $\phi$ be a pseudo-Anosov map, obtained by the multi-Rauzy construction, on a genus $g$ surface $S$. Let $P$ be the characteristic polynomial associated to the matrix $M_\gamma$ of the induction. If $\phi$ admits a  square root $\psi$, then $P(x^2)$ factors into $Q(x)Q(-x)R$, where $Q$ is a unitary polynomial of degree $2g$ (not necessarily irreducible), reciprocal, and $R$ is a product of cyclotomic polynomials.
\end{proposition}

\begin{proof}[Proof of~\Cref{prop:roots}]
Since the stable and unstable foliations of $\psi$ are orientable (they coincide with those of $\phi$), $\theta(\psi)$ or $-\theta(\psi)$ 
is an eigenvalue of the matrix $B$ that is the action of $\psi$ on the first homology group of $S$ in a suitable basis (this is $\pm \theta(\psi)$ depending whether $\psi$ is positive or not). Let $Q$ be the characteristic polynomial of $B$.

By assumption, $\theta(\psi)^2 = \theta(\phi)$ is a root of $P$. With notations of~\Cref{prop:decom:matrice:M}  we have $P=\det(xI-A_1)R_0$, where $R_0$ is a product of cyclotomic polynomials.  By~\Cref{lm:homology}, $\det(xI-A_1)$ is the characteristic polynomial of the action of $\phi$ on the first homology group of $S$, and is therefore equal to $\det(xI-B^2)$. Finally $P(x^2)=(-1)^{2g}Q(x)Q(-x)R_0(x^2)$.
\end{proof}

\appendix

\section{Minimum of strata}
\label{ap:proof:thm}
 We apply the algorithm described in~\Cref{sec:algo} for each stratum in genus $3$ and $4$. We summarize the results in~\Cref{table:minima:3:paths} and~\Cref{table:minima:4:paths}, the multi-permutations and the paths corresponding to the minimum stretch factor for each stratum in genus $3$ and $4$.

 In genus $3$ we explain step by step the particular strategy for each stratum. This will provide a proof for~\Cref{thm:genus3} and~\Cref{thm:genus4}.

\begin{table}[htb]
\begin{tabular}{llccc}
\hline
Stratum & multi-permutation & Rauzy path   &type \\  
\hline
$\mathcal{H}(1,3)$ & 
 $\begin{pmatrix}
    0\ 1\ 2\ 3  \\  6\ 3\ 1\ 0\ 7\ 5\ 4
\end{pmatrix}\begin{pmatrix}
    4\ 5\ 6\ 7 \\ 2
\end{pmatrix}$& tttbtttttbt & - \\
$\mathcal{H}(2,1,1)$ & $\begin{pmatrix}
    0\ 1\ 2\ 3 \\ 8\ 2\ 6\ 0
\end{pmatrix}\begin{pmatrix}
    4\ 5\ 6 \\ 1\ 9\ 4
\end{pmatrix}\begin{pmatrix}
    7\ 8\ 9 \\ 5\ 3\ 7
\end{pmatrix}$& btbtb & + \\
$\mathcal{H}(4)^{odd}$ &$
\begin{pmatrix}
    0\ 1\ 2\ 3  \\   3\ 8\ 4
\end{pmatrix}\begin{pmatrix}
 4\ 5  \\     5\ 9\ 6
\end{pmatrix}\begin{pmatrix}
6\ 7  \\    7\ 0
\end{pmatrix}\begin{pmatrix}
8  \\  1 
\end{pmatrix}\begin{pmatrix}
9 \\  2
\end{pmatrix}$
& bbtbt & + \\
$\mathcal{H}(2,2)^{odd}$ &$\begin{pmatrix}
    0\ 1\ 2\ 3 \ 4 \\ 6\ 3\ 7\ 8\ 0
\end{pmatrix}\begin{pmatrix}
   5\ 6\ 7 \\ 2\ 4\ 5
\end{pmatrix}\begin{pmatrix}
    8 \\ 1
\end{pmatrix}$& bbbbtbtbtbttb & + \\
$\mathcal{H}(1,1,1,1)$ & $\begin{pmatrix}
   0\ 1\ 2\ 3\ 4\ 5\ 6\ 7 \\ 3\ 9\ 6\ 2\ 8
\end{pmatrix}\begin{pmatrix}
   8\ 9 \\ 5\ 1\ 7\ 4\ 0
\end{pmatrix}$& btbbbtbbbbb& - \\
\hline
\end{tabular}
\caption{The minimal Rauzy paths in genus $3$, all of them are of level~0. When the pseudo-Anosov realizing the systole is not positive, or in the particular cases of $\mathcal{H}(2,2)^{odd}$ and $\mathcal{H}(1,1,1,1)$, we give the square of the systole (that is positive).}
\label{table:minima:3:paths}
\end{table}

\begin{table}[htb]
\begin{tabular}{llccc}
\hline
Stratum & multi-permutation & Rauzy path   &type \\  
\hline
$\mathcal{H}(1,5)$ & $\begin{pmatrix}
    0\ 1\ 2\ 3\ 4\ 5 \\ 8\ 2\ 5\ 6\ 1\ 7 
\end{pmatrix}\begin{pmatrix}
    6\ 7\ 8\ 9 \\ 4\ 9\ 0\ 3
\end{pmatrix}$ & btbtbt & - \\ \hline
$\mathcal{H}(2,4)^{odd}$ &$\begin{pmatrix}
    0\ 1\ 2\ 3\ 4\ 5\ 6 \\ 4\ 8\ 7\ 1 
\end{pmatrix}\begin{pmatrix}
    7\ 8 \\ 2\ 10\ 9\ 5
\end{pmatrix}\begin{pmatrix}
    9\ 10 \\ 6\ 0\ 3
\end{pmatrix}$ & tbbtbbb & + \\ \hline
$\mathcal{H}(2,4)^{even}$ & $\begin{pmatrix}
0\ 1\ 2\ 3 \\ 6\ 3\ 0\ 10\ 8    
\end{pmatrix}
\begin{pmatrix}
4\ 5\ 6\ 7 \\ 9\ 7\ 4\ 1    
\end{pmatrix}
\begin{pmatrix}
8\ 9\ 10 \\ 2\ 5    
\end{pmatrix}$ & bttbt & + \\ \hline
$\mathcal{H}(1,1,4)$ & $\begin{pmatrix}
0\ 1\ 2\ 3\ 4\ 5 \\ 5\ 1\ 8\ 4\ 6\ 2    
\end{pmatrix} \begin{pmatrix}
6\ 7\ 8\ 9\ 10 \\ 10\ 3\ 9\ 0\ 7    
\end{pmatrix}$ & bttbtbttt & - \\ 
\hline
$\mathcal{H}(1,2,3)$ & $\begin{pmatrix}
    0\ 1\ 2\ 3\ 4\ 5\ 6 \\ 10\ 2\ 9\ 7\ 1\ 8\ 5\ 0
\end{pmatrix}
\begin{pmatrix}
7\ 8\ 9\ 10 \\ 6\ 4\ 3   
\end{pmatrix}$ & tttbbtbtbb & - \\
\hline
$\mathcal{H}(3,3)^{nonhyp}$ & $\begin{pmatrix}
    0\ 1\ 2\ 3\ 4\ 5\\ 10\ 7\ 9\ 11\ 4\ 0
\end{pmatrix}
\begin{pmatrix}
    6\ 7\ 8 \\ 5\ 2\ 6
\end{pmatrix}
\begin{pmatrix}
9\ 10  \\ 3
\end{pmatrix}
\begin{pmatrix}
11 \\ 8\ 1
\end{pmatrix}$&  $\left\{\begin{array}{ll} 0: &\textrm{ttbbbbttb} \\
3: & \textrm{btbttbb}  \end{array}\right.$& - \\
\hline

\end{tabular}
\caption{The minimal Rauzy paths in genus $4$. When the pseudo-Anosov realizing the systole is not positive, we give the square of the systole (that is positive). Except for $\mathcal{H}(3,3)$, all paths are level 0 paths.}
\label{table:minima:4:paths}
\end{table}

\subsection{The stratum $\mathcal{H}(1,3)$}
The details were given in Section \ref{sec:algo}. The multi-permutation giving the square of the minimum of the strata is $$\begin{pmatrix}
    0\ 1\ 2\ 3  \\  6\ 3\ 1\ 0\ 7\ 5\ 4
\end{pmatrix}\begin{pmatrix}
    4\ 5\ 6\ 7 \\ 2
\end{pmatrix}, $$
with the path $tttbtttttbt$.

\subsection{The stratum $\mathcal{H}(2,1,1)$}
We consider the 3 blocks classes associated to the singularity of order 2. 
As in \Cref{ex:H4} case, the pseudo-Anosov map might turn a separatrix attached to the singularity of order 2 by $2\pi$, $-2\pi$, or fix the separatrix.  The second case is reduced to the first case by conjugating with an orientation reversing map. Hence, there is only one multi-Rauzy class of three blocks to consider, and one classical Rauzy class to consider.

The permutation and path realizing the minimal expansion factor ($\sim 1.466$) for a positive pseudo-Anosov map with this multi-Rauzy class is
$$\begin{pmatrix}
    0\ 1\ 2\ 3 \\ 8\ 2\ 6\ 0
\end{pmatrix}\begin{pmatrix}
    4\ 5\ 6 \\ 1\ 9\ 4
\end{pmatrix}\begin{pmatrix}
    7\ 8\ 9 \\ 5\ 3\ 7
\end{pmatrix}$$
with the level zero simple path $btbtb$.

We must check that there are no squares of expansion factors smaller than $1.466^2 \sim 2.148$. With this class, we should look for simple paths of level up to 1. However, in this precise case, the square fixes each singularities pointwise, hence it is more efficient to look for squares that appear in the class of two blocks associated to a singularity of order 1. In this class, all pseudo-Anosov maps of expansion factors smaller than $2.15$ are obtained by level 0 paths. We must also look for squares that appear in the two classical Rauzy classes. We find no squares except the square of the minimal one.

\subsection{The stratum $\mathcal{H}(4)^{odd}$}
As seen in~\Cref{ex:H4}, we must consider two multi-Rauzy classes of 5 blocks. 
The permutation and path realizing the minimal expansion factor ($\sim 1.506$) for a positive pseudo-Anosov map with this multi-Rauzy class is
$$
\begin{pmatrix}
    0\ 1\ 2\ 3  \\   3\ 8\ 4
\end{pmatrix}\begin{pmatrix}
 4\ 5  \\     5\ 9\ 6
\end{pmatrix}\begin{pmatrix}
6\ 7  \\    7\ 0
\end{pmatrix}\begin{pmatrix}
8  \\  1 
\end{pmatrix}\begin{pmatrix}
9 \\  2
\end{pmatrix},$$
with the level zero simple path
$bbtbt$. In particular, the systole turns the separatrices by an angle $4\pi$.

We must check that there are no squares of expansion factors smaller than $1.506^2 \sim 2.268$. With this class, we must look for simple paths of level up to 2, the classical Rauzy class of $\mathcal{H}(4)^{odd}$, the classical Rauzy class of $\mathcal{H}(0,4)^{odd}$ (with a marked point of the left), and the two blocks multi-Rauzy class of $\mathcal{H}(0,0,4)^{odd}$ (with marked points on the left of the two blocks). We find no squares except the square of the minimal one.

\subsection{The stratum $\mathcal{H}(2,2)^{odd}$}
Since we look the squares, each singularity is fixed, hence we study the class with three blocks associated to a singularity. As in \Cref{ex:H4} case, the pseudo-Anosov map might turn a separatrix by $2\pi$, $-2\pi$, or fix the separatrix. The second case is reduced to the first case by conjugating with an orientation reversing map. Hence, there is only one multi-Rauzy class of three blocks to consider.

We find 
$$\begin{pmatrix}
    0\ 1\ 2\ 3 \ 4 \\ 6\ 3\ 7\ 8\ 0
\end{pmatrix}\begin{pmatrix}
   5\ 6\ 7 \\ 2\ 4\ 5
\end{pmatrix}\begin{pmatrix}
    8 \\ 1
\end{pmatrix},$$
with the level 0 path $bbbbtbtbtbttb$, 
which is a square with expansion factor $\sim 2.675$. 
Analyzing all simple paths of level 0 and 1 in this class, and classical Rauzy classes in $\mathcal{H}(2,2)^{odd}$ and $\mathcal{H}(0,2,2)^{odd}$. We find no smaller square.

We find that the square root of this map is of type $+$, and therefore may be directly found in the (big) class of six blocks.

\subsection{The stratum $\mathcal{H}(1,1,1,1)$}
The minimum in this stratum was already known since it corresponds to the genus 3 positive minimum~\cite[Theorem 1.2 \& Theorem B.4]{LT2011}. We just need to look for a realization.
As before, we do not try to study the full 8 blocks class (which is too big to be computed). The square of any pseudo-Anosov map of this stratum either fixes a singularity of a pair of singularity. Hence, it is enough to consider:
\begin{itemize}
    \item the multi-Rauzy class with 4 blocks corresponding to separatrices $(l_1,l_2,l_3,l_4)$ attached to a pair of singularity, where $(l_1,l_3)$ correspond to one singularity and $(l_2,l_4)$ corresponds to the other one.
    \item the multi-Rauzy class with 2 blocks corresponding to separatrices attached to a single singularity,
    \item the multi-Rauzy class with two blocks corresponding to two separatrices attached to two different singularities,
    \item the classical Rauzy class of $\mathcal{H}(1,1,1,1)$,
    \item the classical  Rauzy class of $\mathcal{H}(0,1,1,1,1)$ with a marked point.
\end{itemize}

We find the square of the minimum (which is of type -) in the  class with 2 blocks corresponding to separatrices attached to a single singularity, and in the classical  Rauzy class of $\mathcal{H}(0,1,1,1,1)$. The data are:

$$\begin{pmatrix}
   0\ 1\ 2\ 3\ 4\ 5\ 6\ 7 \\ 3\ 9\ 6\ 2\ 8
\end{pmatrix}\begin{pmatrix}
   8\ 9 \\ 5\ 1\ 7\ 4\ 0
\end{pmatrix}, \textrm{\ with level 0 path } btbbbtbbbbb$$
and 
$$\begin{pmatrix}
0\ 1\ 2\ 3\ 4\ 5\ 6\ 7\ 8\ 9 \\ 7\ 4\ 9\ 3\ 8\ 5\ 2\ 1\ 6\ 0
\end{pmatrix}, \textrm{\ with path } bttbtbttbb$$

\begin{remark}
    \Cref{prop:roots} does not eliminate all square candidates. For instance, we find in $\mathcal{H}(1,1,1,1)$ a map $\phi$ with characteristic polynomial $P=x^{12} - x^{11} - 5x^8 + x^7 - x^5 + 5x^4 + x - 1$ and expansion factor $\theta^2\sim 1.75$. Hence we have:
    $$P(x^2)=
    Q(x)Q(-x)R,$$
    with $Q=(x^3 + x^2 - 1)(x^3 - x - 1)$ is reciprocal and $R$ is a product of cyclotomic polynomials. But $\phi$ is not a square, since $(\pi,\lambda+i\tau)$ and $(\pi,\frac{1}{\theta}\lambda+i \theta\tau)$  or with the reverse permutation $(s(\pi),\frac{1}{\theta}\lambda+i \theta\tau)$ do not give the same translation surface.
\end{remark}

\bibliographystyle{alphaurl}

\bibliography{bib.bib}

\end{document}